\documentclass[10pt, a4paper]{amsart}
\usepackage{amssymb}
\usepackage{times}
\usepackage{amsmath}
\usepackage{amsthm}
\usepackage{bbm}
\usepackage{mathrsfs}

\usepackage{enumitem}
\setenumerate{label={\rm (\alph{*})}}
\usepackage{mathtools}
\usepackage{tikz}
\usepackage{esint}
\usepackage{bm}
\usepackage{multirow}

\usepackage{graphicx}

\usepackage{geometry}
\usepackage{resmes}

\numberwithin{equation}{section}

\newtheorem{theorem}{Theorem}[section]
\newtheorem{lemma}[theorem]{Lemma}
\newtheorem{proposition}[theorem]{Proposition}

\newtheorem{corollary}[theorem]{Corollary}

\newtheorem{definition}[theorem]{Definition}

\theoremstyle{definition}
\newtheorem{example}[theorem]{Example}

\newtheorem{remark}[theorem]{Remark}

\numberwithin{equation}{section}

\usepackage{color}
\usepackage[colorlinks=true, linktocpage=true, linkcolor=red!70!black, citecolor=green!50!black, urlcolor=blue!50!black]{hyperref}

\def\XXint#1#2#3{{\setbox0=\hbox{$#1{#2#3}{\int}$ }
		\vcenter{\hbox{$#2#3$ }}\kern-.6\wd0}}

\newcommand{\dashint}{\fint}
\newcommand{\mres}{\mathbin{\vrule height 1.6ex depth 0pt width
0.13ex\vrule height 0.13ex depth 0pt width 1.3ex}}

\newcommand{\bv}{\operatorname{BV}}

\newcommand{\dif}{\operatorname{d}}
\newcommand{\Radonfin}{\mathrm{RM}_{\mathrm{fin}}(\Omega;\R^{N\times n})}

\newcommand{\D}{\mathrm{D}}
\newcommand{\spt}{\operatorname{spt}}
\newcommand{\N}{\mathbb{N}}

\newcommand{\R}{\mathbb{R}}

\newcommand{\locc}{\operatorname{loc}}

\newcommand{\dista}{\operatorname{dist}}

\newcommand{\lebe}{\operatorname{L}}
\newcommand{\sobo}{\operatorname{W}}

\newcommand{\hold}{\operatorname{C}}
\renewcommand{\dif}{\operatorname{d}\!}
\newcommand{\ball}{\operatorname{B}}

\newcommand{\eps}{\varepsilon}

\newcommand{\norm}[1]{\left \lVert #1 \right \rVert}
\newcommand{\abs}[1]{\left \lvert #1 \right \rvert}

\begin{document}
\title[$\sobo^{1,1}$--Regularity for the Dirichlet Problem on BV]{Gradient integrability and absolute continuity  \\ for the Dirichlet Problem on BV}
\author[L. Fußangel]{Lukas Fußangel}
\address{(L. Fu\ss angel) Department of Mathematics and Statistics, University of Konstanz, Universit\"{a}tsstraße 10, 78464 Konstanz, Germany}
\email{lukas.fussangel@uni-konstanz.de}
\author[F. Gmeineder]{Franz Gmeineder}
\address{(F. Gmeineder) Department of Mathematics, Technical University of Darmstadt, Schlossgartenstrasse 7, 64289 Darmstadt, Germany}
\email{gmeineder@mathematik.tu-darmstadt.de}
\author[H. T. Nguyen]{Hieu T. Nguyen}
\address{(H. T. Nguyen) Department of Mathematics, University of Wisconsin-Madison, 480 Lincoln Dr., Madison, WI 53706, USA}
\email{htnguyen34@wisc.edu}

\date{\today}

\begin{abstract}
The ellipticity of the area or minimal surface integrand is well known to mark a critical threshold for the convex Dirichlet problem with general linear growth, in turn being studied in relaxed formulations on the space BV of functions of bounded variation. While conditions for $\sobo^{1,1}$--regularity of relaxed minimizers typically rely on additional a priori $\lebe^{\infty}$--assumptions and quantitative compactness estimates, we establish the first fully unconditional $\sobo^{1,1}$--regularity assertions for the sharp range of ellipticity. These results are embedded into a finer scale of ellipticity than studied in previous contributions, and allow for very fine--tuned compactness gains visible only on the level of generalized gradient Young measures. This provides the first systematic link between ellipticity and the exclusion of certain concentration effects. Lastly, our findings are  shown to yield the best available Hausdorff dimension estimates for the singular set, that is, the set of points in whose neighbourhoods relaxed minimizers are not of class $\hold^{1,\alpha}$. By not relying on higher integrability estimates for the gradients, the underlying methods should also be of independent interest in superlinear growth scenarios.

\end{abstract}
\maketitle
\setcounter{tocdepth}{1}
\tableofcontents

\section{Introduction}
\subsection{Aims and scope} Let $\Omega\subset\R^{n}$ be open and bounded with Lipschitz boundary, $n\geq 2$. One of the central questions in the multidimensional Calculus of Variations is the study of (local) minimizers of integral functionals 
\begin{align}\label{eq:functional}
\mathscr{F}[u;\Omega]\coloneqq \int_{\Omega}F(\nabla u)\dif x,\qquad u\colon\Omega\to\R^{N}, 
\end{align}
where $F\colon \R^{N\times n}\to\R$ is a suitable convex energy density. Subject to certain Dirichlet data $u_{0}$, it is clear that the minimization of $\mathscr{F}[-;\Omega]$ requires a certain growth behaviour of $F$. It is then customary to assume that $F$ has polynomial growth, meaning that there exists $1\leq p<\infty$ such that  
\begin{align}\label{eq:growth}
c_{1}|z|^{p}-c_{2}\leq F(z)\leq c_{3}(1+|z|^{p})\qquad\text{for all}\;z\in\R^{N\times n}, 
\end{align}
where $c_{1},c_{2},c_{3}>0$ are constants. Subject to \eqref{eq:growth} and Dirichlet data $u_{0}\in\sobo^{1,p}(\Omega;\R^{N})$, the direct method easily establishes the existence of solutions for the variational principle
\begin{align}\label{eq:variational}
\text{to minimize}\;\;\;\mathscr{F}[u;\Omega]\qquad\text{over}\;u\in \sobo_{u_{0}}^{1,p}(\Omega;\R^{N})\coloneqq u_{0}+\sobo_{0}^{1,p}(\Omega;\R^{N})
\end{align}
if $1<p<\infty$, and they are unique provided $F$ is even strictly convex; see, e.g., \cite[Prop. 2.10]{Rindler}. 

It is well known that, in general, none of these conclusions persist if $p=1$, a case that we shall refer to as \emph{linear growth} and which includes the area integrand $F(z)=\langle z\rangle\coloneq\sqrt{1+|z|^{2}}$ as a special case. Indeed, in this situation, the underlying space $\sobo^{1,1}(\Omega;\R^{N})$ is non-reflexive, and gradients of minimizing sequences might concentrate on lower dimensional subsets. The underlying lack of sequential weak compactness can be overcome by passing to the space $\bv(\Omega;\R^{N})$ of \emph{functions of bounded variation}. The latter consists of all maps $u\in\lebe^{1}(\Omega;\R^{N})$ for which their distributional gradients can be represented by finite $\R^{N\times n}$--valued Radon measures, in formulas $\D u\in\Radonfin$. While this restores compactness (more precisely, with respect to weak*-compactness on $\bv(\Omega;\R^{N})$, see \S \ref{sec:BV}), the distributional gradient $\D u$ of a generic $\bv$--map $u$ might have non-trivial singular part with respect to $\mathscr{L}^{n}$. Hence, to admit general $\bv$-maps into a suitable reformulation of \eqref{eq:variational}, the functional $\mathscr{F}[-;\Omega]$ from \eqref{eq:functional} needs to be \emph{relaxed} or extended to $\bv(\Omega;\R^{N})$ by lower semicontinuity. By convexity of $F$, the requisite relaxation is given by 
\begin{align}\label{eq:relaxedfunctional}
\begin{split}
\overline{\mathscr{F}}_{u_{0}}^{*}[u;\Omega] = \int_{\Omega}& F(\nabla u)\,\dif x  + \int_{\Omega}F^{\infty}\Big(\frac{\dif\D^{s}u}{\dif|\D^{s}u|} \Big)\dif|\D^{s}u| \\ & + \int_{\partial\Omega}F^{\infty}(\mathrm{tr}_{\partial\Omega}(u_{0}-u)\otimes\nu_{\partial\Omega})\dif\mathscr{H}^{n-1},\qquad u\in\bv(\Omega;\R^{N}), 
\end{split}
\end{align}
see \cite{GiaquintaModicaSoucek79,GoffmanSerrin64,RESHETNYAK68}. In \eqref{eq:relaxedfunctional}, we employed the Lebesgue--Radon--Nikod\'{y}m decomposition 
\begin{align}\label{eq:LRNdecomp}
\D u=\D^{a}u + \D^{s}u =\nabla u\mathscr{L}^{n}+\frac{\dif\D^{s}u}{\dif|\D^{s}u|}|\D^{s}u|
\end{align}
of $\D u$ into its absolutely continuous and singular parts with respect to $\mathscr{L}^{n}$. Moreover, the \emph{recession function} $F^{\infty}(z)\coloneqq \lim_{t\searrow 0}tF(\frac{z}{t})$ measures the slope of $F$ at infinity, and is well-defined by convexity and linear growth of $F$. Lastly, $\mathrm{tr}_{\partial\Omega}\colon\bv(\Omega;\R^{N})\to\lebe^{1}(\partial\Omega;\R^{N})$ denotes the trace operator as usual, and we refer the reader to \S\ref{sec:BV} for more detail. 

\medskip

In the following, we shall refer to any $u\in\bv(\Omega;\R^{N})$ with $\overline{\mathscr{F}}_{u_{0}}^{*}[u;\Omega]\leq\overline{\mathscr{F}}_{u_{0}}^{*}[v;\Omega]$ for all $v\in\bv(\Omega;\R^{N})$ as \emph{generalized or relaxed minimizer} (subject to the datum $u_{0}$). The set of all generalized minimizers is denoted by $\mathrm{GM}(F;u_{0})$. It is then possible to show that, under the above conditions, relaxed minimizers always exist, and that one has the \emph{consistency} or \emph{no-gap relation} 
\begin{align}\label{eq:nogap}
\inf_{\sobo_{u_{0}}^{1,1}(\Omega;\R^{N})}\mathscr{F}[-;\Omega] = \min_{\bv(\Omega;\R^{N})}\overline{\mathscr{F}}_{u_{0}}^{*}[-;\Omega], 
\end{align}
see \cite[Thm. A.3]{Bildhauer03}. 
The identity \eqref{eq:nogap} identifies $\overline{\mathscr{F}}_{u_{0}}^{*}[-;\Omega]$ as the correct extension of $\mathscr{F}[-;\Omega]$ from $\sobo_{u_{0}}^{1,1}(\Omega;\R^{N})$ to $\bv(\Omega;\R^{N})$; as an important special case, setting $F(z)=\langle z \rangle\coloneqq \sqrt{1+|z|^{2}}$, the passage to $\overline{\mathscr{F}}_{u_{0}}^{*}[-;\Omega]$ yields the relaxed formulation of the (non-parametric) minimal surface problem, see, e.g., Ambrosio et al. \cite{AmbrosioFuscoPallara} and Giusti \cite{Giusti84}. 

In this context, one of the leading questions in the study of linear growth problems is which ellipticity conditions on $F$ lead to the absence of the singular parts $\D^{s}u$ of relaxed minimizers in \eqref{eq:LRNdecomp}, and so to their $\sobo^{1,1}$-regularity. The main objective of the present paper is to give the first unconditional $\sobo^{1,1}$--regularity criterion for the optimal range of ellipticity imposed on the integrands $F$, and to take this as a starting point for precise improvements of the available results. To this end, we begin by revisiting the underlying notion of ellipticity and available regularity results. 

\subsection{$\mu$-ellipticity, $(p,q)$--growth and Sobolev regularity}\label{sec:mu_p,q_Sobolev_reg_intro} Integrands $F\in\hold^{2}(\R^{N\times n})$ of linear growth typically share a degenerate elliptic behaviour, meaning that the eigenvalue or ellipticity ratio $\mathscr{R}_{F}$ satisfies 
\begin{align}\label{eq:ellipticityratio}
\limsup_{|z|\to\infty}\mathscr{R}_{F}(z)\coloneqq \limsup_{|z|\to\infty}\frac{\text{largest eigenvalue of $\nabla^{2} F(z)$}}{\text{smallest eigenvalue of $\nabla^{2} F(z)$}}=\infty.
\end{align}
Following De Filippis and Mingione \cite{DEFILIPPIS23,DEFMIN25}, one also calls such integrands \emph{non-uniformly elliptic}. To quantify the precise degeneration of the ellipticity ratio, it is customary to say that $F\in\hold^{2}(\R^{N\times n})$ is $\mu$--\emph{elliptic}, $\mu>1$, if there exist constants $0<\lambda\leq\Lambda<\infty$ with
\begin{align}\label{eq:muelliptic}
\lambda\langle z\rangle^{-\mu}|\xi|^{2}\leq \langle \nabla^{2}F(z)\xi,\xi\rangle \leq \Lambda\langle z\rangle^{-1}|\xi|^{2}\qquad\text{for all}\;z,\xi\in\R^{N\times n}. 
\end{align}
This notion, being connected to Bernstein's genre \cite{Bernstein1912}, has been systematically introduced in \cite{FuchsMingione2000} for nearly linear growth and in \cite{BildhauerFuchs02} for linear growth problems; see also Bildhauer's monograph \cite{Bildhauer03}. Such problems sit at the very endpoint of the scale of nearly linear growth integrands as studied intensively in recent contributions; see, e.g., \cite{DeFilippisDeFilippisHasto2026,DeFilippisMingione2023DoublePhase,DeFilippisPiccinini24}. For future reference, we remark that the area integrand $F=\langle\cdot\rangle$ is $\mu=3$--elliptic.

The $\sobo^{1,1}$-regularity of generalized minimizers is usually approached by establishing uniform $\lebe_{\locc}^{\psi}$--bounds for the gradients of carefully constructed minimizing sequences, where $\psi\colon \R_{\geq 0}\to\R_{\geq 0}$ is a superlinear Young function in the sense that 
\begin{align}\label{eq:superlinear}
\limsup_{z\to\infty}\frac{\psi(z)}{z}=\infty. 
\end{align}
This approach to the qualitative $\sobo^{1,1}$-regularity as, for instance,  employed in \cite{BeckSchmidt13,Bildhauer02,Bildhauer03two-dimensional,Bildhauer03} (see also \cite{BeckGmeinederSchaeffner25,FussangelPriyasadStephan26,GmeinederKristensen19BD,Gmeineder20BD,BeckEitlerGmeineder24}), is \emph{quantitative} in the sense that the local weak compactness of gradients in $\lebe^{1}$ is a consequence of quantitative higher integrability estimates. Such strategies are closely related with those yielding higher gradient integrability for convex problems of $(p,q)$-growth as introduced by Marcellini
 \cite{MARCELLINI89,Marcellini91}; see also Mingione et al. \cite{EspositoLeonettiMingione99,ESPLEOMIN04,MINGIONE06Dark} and \cite{BELSCH20,BELSCH24,Bildhauer03,CarozzaKristensenPasarelli,DEFKOCKRI24,SCHAEFFNER21,SCHAEFFNER24} for an incomplete list. As a general paradigm, such a quantitative higher gradient integrability either requires a dimensional balance between $p$ and $q$ of the form $\frac{q}{p}<1+\theta(n)$ with $\lim_{n\to\infty}\theta(n)=0$, or a dimension independent bound $q\leq p+2$ for a priori locally bounded minimizers. 
 
 A similar balance is required for linear growth problems with $\mu$-elliptic integrands. If $1<\mu<1+\frac{2}{n}$, then $\mathrm{GM}(F;u_{0})\subset\sobo^{1,1}(\Omega;\R^{N})\cap\sobo_{\locc}^{1,q}(\Omega;\R^{N})$ for some $q=q(n,\mu)>1$, while still  
 \begin{align}\label{eq:LlogLimprov}
 \mathrm{GM}(F;u_{0})\cap\lebe_{\locc}^{\infty}(\Omega;\R^{N})\subset\sobo^{1,1}(\Omega;\R^{N})\cap\sobo_{\locc}^{1,\lebe\log^{2}\lebe}(\Omega;\R^{N})
 \end{align}
 for $1+\frac{2}{n}\leq\mu \leq 3$ (see \cite{BeckSchmidt13,Bildhauer02,SCHMIDTHabil}), and we refer the reader to \S\ref{sec:BV} for the underlying conventions on Orlicz spaces. For the sake of completeness, we remark that the right-hand side of \eqref{eq:LlogLimprov} can be improved to $\sobo^{1,1}(\Omega;\R^{N})\cap\sobo_{\locc}^{1,q}(\Omega;\R^{N})$ for some $q>1$ if $\mu<3$, see, e.g., \cite[Thm. 4.13]{BeckEitlerGmeineder24}. On the other hand, subject to linear growth and \eqref{eq:muelliptic}, the recent contribution \cite{Gmeineder2026} shows that $\sobo^{1,1}$--regularity cannot be expected for $\mu>3$, not even for locally bounded relaxed minimizers. 
 \subsection{Main results} 
 The aforementioned results reveal two crucial gaps. First, the $\sobo^{1,1}$--regularity of relaxed minimizers is a \emph{qualitative} regularity result. In order to reach the full range $1<\mu\leq 3$ limited by the ellipticity of the area--integrand, all of the presently available quantitative methods in the sense of \S\ref{sec:mu_p,q_Sobolev_reg_intro} do rely on a priori $\lebe^{\infty}$--assumptions on the relaxed minimizers. It is folklore that, solely assuming $\mu=3$--ellipticity, relaxed minimizers need not be locally bounded unless strong structural hypotheses are fulfilled; see, e.g., \cite[\S 4]{BeckSchmidt13} and \cite{BeckSchmidt15,Bildhauer03,BildhauerFuchsMuellerZhong2018} for such radial or \emph{Uhlenbeck--type} structures and slight weakenings thereof. However, as shall be motivated below by basic heuristics on the fine properties of $\bv$-functions (see \eqref{eq:finitemax}), it is natural to conjecture that the $\sobo^{1,1}$--regularity of relaxed minimizers is independent of any such additional assumptions. 

 Secondly, under an additional $\lebe_{\locc}^{\infty}$--hypothesis, the results displayed after \eqref{eq:LlogLimprov} reveal an  unnatural discontinuity in the integrability of gradients when passing from $\mu\leq 3$ to $\mu>3$. In fact, if $\mu\leq 3$, then $\D u=\nabla u\mathscr{L}^{n}\mres\Omega(\ll\mathscr{L}^{n}\mres\Omega)$ with $\nabla u\in\lebe\log^{2}\lebe_{\locc}(\Omega;\R^{N\times n})$, and $\D u\not\ll\mathscr{L}^{n}\mres\Omega$ in general if $\mu>3$. This, in turn, motivates the introduction of the following more fine--tuned scale of degenerate ellipticity, which allows to close both gaps in a precise way. 
\begin{definition}[$(\mu,\log^{\alpha})$--ellipticity]\label{eq:mulogalpha}
Let $\mu>1$ and $\alpha \geq 0$. We say that $F\in\hold^{2}(\R^{N\times n})$ is \emph{$(\mu,\log^{\alpha})$--elliptic} if there exist constants $0<\lambda\leq\Lambda<\infty$ such that 
\begin{align}\label{eq:muellipticlog}
\lambda\langle z\rangle^{-\mu}(1+\log^{\alpha}(\langle z\rangle))^{-1}|\xi|^{2}\leq \langle \nabla^{2} F(z)\xi,\xi\rangle \leq \Lambda\langle z\rangle^{-1}|\xi|^{2}\qquad\text{for all}\;z,\xi\in\R^{N\times n}. 
\end{align}
\end{definition}
Clearly, the standard $\mu$-ellipticity from \eqref{eq:muelliptic} is recovered from \eqref{eq:muellipticlog} by setting $\alpha=0$. Our first main theorem answers the first of the above questions affirmatively in terms of this finer scale:
\begin{theorem}[Unconditional $\sobo^{1,1}$--regularity]\label{thm:main1}
 Let $1<\mu\leq 3$ and $0 \leq \alpha\leq 2$. Then, for any $(\mu,\log^{\alpha})$--elliptic integrand $F\in\hold^{2}(\R^{N\times n})$ of linear growth, we have 
\begin{align}\label{eq:velbert}
\mathrm{GM}(F;u_{0})\subset\sobo^{1,1}(\Omega;\R^{N}). 
\end{align}
Moreover, for any $u\in\mathrm{GM}(F;u_{0})$, \emph{every recovery sequence converges to $u$ strongly in $\sobo_{\locc}^{1,1}(\Omega;\R^{N})$}. Here, a \emph{recovery sequence} is a sequence $(u_{j})\subset\sobo_{u_{0}}^{1,1}(\Omega;\R^{N})$ such that $u_{j}\stackrel{*}{\rightharpoonup} u$ in the weak*--sense on $\bv(\Omega;\R^{N})$ and $\overline{\mathscr{F}}_{u_{0}}^{*}[u;\Omega]=\lim_{j\to\infty}\mathscr{F}[u_{j};\Omega]$. 
\end{theorem}
The preceding theorem generalizes the available results in various ways. As mentioned above, it provides the first $\sobo^{1,1}$--regularity result without lower order higher integrability hypotheses. Thus, for the Dirichlet problem on $\bv$ and in conjunction with \cite{Gmeineder2026}, it \emph{sharply answers the $\sobo^{1,1}$--regularity problem} in the scale of $\mu$--elliptic integrands; previous results for Neumann--type problems \cite{BeckBulicekGmeineder20} trivialize and do not apply here. In view of \S \ref{sec:mu_p,q_Sobolev_reg_intro}, our method must not rely on quantitative higher integrability statements such as $u\in\lebe_{\locc}^{\infty}(\Omega;\R^{N})$. From a heuristic perspective, one can argue that such an a priori--$\lebe_{\locc}^{\infty}$--hypothesis should be indeed independent of the $\sobo^{1,1}$-regularity of relaxed minimizers: Namely, for any $u\in\bv_{\locc}(\Omega;\R^{N})$, $|\D^{s}u|$--a.e. $x_{0}\in\Omega$ satisfies 
\begin{align}\label{eq:finitemax}
 \limsup_{r\searrow 0}\dashint_{\ball_{r}(x_{0})}|u|\dif x  \coloneqq \limsup_{r\searrow 0}\frac{1}{\mathscr{L}^{n}(\ball_{r}(x_{0}))}\int_{\ball_{r}(x_{0})}|u|\dif x <\infty,
\end{align}
which follows from De Giorgi's  structure theorem or by even easier means; see the discussion after \eqref{eq:RN} or \cite[Lems. 3.75 and 3.76]{AmbrosioFuscoPallara}. In other words, the singular part of the gradient is concentrated on points where the function itself remains bounded in a weak, averaged sense. Theorem \ref{thm:main1} asserts that exactly this is the case, namely that the $\sobo^{1,1}$-regularity does not rely on a boundedness assumption.

The claimed $\sobo^{1,1}$--regularity is achieved by a novel method based on slicing for very weak quantities $\Phi(\nabla v)$ with merely monotonously increasing maps $\Phi$, see \S\ref{sec:slicing_thm} and Theorem \ref{thm:phi-sclicing}. This shall be referred to as \emph{monotone slicing}. Here, the potentially very slow growth of $\Phi$ makes this independent result accessible for \emph{certain} recovery sequences. Their somewhat intricate construction, essentially due to \cite{BeckEitlerGmeineder24,BeckSchmidt13,FussangelPriyasadStephan26,Gmeineder20BD,SCHMIDTHabil}, shall be recalled in \S\ref{sec:Ekeland}. The weakest possible quantity $\Phi$ is governed by $(3,\log^{2})$--ellipticity, see also Lemma \ref{lem:optimality}, and will then lead to the proof of the $\sobo^{1,1}$--regularity assertion of Theorem \ref{thm:main1} in \S \ref{sec:unconditional}. For the sake of completeness, note that if $1<\mu<3$, then \eqref{eq:velbert} holds for any $\alpha \ge 0$, whereas the upper bound $\alpha \leq 2$ is only necessary at the limiting exponent $\mu=3$. 

To the best of our knowledge, not even the strong convergence in $\sobo_{\locc}^{1,1}(\Omega;\R^{N})$ of \emph{one} recovery sequence seems to be known for $1<\mu\leq 3$ in general; the only available result of this type is due to \cite[Prop. 5.16]{BeckGmeinederSchaeffner25} in the parameter range $1<\mu<1+\frac{2}{n}$ if $n\geq 3$ and $1<\mu\leq 3$ if $n=2$. The proof in \cite{BeckGmeinederSchaeffner25} uses a quantitative higher integrability result which, in view of \S\ref{sec:mu_p,q_Sobolev_reg_intro}, cannot be employed to yield the full range $1<\mu\leq 3$. In the critical regime $1+\frac{2}{n}\leq \mu\leq 3$, previous approaches \cite{BeckSchmidt13,Bildhauer02} only yield weak convergence in certain superlinear Orlicz--Sobolev spaces. However, this in itself does not suffice for the claimed improved convergence; see Remark \ref{rem:wuppertal}.

\medskip

As a conceptual novelty, the present paper seems to be the first contribution that systematically explores the connection between degenerate ellipticity and generalized gradient Young measures for linear growth functionals.  In this context, the only contribution that we are aware of is \cite[Rem. 4.5]{GmeinederKristensen19} by Kristensen and the second named author, commenting on the impact of first order Caccioppoli--type inequalities and to be systematized in \S\ref{sec:cacc} below. Generalized gradient Young measures, to be recalled in \S\ref{sec:young_measures}, also underlie the second part of Theorem \ref{thm:main1}, see Theorem \ref{thm:energy} and Corollary \ref{cor:energy}. 

This machinery allows us to draw a very precise picture of the impact of the single ingredients in the overall $\sobo^{1,1}$--regularity proof, which we state for $\mu$--ellipticity for simplicity: The $\mu$-ellipticity yields well known weighted or degenerate second order bounds, see Lemma \ref{lem:weighted_second_order} with $\alpha=0$. This puts us in a position to employ Theorem \ref{thm:phi-sclicing} on monotone slicing. In parallel, a refinement of the method underlying Theorem \ref{thm:phi-sclicing} yields $\langle\nu_{x}^{\infty},\mathrm{id}\rangle=0$ $\lambda_{\nu}$--a.e. in $\Omega$, see Theorem \ref{thm:phi-slicingII}. Still, in the framework of Theorem \ref{thm:phi-sclicing}, $\nu_{x}$ need not equal $\delta_{\nabla u(x)}$ for $\mathscr{L}^{n}$--a.e. $x\in\Omega$. The latter is examined in detail in Examples \ref{ex:Youngmeas0}--\ref{ex:Youngmeas2}.

The degenerate second order bounds, however, give us more. This fine improvement displayed in Theorem \ref{thm:degsecoder} is visible on the level of certain defect measures to be introduced in \S\ref{sec:interpreteYoung}. Indeed, the degenerate second order bounds yield $\D^{s}u=0$, $\nu_{x}=\delta_{\nabla u(x)}$ for $\mathscr{L}^{n}$--a.e. $x\in\Omega$ \emph{and} $\nabla u_{j}\to\nabla u$ $\mathscr{L}^{n}$--a.e. for a non--relabelled subsequence. The limitations of Theorem \ref{thm:degsecoder} are discussed in Examples \ref{ex:youngmeas3}--\ref{ex:youngmeas4}, and specifically show that degenerate second order bounds \emph{do not} imply $u_{j}\to u$ in $\sobo_{\locc}^{1,1}(\Omega;\R^{N})$ even for a subsequence. Returning to $(\mu,\log^{\alpha})$--ellipticity, the missing ingredients for Theorem \ref{thm:main1} then are the energy convergence results from Theorem \ref{thm:energy} and Corollary \ref{cor:energy}, yielding stronger results \emph{subject} to $\D^{s}u=0$. Since the latter is eventually a consequence of the degenerate second order bounds, one thus obtains the following hierarchy for the overall $\sobo^{1,1}$--regularity proof:
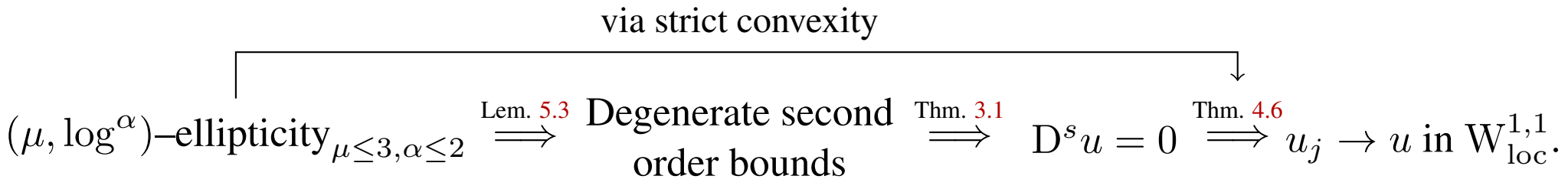
\begin{center}
\vspace{0.1cm}
\begin{tikzpicture}
\node at (-4,0) {$(\mu,\log^{\alpha})\text{--ellipticity}_{\mu\leq 3,\alpha\leq 2}$};
\node at (-1.5,0) {$\Longrightarrow$};
\node at (0.35,0.2) {Degenerate second};
\node at (0.35,-0.2) {order bounds};
\node at (2.25,0) {$\Longrightarrow$};
\node at (3.5,0) {$\D^{s}u=0$};
\node at (4.65,0) {$\Longrightarrow$};
\node at (6.25,0) {$u_{j}\to u$ in $\sobo_{\locc}^{1,1}$.};
\draw[->,black] (-4,0.35) -- (-4,0.75) -- (4.65,0.75) -- (4.65,0.5);
\node at (2.25,0.25) {\tiny Thm. \ref{thm:phi-sclicing}};
\node at (-1.5,0.25) {\tiny Lem.  \ref{lem:weighted_second_order}};
\node at (4.65,0.25) {\tiny Thm. \ref{thm:energy}};
\node at (0.35,1) {\small via strict convexity};
\end{tikzpicture}
\vspace{0.1cm}
\end{center}

The $\sobo^{1,1}$--regularity result from Theorem \ref{thm:main1} works without $\lebe^{\infty}$--hypotheses even in the borderline case $\mu=3$. Returning to the second question posed at the beginning of this section, it is thus natural to ask whether an additional $\lebe_{\locc}^{\infty}$--hypothesis can restore some continuity of the gradient integrability provided one passes to the finer scale of $(\mu,\log^{\alpha})$--ellipticity. In this regard, we have: 
\begin{theorem}[Improved $\lebe_{\locc}^{\infty}$--conditional $\sobo^{1,1}$--regularity]\label{thm:main2_logarithmic_gain}
	Let $0\leq \alpha \leq 2$. Then, for any $(3,\log^{\alpha})$--elliptic integrand $F\in\hold^{2}(\R^{N\times n})$ of linear growth and any $u \in \mathrm{GM}(F; u_0) \cap \lebe_{\locc}^\infty(\Omega; \R^N)$, we have
	\begin{align}\label{eq:finescale}u\in\sobo^{1,1}(\Omega;\R^{N})\;\;\;\text{and}\;\;\;\nabla u \in \lebe \log^{2-\alpha}\lebe_{\locc}(\Omega;\R^{N\times n}).
    \end{align}
More precisely, we have with $\mathfrak{g}(z)=(1+\log(\langle z\rangle))^{1-\alpha/2}$ that
\begin{align}\label{eq:cremefraiche}
\mathfrak{g}(\nabla u)\in\sobo_{\locc}^{1,1}(\Omega)\;\;\;\text{and}\;\;\;\frac{|\nabla (\mathfrak{g}(\nabla u))|^{2}}{\langle\nabla u\rangle}\in\lebe_{\locc}^{1}(\Omega;\R_{\geq 0}), 
\end{align}
and there exists a constant $c=c(c_{1},c_{2},c_{3},\alpha,\mathrm{Lip}(F),N,n)>0$  such that 
\begin{align}\label{eq:haveto}
\begin{split}
\int_{\ball_{R/2}(x_{0})}(1+\log(\langle\nabla u\rangle))^{2-\alpha}|\nabla u|\dif x  & \leq c\Big(1+ \frac{\|u\|_{\lebe^{\infty}(\ball_{R}(x_{0}))}}{R} \Big)\int_{\ball_{R}(x_{0})}(1+|\nabla u|)\dif x \\  & + c\,\|u\|_{\lebe^{\infty}(\ball_{R}(x_{0}))}^{2}\int_{\ball_{R}(x_{0})}\frac{|\nabla (\mathfrak{g}(\nabla u))|^{2}}{\langle\nabla u\rangle}\dif x
\end{split}
\end{align}
holds for all $x_{0}\in\Omega$ and $0<R<\dista(x_{0},\partial\Omega)$.
\end{theorem}
Note that \eqref{eq:finescale} precisely fills the gap between the case of $3$-elliptic integrands (that is, $\alpha =0$) and the limit case of $(3, \log^2)$-elliptic integrands, for which \eqref{eq:finescale} reduces to $\lebe^{1}$--integrability. More precisely, for $\alpha=0$, Theorem \ref{thm:main2_logarithmic_gain} recovers the previous result displayed in \eqref{eq:LlogLimprov}, while for $\alpha>0$ our result shows precisely how the integrability gain decays. The regularity and the estimate \eqref{eq:cremefraiche} moreover seem to be the first results of this kind even in the full classical regime $1<\mu\leq 3$, where we note that any $\mu<3$--elliptic integrand is $3$--elliptic. It might be of independent interest to note that our proof in \S\ref{sec:integrability_gain} comes with technical simplifications, primarily due to the $\sobo^{1,1}$--regularity that is available by Theorem \ref{thm:main1}. Indeed, this allows us to directly test the Euler--Lagrange equation satisfied by relaxed minimizers and does not require discrete approximations in weighted spaces as employed in \cite{BeckEitlerGmeineder24,BeckSchmidt13,SCHMIDTHabil}. In these contributions, a technical key difficulty is that the underlying Ekeland--type vanishing viscosity sequences need to preserve the $\lebe^{\infty}$--bounds satisfied by the relaxed minimizers. Crucially, our proof in \S\ref{sec:integrability_gain} establishes that this is \emph{not required} for Theorem \ref{thm:main2_logarithmic_gain}.

\medskip

As a general principle and returning to the classical assumption \eqref{eq:muelliptic}, the present paper furnishes the idea that $\mu$--ellipticity still allows to control very weak quantities such as $\log(\langle\nabla u\rangle)$ or $\nabla u/\langle\nabla u\rangle$. While the first one gives very weak control on the size of singularities of $\nabla u$, the second one yields crucial information on their direction. In this regard, the method of proof of Theorems \ref{thm:main1} or \ref{thm:main2_logarithmic_gain} can moreover be used to improve the Hausdorff dimension of the singular set $\Sigma_{u}\coloneqq \Omega\setminus\mathrm{Reg}_{u}$ of relaxed minimizers; see \cite{Beck,Giusti,MINGIONE06Dark} for the general background. Let us recall that, for any $u\in\mathrm{GM}(F;u_{0})$, the \emph{regular set} is defined by  
\begin{align}\label{eq:regularset}
\mathrm{Reg}_{u} & \coloneqq \{x_{0}\in\Omega\colon\;u\;\text{is of class $\hold^{1,\alpha}$ in a neighbourhood of $x_{0}$ for any $0<\alpha<1$}\}.
\end{align}
Partial regularity, in the convex context due to Anzellotti and Giaquinta \cite{AnzellottiGiaquinta88} (see also \cite{Gmeineder20BD,GmeinederKristensen19,GmeinederKristensen2024pq,Li22,Schmidt14,Schmidt2014} for extensions in the linear growth case), asserts that $\mathrm{Reg}_{u}$ is relatively open in $\Omega$ and that $\mathscr{L}^{n}(\Sigma_{u})=0$. It is then of central importance to give quantitative bounds on the Hausdorff dimension $\dim_{\mathscr{H}}(\Sigma_{u})$, and here we have the following result. 
\begin{theorem}[Hausdorff dimension bounds on $\Sigma_{u}$]\label{thm:main3}
Let $1<\mu\leq 3$, and let $F\in\hold^{2}(\R^{N\times n})$ be a $\mu$--elliptic integrand of linear growth. Then, for any $u\in\mathrm{GM}(F;u_{0})$, its singular set $\Sigma_{u}$ satisfies the \emph{Hausdorff dimension bound} 
\begin{align}\label{eq:hausbound}
\dim_{\mathscr{H}}(\Sigma_{u})\leq \begin{cases}
    n-2&\;\text{if}\;1<\mu\leq 2, \\ 
    n- \frac{2}{\mu-1}&\;\text{if}\;2\leq\mu\leq 3. 
\end{cases}
\end{align}
In addition, we have $\mathscr{H}^{n-1}(\Sigma_{u}) = 0$ provided that $\mu=3$.
\end{theorem}
The assertion $\mathscr{H}^{n-1}(\Sigma_{u})=0$ cannot be extended beyond $\mu=3$, as it might then happen that $\mathscr{H}^{n-1}(\Sigma_{u})>0$, see \cite{Gmeineder2026}. Theorem \ref{thm:main3} is the \emph{first dimension reduction in the full regime $1<\mu\leq 3$} and extends the available results on dimension reduction for the singular set. Namely, for $\mu$-elliptic linear growth integrands, the best achievable dimension reduction bound so far is $\dim_{\mathscr{H}}(\Sigma_{u}) \le n-1$ if $1 < \mu \leq \frac{n}{n-1}$ for $n \ge 3$ and if $1 < \mu <2$ in the case $n=2$, with the upper bound improving to $\mu \le 2$ for locally bounded minimizers, see \cite{BeckSchmidt13,BFMT2016,Gmeineder20BD} and Remark \ref{rem:Hausdorff_strategy}.  Related results in similar contexts, including more general growth conditions and non-autonomous integrands, can be found, e.g., in \cite{BeckGmeinederSchaeffner25,DeFilippisKristensenMingioneStrong26,FussangelPriyasadStephan26,Gmeineder20BD,KristensenMingione06,Mingione03,Mingione2003b}. As a conceptual novelty, however, our proof does \emph{not only} work from a quantitative control of weak quantities (see, e.g., \eqref{eq:cremefraiche}, which is fulfilled irrespective of $\lebe_{\locc}^{\infty}$--hypotheses). Instead, it exploits the behaviour at common Lebesgue points of different nonlinear functions of the weak gradients via blow--up in conjunction with excess estimates; see \S\ref{sec:dimred} for the detailed argument.

\subsection{Structure of the paper}
In \S\ref{sec:prelims}, we fix notation and collect background definitions and results for the main part. In \S\ref{sec:slicing_thm}, we provide the key $\sobo^{1,1}$--regularity theorem that shall underlie the proofs of Theorems \ref{thm:main1}--\ref{thm:main3}, and examine its precise impact on compactness on the level of generalized gradient Young measures. This is continued subject to gradually stronger assumptions, in turn being available in regularity proofs, in \S\ref{sec:degsecorder}. \S\ref{sec:Ekeland} collects the important background construction of suitable approximating sequences, which eventually leads to the proofs of Theorems \ref{thm:main1}--\ref{thm:main3} in \S\ref{sec:proofsmain}. In \S\ref{sec:cacc}, we conclude the paper by comparing the impact of different Caccioppoli inequalities on concentration effects. 

\section{Preliminaries}\label{sec:prelims} 
\subsection{General notation}\label{sec:notation}
Throughout, and without further mentioning, $\Omega\subset\R^{n}$ denotes an open and bounded set with Lipschitz boundary, and $Q=(a_{1},b_{1})\times\dots \times (a_{n},b_{n})\Subset\Omega$ denotes a rectangular box with sides parallel to the axes; we call boxes of this type \emph{admissible}. We write $\ball_{r}(x_{0})\coloneqq \{x\in\R^{n}\colon\;|x-x_{0}|<r\}$ for the open ball of radius $r>0$ centred at $x_{0}\in\R^{n}$; $\mathbb{S}^{n-1}$ is the unit sphere in $\R^{n}$. To distinguish from balls in matrix space, we denote $\mathbb{B}_{r}(z_{0})\coloneqq \{z\in\R^{N\times n}\colon\;|z-z_{0}|<r\}$ for $z_{0}\in\R^{N\times n}$, $r>0$ and the Frobenius norm $|\cdot|$. We will use both `$\cdot$' and $\langle\cdot,\cdot\rangle$ for Euclidean and Frobenius inner  products, and their respective meanings will be clear from the context. For two vectors $a\in\R^{N}$ and $b\in\R^{n}$, their tensor product is denoted by $a\otimes b\coloneqq ab^{\top}$. 

As usual, $\mathscr{L}^{n}$ and $\mathscr{H}^{s}$ are used for the $n$--dimensional Lebesgue and the $s$-dimensional Hausdorff measures, respectively, and we abbreviate $|I|=\mathscr{L}^{1}(I)$. We moreover set $\omega_n \coloneqq \mathscr{L}^{n}(\ball_1(0))$ and write $\dim_{\mathscr{H}}(A)$ for the Hausdorff dimension of a set $A$. For an open and bounded set $U\subset\R^{n}$ and a finite-dimensional inner product space $V$, $\mathrm{RM}_{(\mathrm{fin})}(U;V)$ denotes the (finite) $V$--valued Radon measures on $U$. Moreover, we write $\mathrm{RM}^{+}(U)$ for the positive Radon measures on $U$, and $\mathrm{RM}_{1}(U)$ for the probability measures on $U$; these notions apply to closed sets $U$ too. For an $\mathscr{L}^{n}$--measurable set $U\Subset\Omega$ with $\mathscr{L}^{n}(U)>0$ and $u\in\lebe_{\locc}^{1}(\Omega;V)$, we use the standard notation
\begin{align*}
(u)_{U}\coloneqq \dashint_{U}u\dif x \coloneqq \frac{1}{\mathscr{L}^{n}(U)}\int_{U}u\dif x. 
\end{align*}
Lastly, $c>0$ denotes a generic constant whose values might change from line to line, and shall only be specified if its precise value is required. 
\subsection{Function spaces}\label{sec:BV}
We briefly collect the most important background facts on function spaces to be used in the main part. Here, we largely follow the conventions from \cite{AdamsFournier2003,AmbrosioFuscoPallara}.

\subsubsection{Functions of bounded variation} A map $u\in\lebe^{1}(\Omega;\R^{N})$ is said to be of \emph{bounded variation}, in formulas $u\in\bv(\Omega;\R^{N})$, if and only if its distributional gradient is a finite $\R^{N\times n}$--valued Radon measure; in particular, its \emph{total variation} 
\begin{align}\label{eq:totvar}
|\D u|(\Omega)\coloneqq\sup\Big\{\int_{\Omega} u \cdot \mathrm{div}(\varphi)\dif x\colon\;\varphi\in\hold_{c}^{\infty}(\Omega;\R^{N\times n}),\;\|\varphi\|_{\lebe^{\infty}(\Omega)}\leq 1 \Big\}
\end{align}
is finite. The space $\bv_{\locc}(\Omega;\R^{N})$ then is defined in the obvious way. The following lemma is a routine modification of the classical dual description of the total variation norm. 
\begin{lemma}\label{lem:totaldualweighted}
Let $u\in\bv(\Omega;\R^{N})$ and let $\varphi\in\hold_{0}(\Omega;\R_{\geq 0})$ be arbitrary. Then we have 
\begin{align}\label{eq:weighteddualTV}
\int_{\Omega}\varphi \dif|\D u| = \sup_{\substack{\psi\in\hold_{c}^{\infty}(\Omega;\R^{N\times n})\\ |\psi|\leq \varphi}} \int_{\Omega}\psi\cdot\dif\D u. 
\end{align}
\end{lemma}

On $\bv(\Omega;\R^{N})$, there are four convergences of special importance. The first convergence is the norm convergence induced by $\|u\|_{\bv(\Omega)}\coloneqq \|u\|_{\lebe^{1}(\Omega)}+|\D u|(\Omega)$ with $|\D u|(\Omega)$ from \eqref{eq:totvar}. For $u,u_{1},...\in\bv(\Omega;\R^{N})$, \emph{weak*-convergence} $u_{j}\stackrel{*}{\rightharpoonup} u$ means that $u_{j}\to u$ strongly in $\lebe^{1}(\Omega;\R^{N})$ and $\D u_{j}\stackrel{*}{\rightharpoonup}\D u$ in the sense of weak*-convergence of $\R^{N\times n}$--valued Radon measures; recall that $\mathrm{RM}_{\mathrm{fin}}(\Omega;\R^{N\times n})\cong\hold_{0}(\Omega;\R^{N\times n})'$. \emph{Strict convergence}, in turn, is the metric convergence induced by $d_{s}(u,v)\coloneqq \|u-v\|_{\lebe^{1}(\Omega)}+|\,|\D u|(\Omega)-|\D v|(\Omega)|$. Finally, \emph{area--strict convergence} means that 
\begin{align*}
u_{j}\to u\;\text{strongly in}\;\lebe^{1}(\Omega;\R^{N})\;\;\;\text{and}\;\;\;\sqrt{1+|\D u_{j}|^{2}}(\Omega)\to \sqrt{1+|\D u|^{2}}(\Omega). 
\end{align*}
Here we made use of the notation $f[\mu]$ for a convex function $f$ being applied to a vectorial measure $\mu$, see \S \ref{sec:resh} below. We then have the following weak*-compactness principle:
\begin{itemize}
    \item If $\sup_{j\in\mathbb{N}}\|u_{j}\|_{\bv(\Omega)}<\infty$, then there exists $u\in\bv(\Omega;\R^{N})$ and a subsequence $(u_{j(k)})\subset (u_{j})$ such that $u_{j(k)}\stackrel{*}{\rightharpoonup}u$. 
\end{itemize}

Now let $u\in\bv(\Omega;\R^{N})$. The Lebesgue--Radon--Nikod\'{y}m decomposition of $\D u$ reads as 
\begin{align}\label{eq:RN}
\D u = \D^{a} u + \D^{s} u = \nabla u \mathscr{L}^{n}\mres\Omega + \frac{\dif\D^{s}u}{\dif|\D^{s}u|}|\D^{s}u|, 
\end{align}
where $\D^{a}u\ll\mathscr{L}^{n}$ and $\D^{s}u\bot\mathscr{L}^{n}$. The density $\nabla u$ of the absolutely continuous part with respect to $\mathscr{L}^{n}$ shall be referred to as the \emph{approximate gradient} of $u$. The singular part $\D^{s}u$ can be split further into $\D^{s}u=\D^{j}u+\D^{c}u$. Here, $\D^{j}u\coloneqq \D^{s}u\mres J_{u}$ is the \emph{jump part}, and $J_{u}$ is the \emph{jump set}: We say that $x_{0}\in\Omega$ belongs to $J_{u}$ if there exist $\nu\in\mathbb{S}^{n-1}$ and $a,b\in\R^{N}$ with $a\neq b$ such that 
\begin{align*}
\lim_{r\searrow 0}\dashint_{\ball_{r}(x_{0})\cap\{ (x-x_{0})\cdot\nu>0\}}|u-a|\dif x = \lim_{r\searrow 0}\dashint_{\ball_{r}(x_{0})\cap\{ (x-x_{0})\cdot\nu<0\}}|u-b|\dif x = 0. 
\end{align*}
Secondly, the \emph{Cantor part} $\D^{c}u\coloneqq \D^{s}u\mres L_{u}$ is the restriction of $\D^{s}u$ to the Lebesgue points $L_{u}$ of $u$. This decomposition is discussed in detail, e.g., in \cite[Chpt. 3.9]{AmbrosioFuscoPallara}, and especially implies that the singular part $\D^{s}u$ is concentrated on the set of points $x_{0}\in\Omega$ with \eqref{eq:finitemax}. Moreover, there exists a surjective, linear and strictly continuous trace operator $\mathrm{tr}_{\partial\Omega}\colon\bv(\Omega;\R^{N})\to\lebe^{1}(\partial\Omega;\R^{N})$ such that, in particular, $\mathrm{tr}_{\partial\Omega}(u)=u|_{\partial\Omega}$ holds for all $u\in\bv(\Omega;\R^{N})\cap\hold(\overline{\Omega};\R^{N})$.

\medskip

For the main part, we shall particularly require some background on the slicing of $\bv$-functions; for more detail, see \cite[\S 3.11]{AmbrosioFuscoPallara}. For $u \in \bv(\Omega; \R^N)$ and a direction $e_i$, $i \in \{1, \dots, n\}$, we denote by $\Omega_{e_i}$ the projection of $\Omega$ onto $e_i^\perp$. For $y \in \Omega_{e_i}$, we define $\Omega_y^i\coloneqq \{t \in \R: y+ te_i \in \Omega\}$. Lastly, we write $u_y^i\colon \Omega_y^i \to \R^N$ for the function $u_y^i(t) = u(y+te_i)$. We then define the \textit{directional variation} of $u$ in direction $e_i$ on an open set $U \subset \Omega$ by
\begin{align*}
V_i(u; U)\coloneqq \sup\left \{\int_U u \cdot(\partial_i \phi) \dif x : \phi \in \hold_c^1(U; \R^N), \ \norm{\phi}_{\infty} \le 1\right\}.
\end{align*}
By the Riesz representation theorem it follows that $V_i(u; U) < \infty$ and $\abs{\D_i u}(U) = V_i(u; U)$ because the directional derivative $\D_i u$ is a finite $\R^N$-valued Radon measure.  For a Borel set $A \subset \Omega$, we set $V_i(u; A) \coloneqq \inf\{V_i(u; U): U \supset A, U \text{ open}\}$. Then we have by \cite[Cor. 2.29,\,Thm. 3.107]{AmbrosioFuscoPallara} that $\D_i u = \mathscr{L}^{n-1}\mres \Omega_{e_i} \otimes \D u_{y}^{i}$, whereby for any Borel set $A \subset \Omega$ and any $i \in \{1, \dots, n\}$ there holds
\begin{align}\label{eq:bv_slicing}
    \abs{\D_{i} u}(A) = \int_{\Omega_{e_i}} \abs{\D u_{y}^{i}}(A_y^{i}) \dif y = \int_{A_{e_i}} \abs{\D u_{y}^{i}}(A_y^{i}) \dif y. 
\end{align}

\subsubsection{The negative Sobolev space $\sobo^{-1,1}$}\label{sec:negsob} The space $\sobo^{-1,1}(\Omega; \R^N)$ is defined as the collection of all $\R^{N}$--valued distributions $T \in \mathscr D'(\Omega; \R^N)$ such that there exist $f_0, f_1, \dots, f_n \in \lebe^1(\Omega; \R^N)$ with
    \begin{align}\label{eq:W^{-1,1}_definition}
    T= f_0 + \sum_{i=1}^{n} \partial_i f_i.
    \end{align}
    The norm on $\sobo^{-1,1}(\Omega; \R^N)$ is given by
    $$\norm{T}_{\sobo^{-1,1}(\Omega)} \coloneqq \inf\Big\{\sum_{i=0}^n \norm{f_i}_{\lebe^1(\Omega)}: T \text{ can be written as } \eqref{eq:W^{-1,1}_definition}\Big\}.$$
    Endowed with this norm, $\sobo^{-1,1}(\Omega; \R^N)$ is a Banach space (see \cite[\S 2]{BeckSchmidt13} and \cite[\S 2]{Gmeineder20BD}). If $w \in \lebe^1(\Omega; \R^N)$ and $s \in \{1, \dots, n\}$, then we have for all sufficiently small $h>0$
    \begin{align}\label{eq:properties_W^{-1,1}_norm}
        \norm{\Delta_{h}^{s}w}_{\sobo^{-1,1}(\Omega_h; \R^N)} \le \norm{w}_{\lebe^1(\Omega; \R^N)}
    \end{align}
    where $\Omega_h:= \{x \in \Omega: x+he_s \in \Omega\}$ and $\Delta_{h}^{s}w(x)\coloneqq \frac{1}{h}(w(x+he_{s})-w(x))$, see \cite[\S 3]{BeckEitlerGmeineder24}. 
\subsubsection{Orlicz spaces}
We now briefly introduce the necessary notation about Orlicz spaces that we need in the main part. A function $\psi: \R_{\ge 0} \to \R_{\ge 0}$ is called a \textit{Young function} if it is convex, continuous and satisfies $\psi(0)=0$ and $\psi(t) \to \infty$ as $t \to \infty$. Given a Young function $\psi$, the \textit{Luxemburg norm} of a measurable function $f: \Omega \to \R^N$, $N \in \N$ is defined by
\begin{align*}
    \norm{f}_{\lebe^\psi} \coloneqq \inf \left\{\lambda >0: \int_{\Omega} \psi\left(\frac{\abs{f(x)}}{\lambda}\right) \dif x \le 1\right\}.
\end{align*}
The space $\lebe^\psi(\Omega; \R^N)$ consists of all measurable functions $f: \Omega \to \R^N$ with finite Luxemburg norm, while the space $\sobo^{1,\psi}(\Omega; \R^N)$ consists of those functions $f$ that are weakly differentiable with $\norm{f}_{\lebe^\psi}$ and $\norm{\nabla f}_{\lebe^\psi}$ being finite. The local versions $\lebe^\psi_{\locc}$ and $\sobo^{1,\psi}_{\locc}$ are defined in the obvious way. We will especially be using the Young function $\psi(t) \coloneqq t \log^{\beta}(1+t^2)$ for $\beta >0$. In that case, we use the notation $\lebe^\psi = \lebe \log^{\beta}\lebe$ and $\sobo^{1,\psi}= \sobo^{1, \lebe \log^{\beta}\lebe}$. For more on the theory of Orlicz spaces, we refer the reader to \cite{AdamsFournier2003,BreitGmeineder2026,RaoRen}.
\subsubsection{Exceptional sets of Lebesgue and Sobolev functions} In the main part, we shall require some background results on certain exceptional sets. We begin with the classical measure density lemma:
\begin{lemma}[{\cite[Thm. 2.10]{EVANSGARIEPY}}]\label{lem:measuredensity}
Let $1\leq p\leq n$, $u\in\lebe_{\locc}^{p}(\Omega;\R^{N})$ and define 
\begin{align*}
S\coloneqq  \Big\{x_{0}\in\Omega\colon\;\limsup_{r\searrow 0}r^{p}\dashint_{\ball_{r}(x_{0})}|u|^{p}\dif x>0 \Big\}. 
\end{align*}
Then we have $\mathscr{H}^{n-p}(S)=0$ and so $\dim_{\mathscr{H}}(S)\leq n-p$.
\end{lemma}
For $\sobo^{1,p}$--maps with $1\leq p<n$, we shall employ the $\sobo^{1,p}$--capacity. Following \cite[\S 4]{EVANSGARIEPY}, we put
\begin{align*}
    K^p \coloneq \{f \in \lebe^{p^*}(\R^n): f \ge 0 \text{ and } \nabla f \in \lebe^p(\R^n; \R^n)\}
\end{align*}
and define the \textit{$p$-capacity} of $A \subset \R^n$ by
\begin{align*}
    \mathrm{Cap}_p(A) \coloneq \inf\left\{\int_{\R^n} \abs{\nabla f}^p\dif x: f \in K^p,\; A \subset \mathrm{int}(\{x \in \R^n: f(x) \ge 1\})\right\}.
\end{align*}
By \cite[Thm. 4.15(v)]{EVANSGARIEPY}, there exists a constant $c=c(n,p)>0$ such that 
\begin{align}\label{eq:cheapcapacity}
\mathrm{Cap}_{p}(A)\leq c\,\mathscr{H}^{n-p}(A)\qquad\text{for all}\;A\subset\R^{n}.
\end{align}
The following two lemmas shall underlie our Hausdorff dimension estimates in \S\ref{sec:proofsmain}.
\begin{lemma}[{\cite[Thm. 4.17 and Thm. 4.19]{EVANSGARIEPY}}]\label{lem:Lebesgue_points}
    Let $u \in \sobo^{1,p}_{\locc}(\Omega; \R^N)$ and $1 \le p < n$. Define
    \begin{align*}
        E \coloneqq \{x_{0} \in \Omega\colon\; \text{there is no } z_0 \in \R^N \text{ with } \limsup_{r \searrow 0} \dashint_{\ball_r(x_{0})} \abs{u - z_0} \dif y =0\}.
    \end{align*}
    Then, $\mathrm{Cap}_p(E)=0$, whereby $\mathscr{H}^s(E) =0$ for all $s > n-p$ and so $\dim_{\mathscr{H}}(E) \leq n-p$. 
\end{lemma}
Because of $\sobo^{1,n}_{\locc} \hookrightarrow \sobo^{1,q}_{\locc}$ for every $q<n$, $\dim_{\mathscr{H}}(E)\leq n-p =0$ remains true for $p=n$.
\begin{lemma}\label{lem:capacity_Hausdorff}
Let $E \subset \R^n$ be $\sigma$--compact, that is, $E= \bigcup_{k \in \N} A_k$ for compact sets $A_k$. Then
\begin{align}\label{eq:capequivalence}
    \mathrm{Cap}_1(E) = 0 \;\;\;\text{if and only if}\;\;\;\mathscr{H}^{n-1}(E)=0.
\end{align}
\end{lemma}
\begin{proof}
By \cite[Thm. 5.12]{EVANSGARIEPY}, \eqref{eq:capequivalence} holds if $E$ is compact. Now, if $E=\bigcup_{k\in\mathbb{N}}A_{k}$ with $\mathrm{Cap}_{1}(E)=0$, then $\mathrm{Cap}_{1}(A_{k})=0$ for all $k\in\mathbb{N}$ by monotonicity, whence $\mathscr{H}^{n-1}(A_{k})=0$ for all $k\in\mathbb{N}$. Since $\mathscr{H}^{n-1}$ is $\sigma$--subadditive, we conclude that $\mathscr{H}^{n-1}(E)=0$. Switching the roles of $\mathrm{Cap}_{1}$ and $\mathscr{H}^{n-1}$ and using that $\mathrm{Cap}_{1}$ is $\sigma$--subadditive, the other direction follows too. The proof is complete. 
\end{proof}

\subsection{Reshetnyak lower semicontinuity}\label{sec:resh}
We now briefly comment on the (semi--)continuity and existence results that underlie the relaxation from \eqref{eq:relaxedfunctional}. To this end, let $F\colon \R^{N\times n}\to \R$ be a convex function with linear growth. For $\mu\in\mathrm{RM}_{\mathrm{fin}}(\Omega;\R^{N\times n})$ with Lebesgue--Radon--Nikod\'{y}m decomposition $\mu=\mu^{a}+\mu^{s}$ (with $\mu^{a}\ll\mathscr{L}^{n}\mres\Omega$ and $\mu^{s}\bot\mathscr{L}^{n}$), we define a new measure $F[\mu]\in\mathrm{RM}_{\mathrm{fin}}(\Omega)$ by 
\begin{align}
F[\mu](A)\coloneqq \int_{A}F\Big(\frac{\dif\mu^{a}}{\dif\mathscr{L}^{n}}\Big)\dif x + \int_{A}F^{\infty}\Big(\frac{\dif\mu^{s}}{\dif|\mu^{s}|}\Big)\dif|\mu^{s}|,\qquad A\subset\Omega\;\text{Borel}. 
\end{align}
In the main part, we shall employ the following result due to Reshetnyak:
\begin{proposition}[Reshetnyak lower semicontinuity  {\cite{RESHETNYAK68}}]\label{prop:Reshetnyak}
Let $\mu,\mu_{1},... \in\mathrm{RM}_{\mathrm{fin}}(\Omega;\R^{N\times n})$ be such that $\mu_{j}\stackrel{*}{\rightharpoonup}\mu$ in $\mathrm{RM}_{\mathrm{fin}}(\Omega;\R^{N\times n})$. Then, for any convex function $F\colon\R^{N\times n}\to\R$ of linear growth in the sense of \eqref{eq:growth} with $p=1$, we have 
\begin{align}
F[\mu](\Omega)\leq \liminf_{j\to\infty}F[\mu_{j}](\Omega). 
\end{align}
\end{proposition}

\subsection{Generalized Young measures}\label{sec:young_measures}
We now collect some background material on generalized Young measures as developed, e.g., in \cite{AlibertBouchitte1997,DiPernaMajda1987,KristensenRindler2010,KruzikRoubicek1997}; see also Rindler \cite[Chpt. 12]{Rindler}. A \emph{(generalized) Young measure} on a bounded open set $\Omega \subset \R^n$ is a triple ${\nu}=(\nu_{x},\lambda_{\nu},\nu_{x}^{\infty})$, where
\begin{itemize}
    \item the parametrized measure $\Omega\ni x\mapsto \nu_{x}\in \mathrm{RM}_{1}(\R^{k})$ is weakly*--measurable for $\mathscr{L}^{n}$ in the sense that $x\mapsto \langle\nu_{x}, f \rangle$ is $\mathscr{L}^{n}$-measurable for all bounded Borel functions $f\colon\R^{k}\to\R$, and we refer to $(\nu_{x})_{x\in\Omega}$ as the \emph{oscillation measure}; we also require that $x\mapsto \langle \nu_{x},|\cdot|\rangle\in\lebe^{1}(\Omega)$. 
    \item the positive measure $\lambda_{\nu}\in\mathrm{RM}^{+}(\overline{\Omega})$ is called \emph{concentration measure}.
    \item the parametrized measure $\overline{\Omega}\ni x\mapsto \nu_{x}^{\infty}\in\mathrm{RM}_{1}(\mathbb{S}^{k-1})$ is called the \emph{concentration--angle measure}, and is required to be weakly*--measurable for $\lambda_{\nu}$. 
\end{itemize} 
For the description of generalized Young measures, we introduce the set
\begin{align*}
    \mathbf{E}(\Omega; \R^k) \coloneqq \left\{f \in \hold(\overline{\Omega} \times \R^k): \begin{array}{r} (x,z) \mapsto (1- \abs{z}) f\left(x, \frac{z}{1-\abs{z}} \right) \text{ extends}\\ \text{to a continuous function on } \overline{\Omega \times \ball_{1}(0)} \end{array} \right\}, 
\end{align*}
where $\ball_{1}(0) \subset \R^{k}$ is the unit ball. By their very definition, functions in $\mathbf{E}(\Omega; \R^k)$ have linear growth in the second variable and the \textit{strong recession function}
\begin{align*}
    f^\infty(x, z) \coloneqq \lim_{\substack{x' \to x\\ z' \to z\\ t \to \infty}} \frac{f(x', tz')}{t}, \quad (x,z) \in \overline{\Omega} \times \R^k
\end{align*}
exists and is positively $1$-homogeneous. Let $(\nu_j) \subset \mathrm{RM}(\overline{\Omega}; \R^k)$ be a sequence of Radon measures with $\sup_{j} \abs{\nu_j}(\overline{\Omega})< \infty$. We say that $(\nu_j)$ \textit{generates} the Young measure $\nu$ if we have 
\begin{align}\label{eq:generation_YM}
\begin{split}
    f&\left(x, \frac{\dif \nu_j}{\dif \mathscr{L}^n}(x)\right)  \mathscr L^n \mres \Omega  + f^\infty\left(x, \frac{\dif \nu_j^s}{\dif \abs{\nu_j^s}}(x) \right) \abs{\nu_j^s} \\
    &\;\;\;\;\;\;\;\;\stackrel{*}{\rightharpoonup} \langle \nu_x,f(x, \cdot) \rangle \mathscr{L}^n\mres \Omega + \langle  \nu_x^\infty, f^\infty(x, \cdot) \rangle \lambda_{\nu} \text{ in } \mathrm{RM}(\overline{\Omega})\qquad\text{for all}\;f \in \mathbf{E}(\Omega; \R^k),
    \end{split}
\end{align}
where $\nu_j = \frac{\dif \nu_j}{\dif \mathscr{L}^n}  \mathscr L^n\mres \Omega + \frac{\dif \nu_j^s}{\dif |\nu_j^s|} \abs{\nu_j^s}$ is the Lebesgue--Radon--Nikod\'{y}m decomposition of $\nu_j$. Next, we recall a classical result on the generation of Young measures:  
\begin{theorem}[Fundamental theorem of Young measures, {\cite[Thm. 12.5]{Rindler}}]
    Let $(\nu_j) \subset \mathrm{RM}(\overline{\Omega}; \R^k)$ be such that $\sup_j \abs{\nu_j}(\overline{\Omega}) < \infty$. Then, there exists a subsequence $(\nu_{j_i})$ that generates a Young measure in the sense of \eqref{eq:generation_YM}.
\end{theorem}
Applying \eqref{eq:generation_YM} to the projections $(z_{1},...,z_{k})\mapsto z_{l}$, $l\in\{1,...,k\}$, implies the \textit{barycentre identity}
\begin{align}\label{eq:barycentre_identity}
    \nu_j \stackrel{*}{\rightharpoonup} [\nu] \coloneqq \langle \nu_x, \mathrm{id}\rangle \mathscr{L}^n \mres \Omega + \langle \nu_x^\infty, \mathrm{id}\rangle \lambda_{\nu}\qquad \text{in}\;\mathrm{RM}(\overline{\Omega};\R^{k}). 
\end{align}
The requisite comparisons between convergence notions for $\lebe^1$-functions with those of Young measures are collected in the following lemma, the proofs of which can be found in \cite[\S 12.4]{Rindler}.
\begin{lemma}\label{lem:Young_props}
    Let $(v_j) \subset \lebe^1(\Omega; \R^k)$ be such that $(v_{j}\mathscr{L}^{n}\mres\Omega)$ generates the Young measure $\nu$, and let $v\colon\Omega\to\R^{k}$ be $\mathscr{L}^{n}$--measurable. Then the following hold: 
    \begin{enumerate}
        \item $v_j \to v \text{ in } \mathscr{L}^{n}\text{--measure}$ if and only if $ \nu_x = \delta_{v(x)}$ $\mathscr{L}^n\text{--a.e.}$ in $\Omega$.  \label{lem:Young_prop1}
        \item $(v_j)$ is equiintegrable if and only if $\lambda_{\nu} =0$ on $\overline{\Omega}$. \label{lem:Young_prop2}
        \item$v_j \to v$ in $\lebe^1(\Omega; \R^k)$ if and only if $\nu_x = \delta_{v(x)}$ almost everywhere and $\lambda_{\nu} =0$ on $\overline{\Omega}$.\label{lem:Young_prop3}
    \end{enumerate}
\end{lemma}
Below, we will use the following consequence of \eqref{eq:generation_YM}. This is certainly clear to the experts, and we include the proof for the convenience of the reader.
\begin{lemma}\label{lem:identification_nu_x_||}
    Let $(u_j) \subset \sobo^{1,1}(\Omega; \R^N)$ be such that $(\nabla u_j \mathscr{L}^{n}\mres\Omega)$ generates the Young measure $\nu$ and $\abs{\nabla u_j} \to m$ $\mathscr{L}^n$--a.e. for some measurable function $m: \Omega \to \R$. Then $\langle \nu_x, |\cdot |\rangle = m$ $\mathscr{L}^n$--a.e..
\end{lemma}
\begin{proof}
We apply the definition from \eqref{eq:generation_YM} to the functions $f_i(z) \coloneq \min\{i, \abs{z}\}$, $i\in\mathbb{N}$. This implies $f_i(\nabla u_j) \mathscr{L}^n \mres \Omega \stackrel{*}{\rightharpoonup} \langle \nu_x, f_i\rangle \mathscr{L}^n\mres \Omega$ as $j \to \infty$. By dominated convergence, we equally obtain $f_i(\nabla u_j) \mathscr{L}^n\mres \Omega \stackrel{*}{\rightharpoonup} \min\{m(x), i\} \mathscr{L}^n\mres \Omega$ as $j \to \infty$, which implies $\langle \nu_x, f_i\rangle = \min\{m(x), i\}$ on $\Omega \setminus E_i$ for some $\mathscr{L}^{n}$--measurable set $E_{i}$ with $\mathscr{L}^n(E_i)=0$. Setting $E= \bigcup_{i \in \N} E_i$, we apply the monotone convergence theorem to achieve 
\begin{align*}
    \langle \nu_x, |\cdot|\rangle = \lim_{i \to \infty} \langle \nu_x, f_i \rangle = \lim_{i \to \infty} \min\{m(x), i\} = m(x), \qquad x \in \Omega \setminus E,
\end{align*}
so that $\langle \nu_x, |\cdot|\rangle = m(x)$ $\mathscr{L}^n$--a.e. in $\Omega$. The proof is complete. 
\end{proof}

\subsection{Miscellanea}
We close this section with various auxiliary estimates that shall enter the main part. To this end, we use for $z\in\R^{k}$ or $z\in\R^{N\times n}$ the notation $\langle z\rangle\coloneqq \sqrt{1+|z|^{2}}$ for the \emph{area integrand}, and $V(z) \coloneqq \langle z \rangle - 1$ for the \emph{reduced} area integrand.
\begin{lemma}\label{lem:Vfunction1}
The function $V$ is $1$--Lipschitz. Moreover, for $z,\xi \in \R^{k}$, we have $\langle \nabla^{2}V(z)\xi,\xi\rangle \leq |\xi|^{2}$ and 
\begin{align}\label{eq:bonzobound}
\begin{split}
|z| \leq V(z)+1\;\;\;\text{as well as}\;\;\; (\sqrt{2}-1)\min\{\abs{z}, \abs{z}^2\} \le V(z) \le\min\{\abs{z}, \abs{z}^2\}.
\end{split}
\end{align}
\end{lemma}
The proof of this lemma is straightforward and shall thus be omitted; however, see \cite[\S 2.4]{GmeinederKristensen19} for the last estimate. The next lemma essentially follows from \cite[Thm. 8.5]{Rockafellar1970}:
\begin{lemma}\label{lem:uperinho}
Let $F\in \hold(\R^{N\times n})$ be convex and of linear growth, that is, \eqref{eq:growth} with $p=1$. Then 
\begin{align}\label{eq:schweinerippenbraten}
F(z+z')\leq F(z)+F^{\infty}(z')\qquad\text{for all}\;z,z'\in\R^{N\times n},  
\end{align}
and this inequality is strict provided $F$ is moreover strictly convex and $z'\neq 0$. 
\end{lemma}
\begin{proof}
To be precise, \cite[Thm. 8.5]{Rockafellar1970} only establishes \eqref{eq:schweinerippenbraten} but not the addendum in the strictly convex situation. The latter can be seen as follows: Fix $z\in\R^{N\times n}$ and $z'\neq 0$. By strict convexity, the difference quotient map  $g\colon (0,\infty)\ni t\mapsto \frac{1}{t}(F(z+tz')-F(z))$ is strictly increasing. Hence, $g(1)<\lim_{t\to\infty}g(t)=F^{\infty}(z')$, from where the sharpened version for strict convexity follows. However, we note that this argument also establishes \eqref{eq:schweinerippenbraten} in the merely convex case. The proof is complete. 
\end{proof}
For $F\in\hold^{2}(\R^{N\times n})$ and $A \in \R^{N \times n}$, we next define the \emph{shifted} or \emph{linearized} integrand $F_{A}$ by
\begin{align*}
    F_{A}(z) &\coloneqq F(z+A) - F(A) - \nabla F(A)\cdot z = \int_0^1(1-t) \langle\nabla^2 F(A+tz)z,z\rangle \dif t,\qquad z\in\R^{N\times n}. \notag
\end{align*}
Then we have the following: 
\begin{lemma}\label{lem:_strong_qc}
    Let $F \in \hold^2(\R^{N \times n})$ be of linear growth with $ \langle\nabla^{2} F(z)\xi, \xi\rangle >0$ for all $z \in \R^{N \times n}$ and $ \xi \in \R^{N \times n} \setminus\{0\}$. Then, for every $m>0$, there exists a constant $c=c(m)>0$ such that for every $A \in \R^{N \times n}$ with $\abs{A} \le m$ there holds
    \begin{align}\label{eq:qconv}
        \int_{\ball_{1}(0)} F_A(\nabla \varphi(x)) \dif x \ge c\int_{\ball_{1}(0)} V_{A}(\nabla \varphi(x)) \dif x \qquad \text{ for all } \varphi \in \sobo^{1,\infty}_0(\ball_{1}(0); \R^N).
    \end{align}
\end{lemma}
\begin{proof}
For $\abs{z} \le 1$, we find by the assumptions on $F$ that 
    \begin{align}\label{eq:lower_bound_shifted}
F_A\left(z \right) = \int_0^1 (1-t)\langle\nabla^2F(A+tz)z,z\rangle \dif t \ge \frac{1}{2}\inf_{\overline{\mathbb{B}_{m+1}(0)}}\lambda_{\mathrm{min}}(\nabla^2 F) \abs{z}^2 \eqqcolon  \mathtt{c}(m) \abs{z}^2
    \end{align}
    with $\mathtt{c}(m)>0$. For $|z|>1$, the convexity of $F_A$ and $F_A(0)=0$ imply that the map $t\mapsto \frac{1}{t}F_{A}(tz)$ is non--decreasing on $(0,\infty)$. Hence, $F_{A}(z)\geq |z|F_{A}(\frac{z}{|z|})\geq \mathtt{c}(m)|z|$ by \eqref{eq:lower_bound_shifted}. Now, the second part of \eqref{eq:bonzobound} implies that there exists $\mathtt{c}'=\mathtt{c}'(m)>0$ such that $F_{A}(z)\geq \mathtt{c}'V(z)$ holds for all $z\in\R^{N\times n}$. We now claim that $V_{A}\leq 2(\sqrt{2}+1)V$ for all $A\in\R^{N\times n}$; together with what has already been established, this yields \eqref{eq:qconv} by integration. Expressing $V_{A}$ analogously to \eqref{eq:lower_bound_shifted} and using that $\langle\nabla^{2}V(z)\xi,\xi\rangle\leq|\xi|^{2}$ for all $z,\xi\in\R^{N\times n}$ by Lemma \ref{lem:Vfunction1}, we have $V_{A}(z)\leq\frac{1}{2}|z|^{2}$ for all $z\in\R^{N\times n}$. Again by Lemma \ref{lem:Vfunction1}, $V$ is $1$--Lipschitz. Thus, $V_{A}(z) \leq |V(A+z)-V(A)|+|\nabla V(A)||z| \leq 2|z|$. Synthesising both estimates gives us $V_{A}(z)\leq 2\min\{|z|,|z|^{2}\}$. Employing the second part of \eqref{eq:bonzobound}, we arrive at $V_{A}\leq 2(\sqrt{2}+1)V$ as claimed. The proof is complete. 
\end{proof}

We now isolate a particularly convenient form of  auxiliary estimates as follows.
\begin{lemma}\label{lem:arsinhlemma}
For all $n,N\in\mathbb{N}$, $\beta>0$ and $0<\kappa\le 1$, and all $w\in\hold^{1}(\R^{n};\R^{N})$, we have 
\begin{align}
&|\mathrm{arsinh}(t)| \leq \log(2)+n\log\big(1+|t|^{\frac{1}{n}}\big)\qquad\;\;\;\;\,\text{for all}\;t\in\R, \notag\\ 
&\log(1+t^2) \le \frac{2\beta}{\mathrm{e}}(1+|t|)^{\frac{1}{\beta}}\;\qquad\qquad\quad\qquad\;\text{for all}\;t\in\R,\,\text{and} \label{eq:log2ndbd}\\ 
&  
    |\nabla \log(\langle \kappa w\rangle)| \leq |\nabla \log\langle w\rangle|\qquad\qquad\qquad\;\;\;\;\;\;\;\text{on $\R^{n}$}. \notag
\end{align}
If an $\mathscr{L}^{n}$--measurable function $w\colon\R^{n}\to\R^{N}$ is such that $\log(\langle w\rangle)\in\sobo_{\locc}^{1,1}(\R^{n})$, then $\log(\langle \kappa w\rangle)\in\sobo_{\locc}^{1,1}(\R^{n})$ and $\eqref{eq:log2ndbd}_{3}$ holds true $\mathscr{L}^{n}$--a.e..
\end{lemma}
\begin{proof}
Using that $(a+b)^{s}\leq a^{s}+b^{s}$ for all $a,b\geq 0$ and $0<s<1$ at $(*)$, we compute for $t\geq 0$: 
\begin{align*}
\mathrm{arsinh}(t) & = \log(t+\langle t\rangle)\leq \log(2\langle t \rangle)=\log(2)+\frac{1}{2}\log(1+t^{2}) \\ &= \log(2)+n\log((1+t^{2})^{\frac{1}{2n}})\stackrel{(*)}{\leq} \log(2)+n\log(1+t^{\frac{1}{n}}).
\end{align*}
Since $\mathrm{arsinh}$ is an odd function, this implies $\eqref{eq:log2ndbd}_{1}$. For $\eqref{eq:log2ndbd}_{2}$ and $\alpha>0$, we put $g(s)\coloneqq \log(s)/s^{\alpha}$ for $s>0$. We then have $g'(s)=(1-\alpha\log(s))/s^{1+\alpha}$, whereby $g$ has a unique maximum at $s_{*}=\mathrm{e}^{\frac{1}{\alpha}}$. Hence, $g(s)\leq \frac{1}{\alpha\mathrm{e}}$ for all $s>0$ and so we obtain with $\alpha=\frac{1}{\beta}$
\begin{align*}
\log(1+t^{2})\leq 2\log(1+|t|)\leq\frac{2\beta}{\mathrm{e}}(1+|t|)^{\frac{1}{\beta}}\qquad\text{for all}\;t\geq 0. 
\end{align*}
This is $\eqref{eq:log2ndbd}_{2}$. We come to $\eqref{eq:log2ndbd}_{3}$. In order to simultaneously deal with the $\hold^{1}$-- and the less regular cases, we put $H_{\kappa}(t)=\frac{1}{2}\log(1-\kappa^{2}+\kappa^{2}\mathrm{e}^{2t})$. This function is differentiable and satisfies 
\begin{align}\label{eq:tommyvercetti1}
|H'_{\kappa}(t)|=\left\vert\frac{\kappa^{2}\mathrm{e}^{2t}}{1-\kappa^{2}+\kappa^{2}\mathrm{e}^{2t}}\right\vert \leq 1\qquad\text{for all}\;t\in\R. 
\end{align}
We then have $\mathscr{L}^{n}$--a.e. that 
\begin{align}\label{eq:tommyvercetti2}
H_{\kappa}(\log(\langle w\rangle)) & = \frac{1}{2}\log(1-\kappa^{2}+\kappa^{2}(1+|w|^{2})) = \log(\langle \kappa w\rangle).
\end{align}
The function $H_{\kappa}$ is Lipschitz by \eqref{eq:tommyvercetti1}, and since $\log(\langle w\rangle)\in\sobo_{\locc}^{1,1}(\R^{n})$, we may apply the Sobolev chain rule. From here the statement follows at once by \eqref{eq:tommyvercetti1} and \eqref{eq:tommyvercetti2}. This completes the proof. 
\end{proof}

\section{Monotone slicing and $\sobo^{1,1}$--regularity}\label{sec:slicing_thm}
\subsection{Monotone slicing} In the following, let $Q$ be an admissible box as defined in \S \ref{sec:notation}. We fix some preliminary notation: We fix $i \in \{1, \dots, n\}$ and let $x_k \in (a_k, b_k)$ for each $k\neq i$. We then say that the partial variable $y\coloneqq (x_1, \dots, x_{i-1}, x_{i+1}, \dots, x_n)$ is \emph{admissible}, and call the function
\begin{align}\label{eq:slicer}
u_{y}^{i}\colon (a_{i},b_{i})\ni t \mapsto u(x_{1},...,x_{i-1},t,x_{i+1},...,x_{n})\in\R^{N} 
\end{align}
a \emph{coordinate slice} of $u\in\lebe^{1}(Q;\R^{N})$ whenever well--defined by the Fubini--Tonelli theorem. As the key tool in the proof of Theorem \ref{thm:main1}, the main result of this section, Theorem \ref{thm:phi-sclicing} below, gives a novel criterion for membership in $\sobo_{\locc}^{1,1}(\Omega;\R^{N})$. Since it relies on a slicing--type argument adapted to general monotonously  increasing continuous functions $\Phi$, we shall refer to it as \emph{monotone slicing theorem}. In particular, the flexibility in choosing the monotone function $\Phi$ shall turn out crucial in \S\ref{sec:proofsmain}, and allows for the treatment of very weak ellipticities.

\begin{figure}
    \begin{center}
    \begin{tikzpicture}
    \draw[thick,black!50!white,fill=black!30!white,opacity=0.1] (-2,-2)--(2,-2)--(2,2)--(-2,2) -- (-2,-2);
    \draw[thick,black!50!white] (-2,-2)--(2,-2)--(2,2)--(-2,2) -- (-2,-2);
    \draw[dotted] (-2,-1.8) -- (2,-1.8);
    \draw[dotted] (-2,-1.6) -- (2,-1.6);
    \draw[dotted] (-2,-1.4) -- (2,-1.4);
    \draw[dotted] (-2,-1.2) -- (2,-1.2);
    \draw[dotted] (-2,-1) -- (2,-1);
    \draw[dotted] (-2,-0.8) -- (2,-0.8);
    \draw[dotted] (-2,-0.6) -- (2,-0.6);
    \draw[dotted] (-2,-0.4) -- (2,-0.4);
    \draw[dotted] (-2,-0.2) -- (2,-0.2);
    \draw[dotted] (-2,-0) -- (2,-0);
    \draw[dotted] (-2,0.2) -- (2,0.2);
    \draw[green!50!black,thick] (-2,-0.4) -- (2,-0.4);
    \draw[dotted] (-2,0.4) -- (2,0.4);
    \draw[dotted] (-2,0.6) -- (2,0.6); 
    \draw[dotted] (-2,0.8) -- (2,0.8);
    \draw[dotted] (-2,1) -- (2,1);
    \draw[dotted] (-2,1.2) -- (2,1.2);
    \draw[dotted] (-2,1.4) -- (2,1.4);
    \draw[dotted] (-2,1.6) -- (2,1.6);
    \draw[dotted] (-2,1.8) -- (2,1.8);
    \draw[-,blue!70!black,thick] (-0.1,2) [out=250, in =100] to (0.1,0) [out= -80, in =80] to (-0.2,-2);
    \node[blue!70!black, above] at (0,2) {$J_{u}$};
    \node[below] at (1,-2) {$I$};
    \node[left] at (-2,1) {$\mathcal{Y}$};
    \node at (0.13,-0.44) {\textbullet};
    \node[below] at (0.38,-0.44) {$x_{0}$};
    \end{tikzpicture}
    \hspace{1cm}
    \begin{tikzpicture}
    \draw[thick,black!50!white,fill=black!30!white,opacity=0.1] (-2,-2)--(2,-2)--(2,2)--(-2,2) -- (-2,-2);
     \draw[thick,orange!80!white,fill=orange!80!white,opacity=0.2] (-2,-2)--(-1.555,-2)--(-1.555,2)--(-2,2) -- (-2,-2);
     \draw[thick,orange!80!white,fill=orange!80!white,opacity=0.2] (-1.111,-2)--(-0.6666,-2)--(-0.6666,2)--(-1.111,2) -- (-1.111,-2);
     \draw[thick,orange!80!white,fill=orange!80!white,opacity=0.2] (0.6666,-2)--(1.111,-2)--(1.111,2) -- (0.6666,2) -- (0.6666,-2);
     \draw[thick,orange!80!white,fill=orange!80!white,opacity=0.2] (1.555,-2)--(2,-2)--(2,2) -- (1.555,2) -- (1.555,-2);
    \draw[thick,black!50!white] (-2,-2)--(2,-2)--(2,2)--(-2,2) -- (-2,-2);
    \draw[dotted] (-2,-1.8) -- (2,-1.8);
    \draw[dotted] (-2,-1.6) -- (2,-1.6);
    \draw[dotted] (-2,-1.4) -- (2,-1.4);
    \draw[dotted] (-2,-1.2) -- (2,-1.2);
    \draw[dotted] (-2,-1) -- (2,-1);
    \draw[dotted] (-2,-0.8) -- (2,-0.8);
    \draw[dotted] (-2,-0.6) -- (2,-0.6);
    \draw[dotted] (-2,-0.4) -- (2,-0.4);
    \draw[dotted] (-2,-0.2) -- (2,-0.2);
    \draw[dotted] (-2,-0) -- (2,-0);
    \draw[dotted] (-2,0.2) -- (2,0.2);
    \draw[orange!70!white,thick] (-2,-0.4) -- (2,-0.4);
    \draw[dotted] (-2,0.4) -- (2,0.4);
    \draw[dotted] (-2,0.6) -- (2,0.6); 
    \draw[dotted] (-2,0.8) -- (2,0.8);
    \draw[dotted] (-2,1) -- (2,1);
    \draw[dotted] (-2,1.2) -- (2,1.2);
    \draw[dotted] (-2,1.4) -- (2,1.4);
    \draw[dotted] (-2,1.6) -- (2,1.6);
    \draw[dotted] (-2,1.8) -- (2,1.8);
    \node[below] at (1,-2) {$I$};
    \node[left] at (-2,1) {$\mathcal{Y}$};
    \end{tikzpicture}\\
  \noindent\hspace*{0.55cm}
  \begin{tikzpicture}
    \draw[thick,black!50!white,<->] (-2,2)--(-2,-2)--(2,-2);
    \draw[green!50!black,thick,rounded corners=4pt] (-2,-1.5) -- (-0.4,-1.5) -- (0.4,1.5) -- (2,1.5);
    \draw[<->] (-0.4,-2.2) -- (0.4,-2.2);
    \node at (0,-2.5) {$\varepsilon$};
    \node at (0,-3) {(a)};
    \draw[<->,dotted,thick] (1,-1.5) -- (1,1.5);
    \node at (1.25,0) {$h$};
    \end{tikzpicture}
    \hspace*{1.4cm}
    \begin{tikzpicture}
    \draw[thick,black!50!white,<->] (-2,2)--(-2,-2)--(2,-2);
    \draw[-,orange!70!white,thick,rounded corners=2pt] (-2,-2) -- (-1.555,-1) -- (-1.111,-1) -- (-0.666,0) -- (0.666,0) -- (1.111,1) -- (1.555,1) -- (2,2);
    \draw[|-|] (-2,-2) -- (-1.555,-2);
    \node at (-1.75,-2.4) {$I_{2,1}$};
    \draw[|-|] (-1.111,-2) -- (-0.666,-2);
    \node at (-0.89,-2.4) {$I_{2,2}$};
    \draw[-|] (2,-2) -- (1.555,-2);
    \node at (1.75,-2.4) {$I_{2,4}$};
    \draw[|-|] (1.111,-2) -- (0.666,-2);
    \node at (0.89,-2.4) {$I_{2,3}$};
     \node at (0,-3) {(b)};
    \end{tikzpicture}
    \end{center}
    \caption{The scenario and the notation employed in Remark \ref{rem:onedimensional}, illustrating the mechanism  underlying the exclusion of the singular parts $\D^{s}u$ in the proof of Theorem \ref{thm:phi-sclicing}.}\label{fig:mechanism}
    \end{figure}
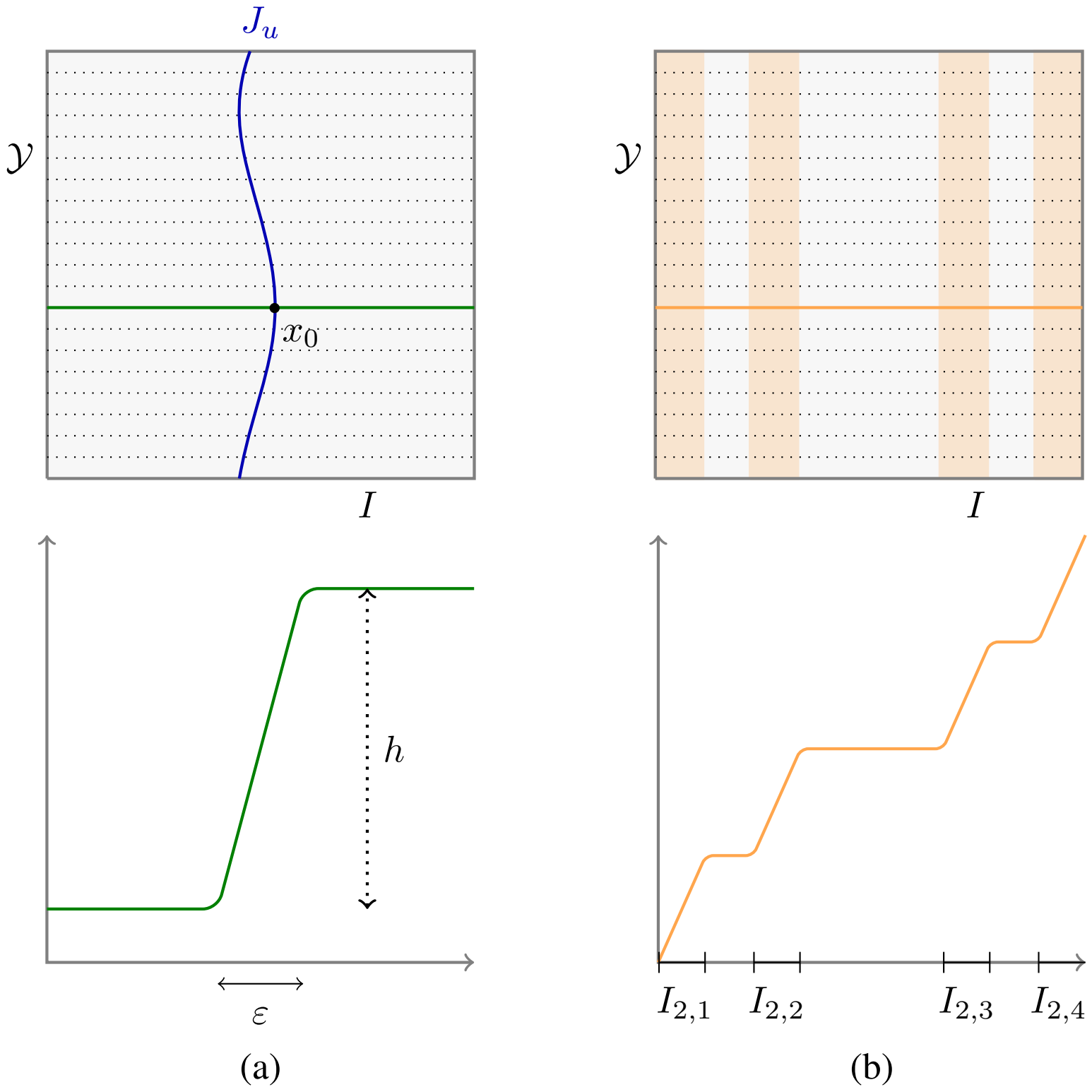

\begin{theorem}[$\sobo^{1,1}$--regularity via monotone slicing]\label{thm:phi-sclicing}
    Let $u \in \bv_{\locc}(\Omega; \R^N)$ and suppose that  $(u_{j})\subset\sobo_{\locc}^{1,1}(\Omega;\R^{N})$ is such that 
    \begin{align}\label{eq:locopass}
    u_j \to u\qquad\text{in}\;\lebe^1_{\locc}(\Omega; \R^N).
    \end{align}
    Moreover, let $\Phi: [1, \infty) \to [0, \infty)$ be a strictly increasing, continuous function with $\lim_{t \to \infty} \Phi(t) = \infty$. Lastly, suppose that $\Phi(\langle \nabla u_j \rangle) \in \sobo^{1,1}_{\locc}(\Omega)$ and that, for every admissible box $Q \Subset \Omega$, we have 
    \begin{align}\label{eq:Phiboundedness}
        \sup_{j \in \N} \int_Q \left(\Phi(\langle \nabla u_j\rangle ) + \abs{\nabla \left[\Phi(\langle \nabla u_j\rangle) \right]} \right) \dif x < \infty.
    \end{align}
    Then the following hold: 
    \begin{enumerate}
    \item\label{item:AC1} \emph{Absolute continuity of gradients}:  $u\in\sobo_{\locc}^{1,1}(\Omega;\R^{N})$. 
    \item\label{item:AC2} \emph{Lipschitz continuous slices a.e.:} On each admissible box $Q\Subset\Omega$ and for each $i\in\{1,\dots,n\}$, the coordinate slices $u_{y}^{i}$ have a \emph{Lipschitz continuous representative} on $(a_i, b_i)$ for $\mathscr L^{n-1}$--a.e.  admissible choice of $y\in (a_{1},b_{1})\times\dots\times(a_{i-1},b_{i-1})\times(a_{i+1},b_{i+1})\times\dots\times(a_{n},b_{n})$.
    \end{enumerate}
\end{theorem}
\begin{proof}
    Fix a direction $e_s$, $s \in \{1, \dots, n\}$. By relabelling the axes if necessary,  it is no loss of generality to assume that $s=1$. We may thus alleviate the notation from \eqref{eq:slicer}, and simply write $(t,y)\in Q=I\times \mathcal{Y}$ and $u_{y}(t)=u_{y}^{1}(t)$. We denote $\ell_j\coloneqq  \Phi(\langle \nabla u_j \rangle)$ and choose a non--relabelled subsequence of $(u_j)$ such that
    $$\sum_{j=1}^\infty \norm{u_j - u}_{\lebe^1(Q)} < \infty.$$
    This is possible by \eqref{eq:locopass}. 
    By the Fubini--Tonelli theorem, $\mathcal{Y}\ni y \mapsto \int_I \abs{u_j(t,y) - u(t,y)} \dif t$ is $\mathscr L^{n-1}$--measurable. By the monotone convergence and Fubini--Tonelli theorems, we obtain that 
    $$\int_{\mathcal Y} \sum_{j=1}^\infty \int_I \abs{u_j -u} \dif t\dif y = \sum_{j=1}^\infty \int_{\mathcal Y} \int_I\abs{u_j - u}\dif t \dif y =\sum_{j=1}^\infty \norm{u_j - u}_{\lebe^1(Q)} <\infty.$$
    Hence, there exists an $\mathscr{L}^{n-1}$--measurable set $\mathcal{Y}'\subset\mathcal{Y}$ with $\mathscr{L}^{n-1}(\mathcal{Y}\setminus\mathcal{Y}')=0$ such that 
    \begin{align}\label{eq:asitis}
    \sum_{j=1}^\infty \norm{(u_j)_y - u_y}_{\lebe^1(I)} < \infty\qquad\text{for all}\;y\in\mathcal{Y}'. 
    \end{align}
    In particular, for every $y \in \mathcal Y'$, the coordinate slices converge strongly in $\lebe^1(I; \R^N)$, that is, $(u_j)_y \to u_y$ in $\lebe^1(I; \R^N)$.

We then have $(u_j)_y \in \sobo^{1,1}(I; \R^N)$ and $(u_{j})'_{y}=(\partial_{t}u_{j})_{y}$ $\mathscr{L}^{1}$--a.e. on $I$ for $\mathscr L^{n-1}$-a.e. $y \in \mathcal Y$. While this can be deduced from the classical slicing theorem for Sobolev functions \cite[Thm.  4.9.2]{EVANSGARIEPY}, we prefer to give a self--contained argument that lets us track exceptional sets. 
 Namely, pick a sequence $(v_{k})\subset\hold^{\infty}(\overline{Q};\R^{N})$ such that $\sum_{k=1}^{\infty}\|v_{k}-u_{j}\|_{\sobo^{1,1}(Q)}<\infty$. As in \eqref{eq:asitis}, there exists an $\mathscr{L}^{n-1}$--measurable set $Y_{j}\subset \mathcal{Y}$ with $\mathscr{L}^{n-1}(\mathcal{Y}\setminus Y_{j})=0$ such that 
    \begin{align*}
    \sum_{k=1}^{\infty}\|(v_{k})_{y}-(u_{j})_{y}\|_{\lebe^{1}(I)}+ \|(\partial_{t} v_{k})_{y}-(\partial_{t} u_{j})_{y}\|_{\lebe^{1}(I)}<\infty\qquad\text{for all}\;y\in Y_{j}. 
    \end{align*}
    In particular, for all $y\in Y_{j}$, we have $(v_{k})_{y}\to (u_{j})_{y}$ and $(\partial_{t}v_{k})_{y}\to(\partial_{t}u_{j})_{y}$ strongly in $\lebe^{1}(I;\R^{N})$. Hence, we obtain for all $\psi\in\hold_{c}^{\infty}(I;\R^{N})$ that 
    \begin{align*}
    \int_{I} (\partial_{t}u_{j})_{y}(t)\cdot \psi(t)\dif t & = \lim_{k\to\infty} \int_{I} (\partial_{t}v_{k})_{y}(t)\cdot\psi(t)\dif t = \lim_{k\to\infty} \int_{I} \partial_{t}(v_{k})_{y}(t)\cdot\psi(t)\dif t \\ & \!\!\!\!\!\!\stackrel{v_{k}\in\hold^{\infty}}{=} - \lim_{k\to\infty}\int_{I}(v_{k})_{y}(t)\cdot\psi'(t)\dif t = - \int_{I}(u_{j})_{y}(t)\cdot\psi'(t)\dif t.
    \end{align*}
    This settles that $(u_{j})_{y}\in\sobo^{1,1}(I;\R^{N})$ and $(u_{j})'_{y}=(\partial_{t}u_{j})_{y}$ $\mathscr{L}^{1}$--a.e. in $I$ for all $y\in Y_{j}$, and applies mutatis mutandis to $\ell_{j}$ too as $\ell_j \in \sobo^{1,1}(Q)$ with a corresponding set $Y_{j}^{\ell}$. Since $(\ell_j)_y = \Phi(\langle (\nabla u_j)_y \rangle)$, we can summarize the outcome as follows: For each $j\in\mathbb{N}$, the $\mathscr{L}^{n-1}$--measurable set $\mathcal{Y}_{j}\coloneqq Y_{j}\cap Y_{j}^{\ell}\subset\mathcal{Y}$ satisfies $\mathscr{L}^{n-1}(\mathcal{Y}\setminus\mathcal{Y}_{j})=0$ and we have for all $y\in\mathcal{Y}_{j}$:  \begin{align}\label{eq:properties_slices}
    \begin{split}
        &(u_j)_y \in \sobo^{1,1}(I; \R^N), \ (\ell_j)_y \in \sobo^{1,1}(I),  \\
        &(u_j)_y' = (\partial_t u_j)_y, \ (\ell_j)_y' = (\partial_t \ell_j)_y, \ (\ell_j)_y = \Phi(\langle (\nabla u_j)_y \rangle) \quad \mathscr L^1\text{--a.e. on } I.
        \end{split}
    \end{align}
    Clearly, $\mathscr{L}^{n-1}(\mathcal{Y}\setminus\bigcap_{j=1}^{\infty}\mathcal{Y}_{j})=0$. 
    Now, we define 
    $$A_j(y)\coloneqq  \int_I [(\ell_j)_y + \abs{(\ell_j)_y'}] \dif t, \quad A(y)\coloneqq  \liminf_{j \to \infty} A_j(y).$$
    By the Fubini--Tonelli theorem and \eqref{eq:properties_slices}, $A_j$ is measurable and by definition, it is non-negative. We notice by Fatou's lemma and another use of the Fubini--Tonelli theorem that
    \begin{align*}
        \int_{\mathcal Y}A(y) \dif y \le \liminf_{j \to \infty} \int_{\mathcal Y} \int_I [(\ell_j)_y + \abs{(\ell_j)_y'}] \dif t \dif y \le \liminf_{j \to \infty} \int_Q [\ell_j + \abs{\nabla \ell_j}]\dif x\stackrel{\eqref{eq:Phiboundedness}}{<}\infty.
    \end{align*}
    In particular, there exists $\mathcal{Y}''\subset\bigcap_{j=1}^{\infty}\mathcal{Y}_{j}$ with $\mathscr{L}^{n-1}(\mathcal{Y}\setminus\mathcal{Y}'')=0$ such that $A(y)$ is well--defined and finite for every $y\in\mathcal{Y}''$. Then $\mathscr{Y}\coloneqq \mathcal{Y}'\cap\mathcal{Y}''$ is $\mathscr{L}^{n-1}$--measurable with $\mathscr{L}^{n-1}(\mathcal{Y}\setminus\mathscr{Y})=0$.

    \medskip 

 Now fix $y \in \mathscr Y$. By our assumptions on $\Phi$, the inverse $\Phi^{-1}$ is defined on $[\Phi(1), \infty)$, and is continuous and strictly increasing. By definition, we may choose a further subsequence $(j_{m})=(j_m(y))$, depending on $y$, for which we have $A_{j_m}(y) \to A(y)$. By the one-dimensional Sobolev inequality, we find
    \begin{align}\label{eq:sobber}
        \norm{(\ell_{j_m})_y}_{\lebe^{\infty}(I)} \le \frac{1}{\abs{I}} \norm{(\ell_{j_m})_y}_{\lebe^{1}(I)} + \norm{(\ell_{j_m})_y'}_{\lebe^{1}(I)} \le C_I A_{j_m}(y),
    \end{align}
    where $|I|=\mathscr{L}^{1}(I)$ and $C_I\coloneqq  \max\{\abs{I}^{-1}, 1\}$. Since the left--hand side of \eqref{eq:sobber} is bounded from below by $\Phi(1)$, $\Phi^{-1}(C_{I}A_{j_{m}}(y))$ is well--defined. Now, \eqref{eq:sobber} yields in conjunction with $\eqref{eq:properties_slices}_{2}$   that 
    \begin{align}\label{eq:comeonover}
        \abs{(u_{j_m})_y'} \le \abs{(\nabla u_{j_m})_y} \le \left(\left( \Phi^{-1}(C_I A_{j_m}(y)) \right)^{2} -1 \right)^{\frac 12}=:M_m(y)
    \end{align}
    $\mathscr L^1$--a.e. on $I$.  
    Thus, by \eqref{eq:comeonover}, the $\sobo^{1,1}(I; \R^N)$-function $(u_{j_m})_y$ has a Lipschitz continuous representative, with Lipschitz constant bounded uniformly in $m$ and converging to
    $$M(y)\coloneqq  \left(\left( \Phi^{-1}(C_I A(y)) \right)^{2} -1 \right)^{\frac 12} < \infty$$
    by continuity of $\Phi^{-1}$. Note that both the selected subsequence $(j_m)$ as well as $M(y)$ depend on the chosen $y$. We now establish  that a further subsequence converges uniformly to a representative of $u_y$. To this end, note that by the one-dimensional Sobolev inequality and \eqref{eq:comeonover}, 
    \begin{align}\label{eq:clinteastwood}
    \norm{(u_{j_m})_y}_{\infty} \le \frac{1}{\abs{I}} \norm{(u_{j_m})_y}_1 + \abs{I}M_m(y). 
    \end{align}
    As noted after \eqref{eq:asitis}, $y\in\mathscr{Y}\subset\mathcal{Y}'$ implies that $(u_{j_{m}})_{y}\to u_{y}$ in $\lebe^{1}(I;\R^{N})$. Since $M_{m}(y)\to M(y)<\infty$, \eqref{eq:comeonover} and \eqref{eq:clinteastwood} thus tell us by virtue of $\sobo^{1,1}(I;\R^{N})\hookrightarrow \hold(\overline{I};\R^{N})$ that the extensions of $(u_{j_{m}})_{y}$ to $\overline{I}$ are uniformly bounded in $m$ and equicontinuous. Therefore, by the Ascoli--Arzelà theorem, a subsequence converges uniformly on $\overline{I}$. Because of $(u_{j_{m}})_{y}\to u_{y}$ in $\lebe^{1}(I;\R^{N})$, its uniform limit agrees with $u_y$ $\mathscr{L}^{1}$--a.e. on $I$. Hence, passing to the pointwise limit in the Lipschitz inequality satisfied by the $u_{j_{m}}$'s yields for the continuous representative that 
    \begin{align}\label{eq:oasis}
    \abs{u_y(t) - u_y(t')} \le M(y) \abs{t-t'} \qquad \text{for all}\; t,t' \in \overline{I}.
    \end{align}
    We explicitly note that the Lipschitz constant of $u_y$ from \eqref{eq:oasis} depends on $y$, and that such an estimate is available for $\mathscr L^{n-1}$--a.e. $y \in \mathcal Y$. This is \ref{item:AC2}, from which we shall now deduce \ref{item:AC1}. 

    For this reason, let $E \subset Q$ be a Borel set with $\mathscr L^n(E)=0$ and consider the slices $E_y\coloneqq  \{t \in \R: (t,y) \in E\}$ for $y \in \mathcal{Y}$. Then by $0= \mathscr L^n(E) = \int_{\mathcal{Y}}\mathscr L^1(E_y) \dif y$, we have $\mathscr L^1(E_y) =0$ for $\mathscr L^{n-1}$-a.e. $y \in \mathcal Y$.
    By the $\bv$ slicing identity \eqref{eq:bv_slicing}, we find that 
    \begin{align}\label{eq:tameimpala}
       \abs{\D_tu}(E) = \int_{\mathcal Y} \abs{\D(u_y)}(E_y) \dif y =0
    \end{align}
    because the total variation of the derivative measure of the absolutely continuous function $u_y$ assigns no mass to an $\mathscr L^1$-null set for $\mathscr{L}^{n-1}$--a.e. $y\in \mathcal{Y}$. By arbitrariness of $E$ with $\mathscr{L}^{n}(E)=0$, \eqref{eq:tameimpala} yields $\D_t u \ll \mathscr L^n$ on $Q$. After repeating the argument for each coordinate direction $e_s$, $s \in \{1, \dots, n\}$, we conclude $\D u \ll \mathscr L^n$ on $Q$. Finally, since $\Omega$ can be covered by countably many admissible boxes $Q$ with sides parallel to the coordinate axes, we obtain $\D^s u = 0$ in $\Omega$. By assumption, $u$ is locally integrable and has locally finite total variation, so that $u \in \sobo^{1,1}_{\locc}(\Omega; \R^N)$ as claimed in \ref{item:AC1}. The proof is complete. 
\end{proof}
\begin{remark}\label{rem:onedimensional}
The mechanism in the proof of Theorem \ref{thm:phi-sclicing} can be visualised easily in two dimensions, see Figure \ref{fig:mechanism}. Consider a sequence $(u_{j})$ which develops a jump along $J_{u}$ at $x_{0}$ (Figure \ref{fig:mechanism}(a)). Slicing gives a certain jump height $h=h(x_{0})$, which yields a gradient concentration on an interval of length $\varepsilon=\varepsilon_{j}(x_{0})$. Then, regardless of how slowly $\Phi$ is growing, this one--dimensional jump will lead to a one--dimensional slice variation of $\Phi(\langle \nabla u_{j}\rangle)$ roughly of the size $\Phi(h/\varepsilon)-\Phi(1)$.  This expression will tend to $\infty$, and lead to a contradiction to \eqref{eq:Phiboundedness} if this happens on too many slices. In the above proof, the latter is ruled out by the finiteness of $A(y)$ for $\mathscr{L}^{n-1}$--a.e. $y\in\mathcal{Y}$. 

If, instead, $(u_{j})$ develops a non--trivial Cantor part in the limit, the mechanism is slightly different. For instance, consider the scenario depicted in Figure \ref{fig:mechanism}(b), where the approximating sequence $(u_{j})$ develops a Cantor curtain, that is, parallel shifts of the one--dimensional devil's staircase. In the $j$-th step, there are $2^{j}$ intervals $I_{j,1},\dots,I_{j,2^{j}}$ where the gradient does not vanish. On each such interval, the one--dimensional slice variation of $\Phi(\langle\nabla u_{j}\rangle)$ is roughly of the size $\Phi((\frac{3}{2})^{j})-\Phi(1)$, leading to an overall one--dimensional slice variation of $\Phi(\langle\nabla u_{j}\rangle)$ roughly of size $2^{j}(\Phi((\frac{3}{2})^{j})-\Phi(1))$. This, in turn, blows up as $j\to\infty$, and thus must not happen on too many slices. Since $\Phi$ might grow very slowly (e.g., take $\Phi=\log$), the exponential number of intervals then is the dominating effect. 
\end{remark}

\subsection{Interpretation via generalized gradient Young measures} \label{sec:interpreteYoung}
Based on the monotone slicing from the preceding subsection, we now proceed to extract finer information on the oscillation and concentration behaviour of the underlying sequences. To state the following results conveniently, let  $(u_{j})\subset\sobo_{\locc}^{1,1}(\Omega;\R^{N})$ be such that $u_{j}\stackrel{*}{\rightharpoonup} u\in\bv(\Omega;\R^{N})$ and that $(\D u_{j})$ generates the generalized Young measure ${\nu}=(\nu_{x},\lambda_{\nu},\nu_{x}^{\infty})$ in the sense of \S\ref{sec:young_measures}. We then let 
\begin{align}
\lambda_{\nu}=\lambda_{\nu}^{a}+\lambda_{\nu}^{s} = \frac{\dif\lambda_{\nu}}{\dif\mathscr{L}^{n}}\mathscr{L}^{n}\mres\Omega + \lambda_{\nu}^{s} \eqqcolon  a_{\nu}\mathscr{L}^{n}\mres\Omega + \lambda_{\nu}^{s}
\end{align}
be the Lebesgue--Radon--Nikod\'{y}m  decomposition of $\lambda_{\nu}$ with $\lambda_{\nu}^{a}\ll\mathscr{L}^{n}\mres\Omega$ and $\lambda_{\nu}^{s}\bot\mathscr{L}^{n}\mres\Omega$. It is then useful to record the following decompositions as a consequence of \eqref{eq:generation_YM} and \eqref{eq:barycentre_identity}:
\begin{align}\label{eq:solis}
\begin{cases}
\D u \;\;\;\, = \langle\nu_{x},\mathrm{id}\rangle\mathscr{L}^{n}\mres\Omega + \langle\nu_{x}^{\infty},\mathrm{id}\rangle\lambda_{\nu}\mres\Omega \\ \;\;\;\;\;\;\;\;\;\,=(\langle\nu_{x},\mathrm{id}\rangle+a_{\nu}\langle\nu_{x}^{\infty},\mathrm{id}\rangle)\mathscr{L}^{n}\mres\Omega + \langle\nu_{x}^{\infty},\mathrm{id}\rangle\lambda_{\nu}^{s}\mres\Omega,\;\;\;\text{and} \\
|\D u_{j}| \stackrel{*}{\rightharpoonup} \big(\langle\nu_{x},|\cdot|\rangle+a_{\nu}\big)\mathscr{L}^{n}\mres\Omega + \lambda_{\nu}^{s} \\ 
\;\;\;\;\;\;\;\;\;\,= |\langle \nu_{x},\mathrm{id}\rangle|\mathscr{L}^{n}\mres\Omega + (\langle\nu_{x},|\cdot|\rangle-|\langle \nu_{x},\mathrm{id}\rangle|)\mathscr{L}^{n}\mres\Omega + a_{\nu}\mathscr{L}^{n}\mres\Omega + \lambda_{\nu}^{s} \\ 
\;\;\;\;\;\;\;\;\;\,\eqqcolon |\langle \nu_{x},\mathrm{id}\rangle|\mathscr{L}^{n}\mres\Omega + \mu_{\mathrm{od}} + \mu_{\mathrm{dd}} + \mu_{\mathrm{cd}}, 
\end{cases}
\end{align}
the convergence being in $\mathrm{RM}(\overline{\Omega})$. 
We shall refer to $\mu_{\mathrm{od}}$ as the \emph{oscillation defect measure}, to $\mu_{\mathrm{dd}}$ as the \emph{diffuse defect measure} and to $\mu_{\mathrm{cd}}$ as the \emph{concentration defect measure}. Now we have:
\begin{theorem}[On generalized GYMs]\label{thm:phi-slicingII}
In the situation of Theorem \ref{thm:phi-sclicing}, suppose moreover that 
\begin{align*}
\sup_{j\in\mathbb{N}}\|u_{j}\|_{\sobo^{1,1}(\Omega)}<\infty,
\end{align*}
and that the sequence of gradients $(\D u_{j})$ generates the generalized Young measure $\nu=(\nu_{x},\lambda_{\nu},\nu_{x}^{\infty})$. Then the following hold: 
\begin{enumerate}
    \item\label{item:Youngslice0} $\langle\nu_{x}^{\infty},\mathrm{id}\rangle = 0$ $\lambda_{\nu}^{s}$--a.e. in $\Omega$.
    \item\label{item:Youngslice1A} There exists a non-relabelled subsequence and a function $m\in\lebe^{1}(\Omega;\R_{\geq 0})$ such that $|\nabla u_{j}|\to m$ $\mathscr{L}^{n}$--a.e. in $\Omega$. In particular, $m(x)=\langle\nu_{x},|\cdot|\rangle$ for $\mathscr{L}^{n}$--a.e. $x\in\Omega$. 
    \item\label{item:Youngslice1} $\langle\nu_{x}^{\infty},\mathrm{id}\rangle =0$ $\lambda_{\nu}$--a.e. in $\Omega$, and hence $\langle\nu_{x},\mathrm{id}\rangle=\nabla u(x)$ for $\mathscr{L}^{n}$--a.e. $x\in\Omega$. 
\end{enumerate}
In particular, we have 
    \begin{align}\label{eq:mainYoungdecomp}
    |\D u_{j}|\stackrel{*}{\rightharpoonup} |\nabla u|\mathscr{L}^{n}\mres\Omega + \mu_{\mathrm{od}} + \mu_{\mathrm{dd}} + \mu_{\mathrm{cd}}\qquad\text{with}\;\mu_{\mathrm{od}}=(m-|\nabla u|)\mathscr{L}^{n}\mres\Omega.
    \end{align}
\end{theorem}
Assertion \ref{item:Youngslice0} is a restatement of the absolute continuity $\D u\ll\mathscr{L}^{n}\mres\Omega$ from Theorem \ref{thm:phi-sclicing}. Clearly, it is implied by assertion \ref{item:Youngslice1}, but we state them separately to highlight the improvement on the level of Young measures. Hence, in the situation of Theorems \ref{thm:phi-sclicing} and \ref{thm:phi-slicingII}, concentrations may occur, but lead to vanishing barycentre $\langle\nu_{x}^{\infty},\mathrm{id}\rangle$ $\lambda_{\nu}$--a.e. in $\Omega$,  and thus are not seen by $\D u$. For future reference, we moreover note that none of the defect measures $\mu_{\mathrm{od}},\mu_{\mathrm{dd}}$ and $\mu_{\mathrm{cd}}$ in \eqref{eq:mainYoungdecomp}  needs to vanish in the generality of Theorem \ref{thm:phi-slicingII}, see Examples  \ref{ex:Youngmeas0}--\ref{ex:Youngmeas2}.
\begin{proof}[Proof of Theorem \ref{thm:phi-slicingII}]
\emph{On \ref{item:Youngslice0}.} As mentioned above, this directly follows from Theorem \ref{thm:phi-sclicing}. 

\emph{On \ref{item:Youngslice1A}.} On every admissible box $Q\Subset\Omega$, \eqref{eq:Phiboundedness} implies by virtue of the Rellich--Kondrachov theorem  that there exists a subsequence $(u_{j(i)})\subset (u_{j})$ and an $\mathscr{L}^{n}$--measurable function $g_{Q}\colon Q\to\R_{\geq 0}$ such that $\Phi(\langle\nabla u_{j(i)}\rangle)\to g_{Q}$ $\mathscr{L}^{n}$--a.e. in $Q$. Defining 
\begin{align*}
m_{Q}\coloneqq \sqrt{|\Phi^{-1}(g_{Q})|^{2}-1}, 
\end{align*}
it follows that $|\nabla u_{j(i)}|\to m_{Q}$ $\mathscr{L}^{n}$--a.e. in $Q$. Covering $\Omega$ by countably many almost disjoint admissible boxes $Q_{i}\Subset\Omega$ and defining $m\colon\Omega\to\R_{\geq 0}$ via $m|_{Q_{i}}\coloneqq m_{Q_{i}}$, we may pass to the diagonal sequence $(u_{j_{k}})\subset (u_{j})$ to achieve $|\nabla u_{j_{k}}|\to m$ $\mathscr{L}^{n}$--a.e. in $\Omega$. By Lemma \ref{lem:identification_nu_x_||}, this entails that $\langle\nu_{x},|\cdot|\rangle=m(x)$ for $\mathscr{L}^{n}$--a.e. $x\in\Omega$, and $m\in\lebe^{1}(\Omega;\R_{\geq 0})$ follows from Fatou's lemma. 

\emph{On \ref{item:Youngslice1}.} We establish that $\D u = \langle \nu_x, \mathrm{id}\rangle \mathscr{L}^n\mres \Omega$, which entails the claim in view of $\eqref{eq:solis}_{1}$. To this  end, we retain the setup of the proof of Theorem \ref{thm:phi-sclicing} with an admissible box $Q = I\times\mathcal{Y} \Subset \Omega$. For $R >0$, we consider the sets $E_{j,R} \coloneqq I\times Y_{j,R}$, where 
\begin{align*}
     Y_{j,R}\coloneqq \{y \in \mathcal{Y}\colon\; \|\nabla u_j(\cdot,y)\|_{\lebe^{\infty}(I)}>R \} = \Big\{ y\in\mathcal{Y}\colon\;\int_{I}\mathbbm{1}_{\{|\nabla u_{j}|>R\}}(t,y)\dif t>0\Big\}. 
\end{align*}
Based on the second representation and $u_{j}\in\sobo^{1,1}(Q;\R^{N})$,  the Fubini--Tonelli theorem gives us 
the $\mathscr{L}^{n}$--measurability of $E_{j,R}$. As in the proof of Theorem \ref{thm:phi-sclicing}, there exists an $\mathscr{L}^{n-1}$--measurable set $\mathcal{Y}_{j}\subset\mathcal{Y}$ such that $(u_{j})_{y}\in\sobo^{1,1}(I;\R^{N})$ and $(\ell_{j})_{y}\in\sobo^{1,1}(I)$ for all $y\in\mathcal{Y}_{j}$ together with the derivative identities from $\eqref{eq:properties_slices}_{2}$. As in \eqref{eq:sobber}, the one--dimensional Sobolev inequality yields that 
\begin{align*}
    \|(\ell_{j})_{y}\|_{\lebe^{\infty}(I)} \leq \frac{1}{\abs{I}} \| (\ell_{j})_{y}\|_{\lebe^{1}(I)} + \|(\ell_{j})'_{y}\|_{\lebe^{1}(I)}
\end{align*}
for all $y \in \mathcal{Y}_{j}$. Integrating this inequality over $Y_{j,R}$ and multiplying by $|I|$, the defining property of $E_{j,R}$ gives us 
\begin{align*}
    \Phi(\sqrt{1+R^2}) \mathscr{L}^{n}(E_{j,R}) \leq \int_{E_{j,R}} \Phi(\langle \nabla u_j(x)\rangle ) \dif x + \abs{I} \int_{E_{j,R}} \abs{\nabla\left(\Phi(\langle \nabla u_j\rangle\right))(x)} \dif x\leq c_{Q},
\end{align*}
where $c_{Q}>0$ does not depend on  $j$, see \eqref{eq:Phiboundedness}. From here, since $\Phi(t) \to \infty$ as $t \to \infty$, we infer that
\begin{align}\label{eq:resurrection}
  \lim_{R\to\infty}  \sup_{j\in\mathbb{N}} \mathscr{L}^{n}(E_{j,R}) = 0. 
\end{align}
To proceed, we introduce the truncation operator
\begin{align*}
    T_R: \R^{N \times n} \to \R^{N \times n}, \qquad T_R(z) \coloneq \begin{cases}
        z, \ &\abs{z} \le R,\\
        R \frac{z}{\abs{z}}, \ &\abs{z}>R.
    \end{cases}
\end{align*}
We then have that $\partial_{t} u_j = T_R(\nabla u_j) e_1$ $\mathscr{L}^n$--a.e. on $Q \setminus E_{j,R}$. Next, let $\varphi\in\hold_{c}^{\infty}(Q;\R^{N})$ be arbitrary. For all $y\in\mathcal{Y}_{j}$, there holds $(u_{j})_{y}\in\sobo^{1,1}(I;\R^{N})$ and $(u_{j})'_{y}=(\partial_{t}u_{j})_{y}$, whereby we arrive at 
\begin{align}
    \int_Q \varphi \cdot (\partial_t u_j &- T_R(\nabla u_j) e_1) \dif x  = \int_{E_{j,R}}\varphi\cdot (\partial_{t}u_{j}-T_{R}(\nabla u_{j})e_{1})\dif x \notag\\ & = \int_{Y_{j,R}}\int_{I}\varphi(\cdot,y)\cdot(\partial_{t}u_{j})_{y}\dif t\dif y - \int_{E_{j,R}}\varphi\cdot T_{R}(\nabla u_{j})e_{1}\dif x \notag\\ &= \int_{Y_{j,R}}\int_{I}\varphi(\cdot,y)\cdot (u_{j})'_{y}\dif t\dif y - \int_{E_{j,R}}\varphi\cdot T_{R}(\nabla u_{j})e_{1}\dif x \label{eq:capo}\\  & = -\int_{Y_{j,R}}\int_{I}\partial_{t}\varphi(\cdot,y)\cdot (u_{j})_{y}\dif t\dif y - \int_{E_{j,R}}\varphi\cdot T_{R}(\nabla u_{j})e_{1}\dif x\notag\\ & = - \int_{E_{j,R}} u_j \cdot \partial_t \varphi \dif x - \int_{E_{j,R}} \varphi \cdot T_R(\nabla u_j) e_1 \dif x. \notag
\end{align}
Let $R>R_{0}$ with $R_{0}>0$ to be determined below. Since $|\min\{a,R\}-\min\{b,R\}|\leq \min\{|a-b|,R\}$ for all $a,b\geq 0$, we have with $m\in\lebe^{1}(\Omega;\R_{\geq 0})$ from \ref{item:Youngslice1A}:
\begin{align*}  &\int_{E_{j,R}} (\abs{u_j} \abs{\partial_t \varphi} + \abs{\varphi} \abs{T_R(\nabla u_j)} ) \dif x \\ & \leq \|\varphi\|_{\sobo^{1,\infty}(Q)}\Big(\|u-u_{j}\|_{\lebe^{1}(Q)}  + \norm{\min\{\abs{\nabla u_j},R\} - \min\{m,R\}}_{\lebe^1(Q)} + \int_{E_{j,R}} (\abs{u} + m )\dif x \Big) \\
    & \leq \|\varphi\|_{\sobo^{1,\infty}(Q)}\Big(\|u-u_{j}\|_{\lebe^{1}(Q)}  + \norm{\min\{||\nabla u_{j}|-m|,R\}}_{\lebe^1(Q)} + \int_{E_{j,R}} (\abs{u} + m )\dif x \Big) \\ & \eqqcolon \mathrm{I}_{j,R}+\mathrm{II}_{j,R}+\mathrm{III}_{j,R}. 
\end{align*}
Because of $u_{j}\to u$ in $\lebe^{1}(Q;\R^{N})$, we have $\mathrm{I}_{j,R}\to 0$ as $j\to\infty$. By  \ref{item:Youngslice1A}, $|\nabla u_{j}|\to m$ $\mathscr{L}^{n}$--a.e. in $\Omega$ and the dominated convergence theorem, we obtain $\mathrm{II}_{j,R}\to 0$. Now, $|u|+m\in\lebe^{1}(\Omega)$, and so, for every $\varepsilon>0$, there exists $\delta>0$ such that $\mathscr{L}^{n}(A)<\delta$ implies $\int_{A}(|u|+m)\dif x <\varepsilon$. By \eqref{eq:resurrection}, there exists $R_{0}>0$ such that $\mathscr{L}^{n}(E_{j,R})<\delta$ for all $R>R_{0}$ and all $j\in\mathbb{N}$. For such $R$, we have 
\begin{align*}
\sup_{j\in\mathbb{N}}\int_{E_{j,R}}(|u|+m)\dif x <\varepsilon. 
\end{align*}
Hence, first sending $j\to\infty$ and then $R\to\infty$, we may go back to \eqref{eq:capo} and obtain by arbitrariness of $\varepsilon>0$ that 
\begin{align*}
   \lim_{R \to \infty} \limsup_{j \to \infty} \abs{\int_Q \varphi \cdot (\partial_t u_j - T_R(\nabla u_j) e_1) \dif x} =0 \qquad \text{ for all} \; \varphi =(\varphi_{1},...,\varphi_{N}) \in \hold_c^\infty(Q; \R^N).
\end{align*}
For such test maps $\varphi$, define an integrand $f_{R,\varphi}(x,z)\coloneqq \varphi(x)\cdot (T_{R}(z)e_{1})$, so that clearly $f_{R,\varphi}\in\mathbf{E}(\Omega;\R^{N\times n})$. Moreover, $f_{R,\varphi}$ is bounded, whereby $f_{R,\varphi}^{\infty}=0$. Hence, equation  \eqref{eq:generation_YM} on the generation of generalized Young measures applied to $f_{R,\varphi}$ implies 
\begin{align}\label{eq:juergenklopp}
    \lim_{R \to \infty} \abs{\int_Q (u \cdot \partial_t \varphi + \langle \nu_x, \varphi\cdot(T_{R}(\cdot)e_{1})\rangle  ) \dif x} =0.
\end{align}
On the other hand, we have by dominated convergence that 
\begin{align*}
    \int_Q \abs{\langle \nu_x, \varphi\cdot(T_{R}(\cdot)e_{1})\rangle - \langle \nu_x, \varphi(x)\cdot(\cdot\, e_{1})\rangle} \dif x \leq \|\varphi\|_{\lebe^{\infty}(Q)}\int_Q \langle \nu_x, \abs{T_R- \mathrm{id}}\rangle \dif x \stackrel{R \to \infty}{\longrightarrow} 0,
\end{align*}
and so \eqref{eq:juergenklopp} gives us 
\begin{align*}
    - \int_Q u \cdot \partial_t \varphi \dif x = \int_Q \varphi \cdot \langle \nu_x, \mathrm{id}\rangle e_1 \dif x \qquad \text{ for all } \varphi \in \hold_c^\infty(Q; \R^N).
\end{align*}
Repeating the same argument for the remaining coordinate directions, we thus conclude that $\D u=\langle\nu_{x},\mathrm{id}\rangle\mathscr{L}^{n}\mres\Omega$. This establishes \ref{item:Youngslice1}.

Lastly, \eqref{eq:mainYoungdecomp} is a consequence of $|\langle \nu_{x},\mathrm{id}\rangle|=|\nabla u(x)|$ for $\mathscr{L}^{n}$--a.e. $x\in\Omega$ by \ref{item:Youngslice1}, and $\langle\nu_{x},|\cdot|\rangle=m(x)$ for $\mathscr{L}^{n}$--a.e. $x\in\Omega$ by \ref{item:Youngslice1A}. The proof is complete. 
\end{proof}

We illustrate Theorem \ref{thm:phi-slicingII} with three examples, for which we take $\Phi=\log$ throughout.
\begin{example}[$\mu_{\mathrm{od}}\neq 0$]\label{ex:Youngmeas0}
Let us put, for $x=(x_{1},x_{2})\in\ball_{1}(0)\subset\R^{2}$, 
\begin{align*}
u_{j}(x)=\frac{1}{j}(\cos(jx_{1}),\sin(jx_{1})). 
\end{align*}
Then clearly $u_{j}\to 0$ strongly in $\lebe^{1}(\ball_{1}(0);\R^{2})$, and $\|\nabla u_{j}\|_{\lebe^{1}(\ball_{1}(0))}=\mathscr{L}^{2}(\ball_{1}(0))$ for all $j\in\mathbb{N}$. Since $|\nabla u_{j}|=1$ everywhere in $\ball_{1}(0)$, we trivially have $\log\langle\nabla u_{j}\rangle \equiv \frac{1}{2} \log(2)$. In particular, the assumptions of Theorem \ref{thm:phi-sclicing} are fulfilled and we have $\spt(\nu_{x})\subset\{z\otimes e_{1}\colon\;z\in\R^{2},\;|z|=1\}$, whereby we conclude that $m(x)=\langle \nu_{x},|\cdot|\rangle=1$ for $\mathscr{L}^{2}$--a.e. $x\in\ball_{1}(0)$. Thus, by  $\eqref{eq:solis}_{3}$, 
\begin{align*}
\mathscr{L}^{2}\mres\ball_{1}(0)=\mathrm{w}^{*}\text{-}\lim_{j\to\infty}|\nabla u_{j}|\mathscr{L}^{2}\mres\ball_{1}(0) = (1+a_{\nu})(\mathscr{L}^{2}\mres\ball_{1}(0))+\lambda_{\nu}^{s}, 
\end{align*}
which implies that $a_{\nu}=0$ $\mathscr{L}^{2}$--a.e. in $\ball_{1}(0)$ and $\lambda_{\nu}^{s}\equiv 0$. Since $\nabla u\equiv 0$, we find that $\mu_{\mathrm{od}}=\mathscr{L}^{2}\mres\ball_{1}(0)$, $\mu_{\mathrm{dd}}=0$ and $\mu_{\mathrm{cd}}=0$. 
\end{example}
\begin{example}[$\mu_{\mathrm{cd}}\neq 0$]\label{ex:Youngmeas1}
Let $n \ge 2$ and let $\eta\in\hold_{c}^{\infty}(\ball_{1}(0))$ be the standard radial mollifier and put, for $0<\varepsilon<1$, $\eta_{\varepsilon}(x)\coloneqq \varepsilon^{1-n}\eta(\frac{x}{\varepsilon})$. Then clearly $\eta_{\varepsilon}\to 0$ strongly in $\lebe^{1}(\R^{n})$ as $\varepsilon\searrow 0$. Moreover, by construction, we have that $\|\nabla \eta_{\varepsilon}\|_{\lebe^{1}(\R^{n})}=\|\nabla\eta\|_{\lebe^{1}(\R^{n})}\eqqcolon c_{\eta}>0$  for all $0<\varepsilon<1$. Lastly, one computes for $\varphi\in\hold_{0}^{1}(\R^{n}; \R^{n})$
\begin{align*}
\int_{\R^{n}} \nabla \eta_{\varepsilon}(x)\cdot \varphi\dif x = -\int_{\R^{n}}\eta_{\varepsilon}(x)\mathrm{div}(\varphi(x))\dif x = -\varepsilon \underbrace{\int_{\R^{n}}\frac{1}{\varepsilon^{n}}\eta\Big(\frac{x}{\varepsilon}\Big)\mathrm{div}(\varphi(x))\dif x}_{\to \mathrm{div}(\varphi)(0)} \to 0
\end{align*}
as $\varepsilon\searrow 0$. In particular, $\eta_{\varepsilon}\stackrel{*}{\rightharpoonup}0$ in $\bv(\R^{n})$ as $\varepsilon\searrow 0$, but $\eta_{\varepsilon}\not\to 0$ strictly. We now prove that $\log\langle\nabla\eta_{\varepsilon}\rangle$ is locally uniformly bounded in $\sobo^{1,1}(\R^{n})$. For all $x\in\R^{n}$, we have 
\begin{align*}
|\nabla\log\langle\nabla\eta_{\varepsilon}(x)\rangle| \leq \frac{|\nabla^{2}\eta_{\varepsilon}(x)|\,|\nabla\eta_{\varepsilon}(x)|}{\langle\nabla\eta_{\varepsilon}(x)\rangle^{2}} \leq \frac{|\nabla^{2}\eta_{\varepsilon}(x)|}{\langle\nabla\eta_{\varepsilon}(x)\rangle} = \frac{\varepsilon^{-1-n}|(\nabla^{2}\eta)(\frac{x}{\varepsilon})|}{\sqrt{1+|\varepsilon^{-n}(\nabla\eta)(\frac{x}{\varepsilon})|^{2}}}. 
\end{align*}
Put $c_{n}\coloneqq (\sqrt{n}+1) \mathscr{H}^{n-1}(\mathbb{S}^{n-1})$. Integrating the previous inequality over $\ball_{\varepsilon}(0)$, we find that 
\begin{align}
\int_{\ball_{\varepsilon}(0)}|\nabla \log\langle\nabla\eta_{\varepsilon}\rangle|\dif x & \leq  \int_{0}^{\varepsilon}\int_{r\mathbb{S}^{n-1}}\frac{\varepsilon^{-1-n}|(\nabla^{2}\eta)(\frac{x}{\varepsilon})|}{\sqrt{1+|\varepsilon^{-n}(\nabla\eta)(\frac{x}{\varepsilon})|^{2}}}\dif\mathscr{H}^{n-1}(x)\dif r \notag\\ 
& = \varepsilon^{-2}\int_{0}^{\varepsilon}\int_{\frac{r}{\varepsilon}\mathbb{S}^{n-1}}\frac{|(\nabla^{2}\eta)(y)|}{\sqrt{1+|\varepsilon^{-n}(\nabla\eta)(y)|^{2}}}\dif\mathscr{H}^{n-1}(y)\dif r \label{eq:comper1}\\ 
& = \varepsilon^{-1}\int_{0}^{1}\int_{t\mathbb{S}^{n-1}}\frac{|(\nabla^{2}\eta)(y)|}{\sqrt{1+|\varepsilon^{-n}(\nabla\eta)(y)|^{2}}}\dif\mathscr{H}^{n-1}(y)\dif t \eqqcolon \mathrm{I}_{\varepsilon}.\notag 
\end{align}
Now, since $\eta=\rho(|\cdot|)$, we have $|\nabla \eta(y)|=|\rho'(t)|$ and $|\nabla^{2}\eta(y)|\le |\rho''(t)| + (\sqrt{n} +1)t^{-1} \abs{\rho'(t)}$ if $|y|=t$. Hence,
\begin{align*}
\mathrm{I}_{\varepsilon} & \le c_{n}\varepsilon^{-1}\int_{0}^{1}\frac{t^{n-1}|\rho''(t)| + t^{n-2}\abs{\rho'(t)}}{\sqrt{1+\varepsilon^{-2n}|\rho'(t)|^{2}}}\dif t \leq  c_{n}\varepsilon^{n-1}\int_{0}^{1}\frac{|\rho''(t)| + \abs{\rho'(t)}}{\sqrt{\varepsilon^{2n}+|\rho'(t)|^{2}}}\dif t \\ 
& \leq  c_{n}\varepsilon^{n-1}\int_{0}^{1}\left\vert \frac{\dif}{\dif t}\mathrm{arsinh}\Big(\frac{\rho'(t)}{\varepsilon^{n}}\Big)\right\vert \dif t + c_n \eps^{n-1} \eqqcolon \mathrm{II}_{\varepsilon} + c_n \eps^{n-1}. 
\end{align*}
The function $\mathrm{arsinh}$ is strictly increasing, whereby the monotonicity behaviour of the function $g^{\varepsilon}(t)\coloneqq \mathrm{arsinh}(\rho'(t)/\varepsilon^{n})$ is governed by that of $\rho'$. There is a unique point $0<t_{0}<1$ such that $\rho''(t)\leq 0$ for $0<t<t_{0}$ and $\rho''(t)\geq 0$ for $t_{0}<t<1$. In particular, the function $g^{\varepsilon}$ is monotonously decreasing for $0<t<t_{0}$, and monotonously increasing for $t_{0}<t<1$. Therefore, using $\rho'(0)=\rho'(1)=0$,
\begin{align}\label{eq:comper2}
\begin{split}
\mathrm{II}_{\varepsilon} & = c_{n}\varepsilon^{n-1}\Big( -\int_{0}^{t_{0}}\frac{\dif}{\dif t}\mathrm{arsinh}\Big(\frac{\rho'(t)}{\varepsilon^{n}}\Big)\dif t + \int_{t_{0}}^{1}\frac{\dif}{\dif t}\mathrm{arsinh}\Big(\frac{\rho'(t)}{\varepsilon^{n}}\Big)\dif t \Big) \\ 
& = -2c_{n}\varepsilon^{n-1}\mathrm{arsinh}\Big(\frac{\rho'(t_{0})}{\varepsilon^{n}}\Big) \stackrel{\text{Lem. \ref{lem:arsinhlemma}}}{\leq} 2c_{n}\varepsilon^{n-1}\left(\log(2)+n\log\left(1+ \frac{\|\rho'\|_{\lebe^{\infty}(\R)}^{\frac{1}{n}}}{\varepsilon}\right)\right). 
\end{split}
\end{align}
Since $\varepsilon^{n-1}\log(1+\frac{a}{\varepsilon})\to 0$ for any $a>0$ as $\varepsilon\searrow 0$, it follows that $\sup_{0<\varepsilon<1}\|\log\langle\nabla\eta_{\varepsilon}\rangle\|_{\sobo^{1,1}(Q)}<\infty$ for any cube $Q\subset\R^{n}$. Remarking that $\norm{\log\langle \nabla \eta_{\eps}\rangle}_{\lebe^1(\R^n)} \leq \norm{\nabla \eta_{\eps}}_{\lebe^1(\R^n)} = c_{\eta}$, the local uniform boundedness of $\log\langle \nabla \eta_{\eps}\rangle$ in $\sobo^{1,1}(\R^n)$ follows. In particular, the sequence $(\eta_{\varepsilon})$ satisfies the conditions from Theorem \ref{thm:phi-sclicing} with $\Phi(t)=\log(t)$. Yet, since $\|\nabla\eta_{\varepsilon}\|_{\lebe^{1}(\R^{n})}=c_{\eta}$ for all $0<\varepsilon<1$, $\eta_{\varepsilon}\not\to 0$ strongly in $\sobo_{\locc}^{1,1}(\R^{n})$. 

Now, for any open $\Omega \subset \R^n$ with $0\in\Omega$, the generation theorem for generalized gradient Young measures implies that 
\begin{align}\label{eq:lynette}
\begin{cases}
\nabla\eta_{\varepsilon}\mathscr{L}^{n}\mres\Omega=\D\eta_{\varepsilon} \stackrel{*}{\rightharpoonup} [\nu] = \langle \nu_{x}, \mathrm{id}\rangle \mathscr{L}^{n}\mres\Omega + \langle\nu_{x}^{\infty}, \mathrm{id}\rangle\lambda_{\nu}\\  |\nabla\eta_{\varepsilon}|\mathscr{L}^{n} \mres\Omega\stackrel{*}{\rightharpoonup} \langle\nu_{x},|\cdot|\rangle\mathscr{L}^{n}\mres\Omega + \lambda_{\nu}\qquad \text{as}\;\varepsilon\searrow 0. 
\end{cases}
\end{align}
Clearly, $\nu_{x}=\delta_{0}$ by Lemma \ref{lem:Young_props} and $\abs{\nabla \eta_\eps} \to 0$ $\mathscr L^n$--a.e., whence $\mu_{\mathrm{od}}=0$, and $|\nabla\eta_{\varepsilon}|\mathscr{L}^{n}\stackrel{*}{\rightharpoonup} c_{\eta}\delta_{0}$ by the definition of $c_{\eta}$. Thus, $\lambda_{\nu}=c_{\eta}\delta_{0}$ by  $\eqref{eq:lynette}_{2}$, whereby $\mu_{\mathrm{dd}}=0$ and $\mu_{\mathrm{cd}}= c_{\eta} \delta_0 \neq 0$. In light of $\nabla \eta_{\varepsilon}\stackrel{*}{\rightharpoonup} 0$ in $\mathrm{RM}_{\mathrm{fin}}(\R^{n};\R^{N\times n})$ and $\eqref{eq:lynette}_{1}$, this yields $\langle \nu_{x}^{\infty}, \mathrm{id}\rangle=0$, meaning that the barycentre of $\nu_{x}^{\infty}$ is the origin. In conclusion, Theorem \ref{thm:phi-sclicing} does not exclude gradient concentrations, but they induce a trivial barycentre for the concentration--angle measure which, in turn, does not contribute to the singular part of the measure gradient of the weak*--limit in $\bv(\R^{n})$, since $\D^s u = \langle \nu_x^{\infty}, \mathrm{id}\rangle \lambda_{\nu}^s$ by $\eqref{eq:solis}_2$.
\end{example}
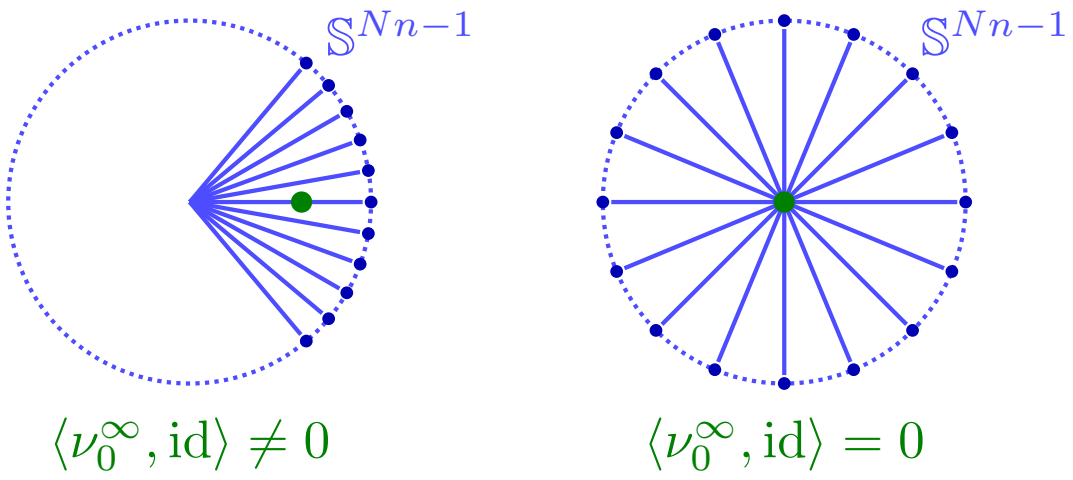
\begin{figure}
\begin{tikzpicture}[scale=0.8,>=stealth]
    \draw[blue!70!white,densely dotted,thick] (0,0) circle (1.5);
    \foreach \a in {310,320,...,410}{
        \draw[-,blue!70!white,thick]
            (0,0) -- (\a:1.43);
        \fill[blue!70!black]
            (\a:1.5) circle (1.5pt);
    }
    \fill[green!50!black] (0.925,0) circle (2.5pt);
    \node[blue!70!white] at (1.75,1.4)
        {$\mathbb{S}^{Nn-1}$};
    \node[color=green!50!black] at (0,-2.0)
        {$\langle\nu_{0}^{\infty},\mathrm{id}\rangle\neq 0$};
\end{tikzpicture}
\hspace{0.5cm}
\begin{tikzpicture}[scale=0.8,>=stealth]
    \draw[blue!70!white,densely dotted,thick] (0,0) circle (1.5);
    \foreach \a in {0,22.5,...,337.5}{
        \draw[-,blue!70!white,thick]
            (0,0) -- (\a:1.43);
        \fill[blue!70!black]
            (\a:1.5) circle (1.5pt);
    }
    \fill[green!50!black] (0,0) circle (2.5pt);
    \node[blue!70!white] at (1.75,1.4)
        {$\mathbb{S}^{Nn-1}$};
    \node[color=green!50!black] at (0,-2.0)
        {$\langle\nu_{0}^{\infty},\mathrm{id}\rangle=0$};
\end{tikzpicture}
\caption{Effect of the $\Phi$-compactness criterion on the level of generalized gradient Young measures in terms of the distribution of the concentration--angle measure $\nu_{0}^{\infty}$ in Example \ref{ex:Youngmeas1}. Concentrations might occur, but unlike in general situations (picture to the left-hand side), they have singular barycentre zero (picture to the right-hand side) and thus do not have any impact on the $\sobo^{1,1}$--regularity of $u$.}
\end{figure}
\begin{example}[$\mu_{\mathrm{dd}}\neq0$]\label{ex:Youngmeas2}
For $n\geq 2$, we fix $q>\frac{n}{n-1}$. Given $j\in\mathbb{N}$, we divide the unit cube $\Omega=Q=(0,1)^{n}$ into $j^{n}$ almost disjoint cubes $Q_{j,i}$ with centres $x_{j,i}$, $i=1,\dots, j^{n}$. With the function $\eta_{\varepsilon}$ from Example \ref{ex:Youngmeas1}, we define 
\begin{align}\label{eq:sumdiffuse}
u_{j}(x)\coloneqq \frac{1}{j^{n}}\sum_{i=1}^{j^{n}}\eta_{\varepsilon_{j}}(x-x_{j,i}),\qquad\text{where}\;\varepsilon_{j}=\frac{1}{2}j^{-q}.
\end{align}
Since $\spt(\eta)\subset\ball_{1}(0)$, the single summands all have pairwise disjoint supports. Hence, 
\begin{align*}
\|u_{j}\|_{\lebe^{1}(Q)} = \frac{1}{2}j^{-q}\|\eta\|_{\lebe^{1}(\R^n)}\stackrel{j\to\infty}{\longrightarrow} 0\;\;\;\text{and}\;\;\;\|\nabla u_{j}\|_{\lebe^{1}(Q)}=\|\nabla\eta\|_{\lebe^{1}(\R^n)}\eqqcolon c_{\eta}\;\;\text{for all}\;j\in\mathbb{N}. 
\end{align*}
In particular, $u_{j}\stackrel{*}{\rightharpoonup} 0$ in $\bv(Q)$. On the other hand, we have $\nu_{x}=\delta_{0}$ for $\mathscr{L}^{n}$--a.e. $x\in Q$, whereby $\langle \nu_x, \mathrm{id}\rangle = \langle\nu_{x},|\cdot|\rangle=0$ $\mathscr{L}^{n}$--a.e. in $Q$. Now let $\varphi\in\hold_{0}(Q)$. Then we have 
\begin{align*}
\int_{Q}\varphi(x)|\nabla u_{j}(x)|\dif x & = \frac{1}{j^{n}}\sum_{i=1}^{j^{n}}\int_{\ball_{1}(0)}\big(\varphi(x_{j,i}+\varepsilon_{j}y)-\varphi(x_{j,i})\big)|\nabla\eta(y)|\dif y + \frac{c_{\eta}}{j^{n}}\sum_{i=1}^{j^{n}}\varphi(x_{j,i}). 
\end{align*}
By the uniform continuity of $\varphi$, it follows that the first term on the right-hand side of the preceding equation tends to zero as $j\to\infty$. On the other hand, we have 
\begin{align*}
\left\vert \int_{Q}\varphi\dif x -  \frac{1}{j^{n}}\sum_{i=1}^{j^{n}}\varphi(x_{j,i})\right\vert \to 0,\qquad j\to\infty,  
\end{align*}
whereby $|\nabla u_{j}|\mathscr{L}^{n}\stackrel{*}{\rightharpoonup} c_{\eta}\mathscr{L}^{n}$ in $\mathrm{RM}_{\mathrm{fin}}(Q)$. In view of $\langle \nu_{x},|\cdot|\rangle =0$ and $\eqref{eq:solis}_{3}$, this entails that $a_{\nu}=c_{\eta}>0$ and $\lambda_{\nu}^{s}\equiv 0$. Summarizing, we have $\mu_{\mathrm{od}}=0$, $\mu_{\mathrm{dd}}=c_{\eta}\mathscr{L}^{n}\mres Q$ and $\mu_{\mathrm{cd}}=0$ in \eqref{eq:mainYoungdecomp}. We conclude this example by showing that $(\log\langle \nabla u_{j}\rangle)$ is uniformly bounded in $\sobo^{1,1}(Q)$. Since $0 \leq \log\langle \nabla u_j\rangle \leq \abs{\nabla u_j}$, the $\lebe^1$-boundedness is immediate. By the pairwise disjointness of the single summands in \eqref{eq:sumdiffuse}, \eqref{eq:log2ndbd} and the computation from \eqref{eq:comper1}--\eqref{eq:comper2} yield because of $\varepsilon_{j}=2^{-1}j^{-q}$ that
\begin{align*}
\int_{Q}|\nabla\log\langle\nabla u_{j}\rangle|\dif x & \leq \sum_{i=1}^{j^{n}} \int_{Q_{j,i}}|\nabla\log\langle\nabla u_{j}\rangle|\dif x \\
&\leq 2^{2-n}c_{n}j^{-q(n-1)+n}\left(1+\log(2)+n\log\left(1+ 2j^{q}\|\rho'\|_{\lebe^{\infty}(\R)}^{\frac{1}{n}}\right)\right)\stackrel{j\to\infty}{\longrightarrow} 0.  
\end{align*}
This completes the argument. 
\end{example}
We conclude the present section with a remark that shall underlie the comparison with quantitative compactness approaches, see \S \ref{sec:degsecorder} and especially Theorems \ref{thm:degsecoder} and \ref{thm:energy} below.
\begin{remark}\label{rem:wuppertal}
Let $(u_{j})\subset\sobo^{1,1}(\Omega;\R^{N})$ be uniformly bounded in $\sobo^{1,1}(\Omega;\R^{N})$, and let $u\in\bv(\Omega;\R^{N})$ be such that $u_{j}\stackrel{*}{\rightharpoonup}u$ in $\bv(\Omega;\R^{N})$. If there exists a superlinear Young function $\psi\colon\R_{\geq 0}\to\R_{\geq 0}$ (meaning that $\lim_{t\to\infty}\psi(t)/t=\infty$) such that $\sup_{j\in\mathbb{N}}\|\nabla u_{j}\|_{\lebe^{\psi}(\omega)}<\infty$ for all $\omega\Subset\Omega$, it follows that $\D^{s}u=0$ and 
\begin{align}\label{eq:weako1}
\nabla u_{j} \rightharpoonup \nabla u\;\;\;\text{weakly in}\;\lebe_{\locc}^{1}(\Omega;\R^{N\times n})\;\;\;\text{and}\;\;\;\mu_{\mathrm{dd}}=\mu_{\mathrm{cd}}\mres \Omega=0, 
\end{align}
while $\mu_{\mathrm{od}}\neq 0$ still can happen (see, e.g., Example \ref{ex:Youngmeas0}). 
As established by Examples \ref{ex:Youngmeas1}--\ref{ex:Youngmeas2}, none of the assertions from \eqref{eq:weako1} is implied in the situation of Theorem \ref{thm:phi-slicingII}. 
\end{remark}
\section{Degenerate second order bounds and energy convergence}\label{sec:degsecorder}
\subsection{Degenerate second order bounds} As is typical for Sobolev regularity proofs, one usually derives weighted bounds on the second derivatives of certain minimizing sequences. Assuming such bounds, we now examine their impact on compactness in the following theorem: 
\begin{theorem}[Degenerate second order bounds]\label{thm:degsecoder}
Let $u\in\bv(\Omega;\R^{N})$ and let $(u_{j})\subset\sobo_{\locc}^{2,2}(\Omega;\R^{N})$ be such that $u_{j}\to u$ in $\lebe_{\locc}^{1}(\Omega;\R^{N})$ and $\sup_{j\in\mathbb{N}}\|u_{j}\|_{\sobo^{1,1}(\Omega)}<\infty$. Moreover, suppose that the sequence of gradients $(\D u_{j})$ generates the generalized Young measure $\nu=(\nu_{x},\lambda_{\nu},\nu_{x}^{\infty})$ and that 
\begin{align}\label{eq:logcondo1}
\sup_{j\in\mathbb{N}}\int_{Q}\frac{|\nabla^{2}u_{j}|}{\langle \nabla u_{j}\rangle}\dif x <\infty\qquad\text{for all admissible boxes}\;Q\Subset\Omega. 
\end{align}
Then the following hold: 
\begin{enumerate}
    \item\label{item:HessianYoung1} $\D^{s}u=0$ and hence $u\in\sobo^{1,1}(\Omega;\R^{N})$. 
    \item\label{item:HessianYoung2} $\langle\nu_{x}^{\infty},\mathrm{id}\rangle =0$ $\lambda_{\nu}$--a.e. in $\Omega$.
    \item\label{item:HessianYoung3} For a non-relabelled subsequence, we have $\nabla u_{j}\to\nabla u$ $\mathscr{L}^{n}$--a.e. in $\Omega$, and so $\nu_{x}=\delta_{\nabla u(x)}$ for $\mathscr{L}^{n}$--a.e. $x\in\Omega$. 
    \item\label{item:HessianYoung4} 
    $\mu_{\mathrm{od}}=0$, i.e., the oscillation defect measure vanishes. 
\end{enumerate}
\end{theorem}
In analogy with \cite[\S 8]{GmeinederKristensen2024pq}, part \ref{item:HessianYoung3} can be understood as a \emph{Mazur--type result}. 
Note that \ref{item:HessianYoung3} and \ref{item:HessianYoung4} do not follow from Theorems \ref{thm:phi-sclicing} or \ref{thm:phi-slicingII}, see Example \ref{ex:Youngmeas0}. Therefore, the degenerate second order bound \eqref{eq:logcondo1}, which indeed is achievable for suitable approximating sequences if $\mu\leq 3$ and $\alpha=0$ (see \S\ref{sec:Ekeland}), is strictly stronger than the mere $\lebe^1$-boundedness of $(\nabla(\log(\langle \nabla u_j\rangle)))$ as assumed in Theorem \ref{thm:phi-sclicing}. 
\begin{proof}
\emph{On \ref{item:HessianYoung1} and \ref{item:HessianYoung2}.} This follows from Theorems \ref{thm:phi-sclicing} and \ref{thm:phi-slicingII}  applied with $\Phi = \log$, because \eqref{eq:logcondo1} implies the local uniform $\sobo^{1,1}$--boundedness of $(\log(\langle \nabla u_j \rangle))$ by the Sobolev chain rule.

\emph{On \ref{item:HessianYoung3}.} In order to capture directions of oscillations, we introduce the map 
\begin{align}\label{eq:PhiMap}
\Psi(z)\coloneqq \frac{z}{\langle z\rangle},\qquad\text{whereby}\;\;\;\nabla\Psi(z)=\frac{\mathrm{id}}{\langle z\rangle}-\frac{z\otimes z}{\langle z\rangle^{3}}\qquad\text{for all}\;z\in\R^{N\times n}.
\end{align}
In particular, there exists $c=c(N,n)>0$ such that 
\begin{align}\label{eq:Psiderivbound}
|\nabla\Psi(z)|\leq \frac{c}{\langle z\rangle}\qquad\text{for all}\;z\in\R^{N\times n}. 
\end{align}
Moreover, $\Psi\colon\R^{N\times n}\to \mathbb{B}_{1}(0)$ is bijective with continuous inverse and satisfies, for any sequence $(z_{j})\subset\R^{N\times n}$, 
\begin{align}\label{eq:Psiprop}
|\Psi(z_{j})|\to 1 \Longleftrightarrow |z_{j}|\to\infty. 
\end{align}
Based on \eqref{eq:Psiderivbound}, we find by \eqref{eq:logcondo1} that 
\begin{align*}
\sup_{j\in\mathbb{N}}\int_{Q}|\nabla(\Psi(\nabla u_{j}))|\dif x \leq c\,\sup_{j\in\mathbb{N}}\int_{Q}\frac{|\nabla^{2}u_{j}|}{\langle\nabla u_{j}\rangle}\dif x <\infty\qquad\text{for all admissible boxes}\;Q\Subset\Omega. 
\end{align*}
Now let $Q\Subset\Omega$ be an admissible box. 
By the Rellich--Kondrachov and Riesz--Fischer theorems, there exists $w\in\bv(Q;\R^{N\times n})$ and a non-relabelled subsequence such that $w_{j}\coloneqq\Psi(\nabla u_{j})\to w$ strongly in $\lebe^{1}(Q;\R^{N\times n})$ and $\mathscr{L}^{n}$--a.e. in $Q$. Since $|\Psi(\nabla u_{j})|\leq 1$ $\mathscr{L}^{n}$--a.e. in $Q$ for every $j\in\mathbb{N}$, it follows that $|w|\leq 1$ $\mathscr{L}^{n}$--a.e. in $Q$. We even have $|w|<1$ $\mathscr{L}^{n}$--a.e. in $Q$: Indeed, consider the set $\mathscr{N}\coloneqq \{x\in Q\colon\;|w(x)|=1\}$. For $\mathscr{L}^{n}$--a.e. $x\in\mathscr{N}$, we thus have $|w_{j}(x)|\to |w(x)|=1$ and so, by \eqref{eq:Psiprop}, $|\nabla u_{j}(x)|\to\infty$. Hence, if $\mathscr{L}^{n}(\mathscr{N})>0$, Fatou's lemma allows us to arrive at 
\begin{align*}
\infty = \int_{\mathscr{N}}\liminf_{j\to\infty}|\nabla u_{j}|\dif x \leq \liminf_{j\to\infty}\int_{\mathscr{N}}|\nabla u_{j}|\dif x \leq \sup_{j\in\mathbb{N}}\int_{Q}|\nabla u_{j}|\dif x <\infty, 
\end{align*}
contradicting $\sup_{j\in\mathbb{N}}\|u_{j}\|_{\sobo^{1,1}(\Omega)}<\infty$. In consequence, $w\in\lebe^{\infty}(Q;\mathbb{B}_{1}(0))$ and so, by what has been said after \eqref{eq:Psiderivbound}, 
\begin{align}\label{eq:pointwiseYoung}
\nabla u_{j} = \Psi^{-1}(w_{j}) \to \Psi^{-1}(w)\eqqcolon g \qquad\text{$\mathscr{L}^{n}$--a.e. in $Q$}. 
\end{align}
Fatou's lemma again yields that $g\in\lebe^{1}(Q;\R^{N\times n})$. We then deduce from \eqref{eq:pointwiseYoung} and Lemma \ref{lem:Young_props}\ref{lem:Young_prop1} that $\nu_{x}=\delta_{g(x)}$ for $\mathscr{L}^{n}$--a.e. $x\in Q$. Going back to $\eqref{eq:solis}_{1}$ and recalling from \ref{item:HessianYoung2} that $\langle\nu_{x}^{\infty},\mathrm{id}\rangle=0$ $\lambda_{\nu}$--a.e. in $Q$, it follows that $\D u\mres Q = g\mathscr{L}^{n}\mres Q$. By \ref{item:HessianYoung1}, we infer that $g=\nabla u$ $\mathscr{L}^{n}$--a.e. in $Q$. Hence, \eqref{eq:pointwiseYoung} gives us $\nabla u_{j}\to \nabla u$ $\mathscr{L}^{n}$--a.e. in $Q$. Exhausting $\Omega$ by countably many almost disjoint admissible boxes and passing to the diagonal sequence, we arrive at \ref{item:HessianYoung3}. 

\emph{On \ref{item:HessianYoung4}.} This follows from  \ref{item:HessianYoung3} and the definition of $\mu_{\mathrm{od}}$ from $\eqref{eq:solis}_{5}$. The proof is complete. 
\end{proof}
For future reference, we explicitly record a particularly important case of Theorem \ref{thm:degsecoder}. 
\begin{corollary}\label{cor:degsecorder}
Let $u\in\bv(\Omega;\R^{N})$ and let $(u_{j})\subset\sobo_{\locc}^{2,2}(\Omega;\R^{N})$ be such that $u_{j}\to u$ in $\lebe_{\locc}^{1}(\Omega;\R^{N})$ and $\sup_{j\in\mathbb{N}}\|u_{j}\|_{\sobo^{1,1}(\Omega)}<\infty$. Moreover, suppose that the sequence of gradients $(\D u_{j})$ generates the generalized Young measure $\nu=(\nu_{x},\lambda_{\nu},\nu_{x}^{\infty})$, and that 
\begin{align}\label{eq:locunifbdlog}
\sup_{j\in\mathbb{N}}\int_{Q}\frac{|\nabla^2 u_{j}|^{2}}{\langle\nabla u_{j}\rangle^{3}}\dif x <\infty\qquad\text{for all admissible boxes}\;Q\Subset\Omega. 
\end{align}
Then \eqref{eq:logcondo1} is satisfied and so the conclusions of Theorem \ref{thm:degsecoder} follow.
\end{corollary}
\begin{proof}
By H\"{o}lder's inequality, we have 
\begin{align*}
\sup_{j\in\mathbb{N}}\int_{Q}\frac{|\nabla^2 u_{j}|}{\langle\nabla u_{j}\rangle}\dif x = \sup_{j\in\mathbb{N}}\int_{Q}\frac{|\nabla^2 u_{j}|}{\langle\nabla u_{j}\rangle^{\frac{3}{2}}}\langle\nabla u_{j}\rangle^{\frac{1}{2}}\dif x \leq \sup_{j\in\mathbb{N}}\Big(\int_{Q}\frac{|\nabla^2 u_{j}|^{2}}{\langle\nabla u_{j}\rangle^{3}}\dif x\Big)^{\frac{1}{2}}\sup_{j\in\mathbb{N}}\Big(\int_{Q}\langle\nabla u_{j}\rangle\dif x\Big)^{\frac{1}{2}}. 
\end{align*}
Since $\langle z\rangle \leq |z|+1$ holds for all $z\in\R^{N\times n}$, the uniform $\sobo^{1,1}$--bound  and \eqref{eq:locunifbdlog} combine to \eqref{eq:logcondo1}. The proof is complete. 
\end{proof}

We now proceed to illustrate the effects that are \emph{not} excluded by the preceding theorem. To this end, it is convenient to single out the following auxiliary result.
\begin{lemma}\label{lem:auxsecond}
Let $n\geq 3$ and let $d>0$. Then there exists a purely dimensional constant $c=c(n)>0$ such that, for every $0<\varepsilon<1$, there exist $0<a<1$ and a function $u_{a,\varepsilon}\in\hold_{c}^{\infty}(\ball_{\varepsilon}(0))$ with
\begin{align}\label{eq:constructorvercetti}
\|u_{a,\varepsilon}\|_{\lebe^{1}(\ball_{\varepsilon}(0))}\leq c\varepsilon d\;\;\;\text{and}\;\;\;\|\nabla u_{a,\varepsilon}\|_{\lebe^{1}(\ball_{\varepsilon}(0))}=d, 
\end{align}
and 
\begin{align}\label{eq:constructordiaz}
\int_{\ball_{\varepsilon}(0)}\frac{|\nabla^{2}u_{a,\varepsilon}|^{2}}{\langle\nabla u_{a,\varepsilon}\rangle^{3}}\dif x \leq c\varepsilon^{n-2}. 
\end{align}
\end{lemma}
\begin{proof}
We firstly assume $0<\varepsilon<1$ and $0<a<1$ to be arbitrary. Let $\eta\in\hold_{c}^{\infty}((\frac{1}{4},1);[0,1])$ be such that $\eta=1$ in a small open neighbourhood of $(\frac{1}{2},\frac{3}{4})$. Put 
\begin{align*}
\theta_{a}(t)\coloneqq \frac{1}{(1-a\eta(t))^{2}}-1,\qquad t\in\R, 
\end{align*}
so that $\theta'_{a}(t)=2a\eta'(t)(1-a\eta(t))^{-3}$. Because of $(1+\theta_{a}(t))^{3}\leq 2^{3/2}(1+\theta_{a}(t)^{2})^{3/2}$, we thus get
\begin{align}\label{eq:carlsen}
\frac{|\theta'_{a}(t)|^{2}}{(1+\theta_{a}(t)^{2})^{3/2}} \leq 2^{\frac{3}{2}}\frac{|\theta'_{a}(t)|^{2}}{(1+\theta_{a}(t))^{3}} =2^{\frac{3}{2}}4a^{2}|\eta'(t)|^{2} \stackrel{0<a<1}{\leq} 16|\eta'(t)|^{2}\qquad\text{for all}\;t\in\R.
\end{align}
Now define 
\begin{align*}
    u_{a,\varepsilon}(x)\coloneqq \varepsilon \int_{\frac{|x|}{\varepsilon}}^{\infty}\theta_{a}(t)\dif t ,\qquad x\in \R^{n}.
\end{align*}
Then, if $|x|>\varepsilon$, the domain of integration is contained in $(1,\infty)$, where $\theta_{a}=0$. Since $u_{a,\varepsilon}$ is clearly of class $\hold^{\infty}$, it follows that $u_{a,\varepsilon}\in\hold_{c}^{\infty}(\ball_{\varepsilon}(0))$. Moreover, we have 
\begin{align*}
\nabla u_{a,\varepsilon}(x) =- \theta_{a}\Big(\frac{|x|}{\varepsilon}\Big)\frac{x}{|x|},\;\nabla^{2}u_{a,\varepsilon}(x) =- \left(\frac{1}{\varepsilon}\theta'_{a}\Big(\frac{|x|}{\varepsilon}\Big)\frac{x}{|x|}\otimes\frac{x}{|x|}+\theta_{a}\Big(\frac{|x|}{\varepsilon} \Big)\frac{1}{|x|}\Big(\mathrm{id}-\frac{x\otimes x}{|x|^{2}}\Big)\right),
\end{align*}
and so the orthogonality of the underlying projections for the Frobenius inner product implies that
\begin{align}\label{eq:KGB}
|\nabla u_{a,\varepsilon}(x)|=\left\vert \theta_{a}\Big(\frac{|x|}{\varepsilon}\Big)\right\vert\;\;\;\text{and}\;\;\;|\nabla^{2}u_{a,\varepsilon}(x)|^{2}=\frac{1}{\varepsilon^{2}}\left\vert\theta'_{a}\Big(\frac{|x|}{\varepsilon}\Big)\right\vert^{2} + \frac{n-1}{|x|^{2}}\left\vert\theta_{a}\Big(\frac{|x|}{\varepsilon}\Big)\right\vert^{2}. 
\end{align}

\emph{On Property \eqref{eq:constructorvercetti}.} We recall that $d>0$ is given. For $0<\varepsilon<1$, we choose $a=a_{\varepsilon}>0$ in a way such that $\|\nabla u_{a,\varepsilon}\|_{\lebe^{1}(\ball_{\varepsilon}(0))}=d$. This choice is possible indeed, as can be seen from 
\begin{align*}
\|\nabla u_{a,\varepsilon}\|_{\lebe^{1}(\ball_{\varepsilon}(0))}\stackrel{\eqref{eq:KGB}}{=} \mathscr{H}^{n-1}(\mathbb{S}^{n-1})\int_{0}^{\varepsilon}r^{n-1}\left\vert \theta_{a}\Big(\frac{r}{\varepsilon}\Big)\right\vert\dif r = \mathscr{H}^{n-1}(\mathbb{S}^{n-1})\varepsilon^{n}\int_{0}^{1}s^{n-1}\theta_{a}(s)\dif s
\end{align*}
and the fact that 
\begin{align*}
\Theta(a)\coloneqq \int_{0}^{1}s^{n-1}\theta_{a}(s)\dif s \begin{cases}
\searrow 0&\qquad\text{if}\;a\searrow 0, \\ 
\nearrow \infty&\qquad\text{if}\;a\nearrow 1.
\end{cases}
\end{align*}
Clearly, $\Theta$ is continuous, from where the existence of such an $a=a_{\varepsilon}>0$ follows. This settles the second part of \eqref{eq:constructorvercetti}, from where the first part follows from Poincar\'{e}'s inequality.

\emph{On Property \eqref{eq:constructordiaz}.} With the choice of $a>0$ just fixed, we estimate  
\begin{align*}
\int_{\ball_{\varepsilon}(0)}\frac{|\nabla^{2}u_{a,\varepsilon}(x)|^{2}}{\langle\nabla u_{a,\varepsilon}\rangle^{3}}\dif x & \stackrel{\eqref{eq:KGB}}{=} \mathscr{H}^{n-1}(\mathbb{S}^{n-1})\int_{0}^{\varepsilon}r^{n-1}\frac{\frac{1}{\varepsilon^{2}}\left\vert\theta'_{a}\Big(\frac{r}{\varepsilon}\Big)\right\vert^{2} + \frac{n-1}{r^{2}}\left\vert\theta_{a}\Big(\frac{r}{\varepsilon}\Big)\right\vert^{2}}{\Big(1+\left\vert \theta_{a}\Big(\frac{r}{\varepsilon}\Big)\right\vert^{2}\Big)^{\frac{3}{2}}}\dif r \\ 
& = \mathscr{H}^{n-1}(\mathbb{S}^{n-1})\varepsilon^{n-2}\int_{0}^{1}s^{n-1}\frac{\left\vert\theta'_{a}(s)\right\vert^{2} + \frac{n-1}{s^{2}}\left\vert\theta_{a}(s)\right\vert^{2}}{\big(1+\left\vert \theta_{a}(s)\right\vert^{2}\big)^{\frac{3}{2}}}\dif s \\ 
& \leq \mathscr{H}^{n-1}(\mathbb{S}^{n-1})\varepsilon^{n-2}\int_{0}^{1}\frac{\left\vert\theta'_{a}(s)\right\vert^{2}}{\big(1+\left\vert \theta_{a}(s)\right\vert^{2}\big)^{\frac{3}{2}}}\dif s + c'\mathscr{H}^{n-1}(\mathbb{S}^{n-1})\varepsilon^{n-2} \\ 
& \!\stackrel{\eqref{eq:carlsen}}{\leq} 16\|\eta'\|_{\lebe^{\infty}(\R)}^{2}\mathscr{H}^{n-1}(\mathbb{S}^{n-1})\varepsilon^{n-2} + c'\mathscr{H}^{n-1}(\mathbb{S}^{n-1})\varepsilon^{n-2}, 
\end{align*}
where 
\begin{align*}
c' & \coloneqq (n-1)\int_{0}^{1} \frac{|\theta_{a}(s)|^{2}}{s^{2}(1+|\theta_{a}(s)|^{2})^{\frac{3}{2}}}\dif s \stackrel{\theta_{a}(s)=0\;\text{if}\;0<s<\frac{1}{4}}{\leq} (n-1)\Big(\int_{\frac{1}{4}}^{1} \frac{\dif s}{s^{2}}\Big)<\infty. 
\end{align*}
Thus, \eqref{eq:constructordiaz} follows, and the proof is complete. 
\end{proof}
Our first example confirms that the assumptions of Theorem \ref{thm:degsecoder} do not rule out $\mu_{\mathrm{cd}}\neq 0$. 
\begin{example}[$\mu_{\mathrm{od}}=0,\mu_{\mathrm{dd}}=0,\mu_{\mathrm{cd}}\neq 0$]\label{ex:youngmeas3} Let $n\geq 3$, $\Omega=\ball_{1}(0)$ and put $d=1$. For an arbitrary $0<\varepsilon<1$, Lemma \ref{lem:auxsecond} provides us with $a=a_{\varepsilon}\in (0,1)$ such that $u_{\varepsilon}\coloneqq u_{a_{\varepsilon},\varepsilon}$ satisfies $\|u_{\varepsilon}\|_{\lebe^{1}(\ball_{1}(0))}\to 0$ as $\varepsilon\searrow 0$ and $\|\nabla u_{\varepsilon}\|_{\lebe^{1}(\ball_{1}(0))}=1$ for all $0<\varepsilon<1$. Lastly, Lemma \ref{lem:auxsecond} even gives us 
\begin{align}\label{eq:stronger1}
\lim_{\varepsilon\searrow 0}\int_{Q}\frac{|\nabla^{2}u_{\varepsilon}|^{2}}{\langle\nabla u_{\varepsilon}\rangle^{3}}\dif x = 0\qquad\text{for all admissible boxes}\;Q\Subset\Omega, 
\end{align}
whereby Theorem \ref{thm:degsecoder} applies in view of Corollary \ref{cor:degsecorder}. Because of $\spt(u_{\varepsilon})\subset\ball_{\varepsilon}(0)$ and the fact that $\|\nabla u_{\varepsilon}\|_{\lebe^{1}(\ball_{\varepsilon}(0))}=1$ for all $0<\varepsilon<1$, we conclude that 
\begin{align*}
    |\nabla u_{\varepsilon}|\mathscr{L}^{n}\stackrel{*}{\rightharpoonup}\delta_{0}\qquad\text{as}\;\varepsilon\searrow 0. 
\end{align*}
Clearly, $u_{\varepsilon}\stackrel{*}{\rightharpoonup} u=0$ in $\bv(\ball_{1}(0))$ and $\nabla u_{\varepsilon}\to \nabla u$ $\mathscr{L}^{n}$--a.e. in $\ball_{1}(0)$. Hence, $\nu_{x}=\delta_{0}$ for $\mathscr{L}^{n}$--a.e. $x\in\ball_{1}(0)$ by Lemma \ref{lem:Young_props}\ref{lem:Young_prop1}, and so it follows from $\eqref{eq:solis}_{3}$ that $a_{\nu}=0$ and $\lambda_{\nu}^{s}=\delta_{0}$. In particular, $\mu_{\mathrm{od}}=0,\mu_{\mathrm{dd}}=0$ and $\mu_{\mathrm{cd}}\neq 0$.
\end{example}
We now modify Example \ref{ex:Youngmeas2} in order to deal with the case $\mu_{\mathrm{dd}}\neq 0$. 
\begin{example}[$\mu_{\mathrm{od}}=0,\mu_{\mathrm{dd}}\neq0,\mu_{\mathrm{cd}}=0$]\label{ex:youngmeas4}
Again, let $n\geq 3$ and choose $q>\frac{n}{n-2}$. For each $j\in\mathbb{N}$, we apply Lemma \ref{lem:auxsecond} with $d=d_{j}=j^{-n}$ and $\varepsilon=\varepsilon_{j}=\frac{1}{2}j^{-q}$. This, in turn, determines $a=a_{j}\in (0,1)$. For $\Omega=Q=(0,1)^{n}$, we adopt the conventions of Example \ref{ex:Youngmeas2} and define 
\begin{align*}
u_{j}(x)\coloneqq \sum_{i=1}^{j^{n}}u_{a_{j},\varepsilon_{j}}(x-x_{j,i}),\qquad x\in (0,1)^{n}. 
\end{align*}
Again, the supports of the single summands are pairwise disjoint. This allows us to compute
\begin{align*}
\|u_{j}\|_{\lebe^{1}(Q)} & = j^{n}\|u_{a_{j},\varepsilon_{j}}\|_{\lebe^{1}(\ball_{\varepsilon_{j}}(0))} \stackrel{\eqref{eq:constructorvercetti}}{\leq} c\varepsilon_{j} \to 0,\qquad j\to\infty 
\end{align*}
together with 
\begin{align*}
\|\nabla u_{j}\|_{\lebe^{1}(Q)}=\sum_{i=1}^{j^{n}}\frac{1}{j^{n}}=1\;\;\;\text{and}\;\;\;\int_{Q}\frac{|\nabla^{2}u_{j}|^{2}}{\langle \nabla u_{j}\rangle^{3}}\dif x \stackrel{\eqref{eq:constructordiaz}}{\leq}  c\sum_{i=1}^{j^{n}}\varepsilon_{j}^{n-2} = cj^{n}j^{-q(n-2)}\stackrel{j\to\infty}{\longrightarrow} 0
\end{align*}
because of $q>\frac{n}{n-2}$. Hence, Theorem \ref{thm:degsecoder} applies via Corollary \ref{cor:degsecorder}, and we have $u_j \stackrel{*}{\rightharpoonup} 0$ in $\bv(\Omega)$. By $\nabla u_j \to 0$ $\mathscr{L}^{n}$--a.e. and Lemma \ref{lem:Young_props}\ref{lem:Young_prop1}, we have $\nu_x = \delta_0$ for $\mathscr L^{n}$--a.e. $x \in \Omega$, whereby $\langle \nu_x, |\cdot|\rangle =0$ $\mathscr{L}^{n}$--a.e. in $\Omega$. The same argument as in Example \ref{ex:Youngmeas2} shows that $\abs{\nabla u_j}\mathscr{L}^{n}\stackrel{*}{\rightharpoonup} \mathscr{L}^{n}$ in $\mathrm{RM}_{\mathrm{fin}}(\Omega)$. By $\eqref{eq:solis}_{3}$, we infer $a_\nu = 1$ and $\lambda_{\nu}^{s}=0$. By the pointwise convergence $\abs{\nabla u_j} \to 0$ $\mathscr{L}^{n}$--a.e. in $\Omega$, this shows $\mu_{\mathrm{od}}= \mu_{\mathrm{cd}}=0$ and $\mu_{\mathrm{dd}} = \mathscr{L}^{n}\mres \Omega$. 
\end{example} 

\subsection{Energy convergence}
Next, we examine scenarios where the bulk parts of the energies converge in the weak*--sense. In this case, the Mazur--type result $\nabla u_{j}\to\nabla u$ $\mathscr{L}^{n}$--a.e. from Theorem \ref{thm:degsecoder}\ref{item:HessianYoung3} can be improved to strong convergence in $\lebe_{\locc}^{1}$, and shall form the second key ingredient in the proof of Theorem \ref{thm:main1}.  
\begin{theorem}[Weak*--energy convergence]\label{thm:energy}
Let $F\in\hold(\R^{N\times n})$ be convex and of linear growth in the sense of \eqref{eq:growth} with $p=1$. Suppose that $(u_{j})\subset\sobo_{\locc}^{1,1}(\Omega;\R^{N})$  and $u\in\bv(\Omega;\R^{N})$ are such that $\sup_{j\in\mathbb{N}}\|u_{j}\|_{\sobo^{1,1}(\Omega)}<\infty$, $u_{j}\to u$ in $\lebe_{\locc}^{1}(\Omega;\R^{N})$ and that $(\D u_{j})$ generates the generalized Young measure $\nu=(\nu_{x},\lambda_{\nu},\nu_{x}^{\infty})$. Lastly, assume that 
\begin{align}\label{eq:sindarov}
    F(\nabla u_{j})\mathscr{L}^{n}\mres\Omega \stackrel{*}{\rightharpoonup} F(\nabla u)\mathscr{L}^{n}\mres\Omega\qquad\text{in}\;\mathrm{RM}_{\mathrm{fin}}(\Omega), 
\end{align}
where $\nabla u$ denotes the approximate gradient of $u$, see \eqref{eq:RN}. Then we have:
\begin{enumerate}
    \item\label{item:sindarov1} $\D^{s}u=0$ and hence $u\in\sobo^{1,1}(\Omega;\R^{N})$. 

\end{enumerate}
If $F$ moreover is \emph{strictly convex}, then the following hold:
 \begin{enumerate}  [label=(\upshape\alph*), start=2] \item\label{item:sindarov2} $\nu_{x}=\delta_{\nabla u(x)}$ for $\mathscr{L}^{n}$--a.e. $x\in\Omega$.
    \item\label{item:sindarov3} $\nabla u_{j}\to\nabla u$ \emph{strongly in} $\lebe_{\locc}^{1}(\Omega;\R^{N\times n})$. 
    \item\label{item:sindarov4} $\mu_{\mathrm{od}}=\mu_{\mathrm{dd}}=\mu_{\mathrm{cd}}\mres\Omega =0$. 
    \item\label{item:sindarov5} If \eqref{eq:sindarov} is strengthened to weak*-convergence in $\mathrm{RM}_{\mathrm{fin}}(\overline{\Omega})$, then \ref{item:sindarov3} improves to $\nabla u_{j}\to\nabla u$ \emph{strongly in} $\lebe^{1}(\Omega;\R^{N\times n})$.
\end{enumerate}
\end{theorem}
\begin{proof}
\emph{On \ref{item:sindarov1}.} We recall \eqref{eq:growth} with $p=1$, which fixes $c_{1},c_{2},c_{3}>0$. Let $\varphi\in\hold_{0}(\Omega;\R_{\geq 0})$. For an arbitrary $\varepsilon>0$, we choose by Lemma \ref{lem:totaldualweighted} a map $\psi\in\hold_{c}^{\infty}(\Omega;\R^{N\times n})$ with $|\psi|\leq\varphi$ and 
\begin{align*}
\int_{\Omega}\varphi\dif|\D u | \leq \int_{\Omega}\psi\cdot\dif \D u  + \frac{\varepsilon}{c_{1}}. 
\end{align*}
Since our assumptions imply that $u_{j}\stackrel{*}{\rightharpoonup}u$ in $\bv(\Omega;\R^{N})$, we find that 
\begin{align*}
c_{1}\int_{\Omega}\varphi\dif|\D u| & \leq c_{1}\int_{\Omega}\psi\cdot\dif\D u + \varepsilon = \lim_{j\to\infty}c_{1}\int_{\Omega}\psi\cdot\nabla u_{j}\dif x  + \varepsilon \leq  \limsup_{j\to\infty}c_{1}\int_{\Omega}\varphi |\nabla u_{j}|\dif x + \varepsilon \\ 
& \leq \limsup_{j\to\infty}\int_{\Omega}\varphi \big(F(\nabla u_{j})+c_{2}\big)\dif x + \varepsilon \stackrel{\eqref{eq:sindarov}}{=}  \int_{\Omega}\varphi \big(F(\nabla u)+c_{2}\big)\dif x + \varepsilon. 
\end{align*}
We send $\varepsilon\searrow 0$. 
By arbitrariness of $\varphi\in\hold_{0}(\Omega;\R_{\geq 0})$, the resulting inequality implies that $|\D u|\leq \frac{1}{c_{1}}(F(\nabla u)+c_{2})\mathscr{L}^{n}\mres\Omega$ as an inequality for measures. In particular, $\D^{s}u\equiv 0$ as claimed in \ref{item:sindarov1}.

\emph{On \ref{item:sindarov2}.} Let us note that, by convexity and linear growth, the strong recession function exists and equals the usual recession function. By the generation theorem for generalized GYMs, \eqref{eq:generation_YM} yields
\begin{align}\label{eq:gukeshd}
\begin{split}
F(\nabla u_{j})\mathscr{L}^{n}\mres\Omega & \stackrel{*}{\rightharpoonup} \langle \nu_{x},F\rangle\mathscr{L}^{n}\mres\Omega + \langle \nu_{x}^{\infty},F^{\infty}\rangle\lambda_{\nu}\mres\Omega \stackrel{\eqref{eq:sindarov}}{=} F(\nabla u)\mathscr{L}^{n}\mres\Omega  
\end{split}
\end{align}
in $\mathrm{RM}_{\mathrm{fin}}(\Omega)$. Hence, $\langle\nu_{x}^{\infty},F^{\infty}\rangle\lambda_{\nu}^{s}\mres\Omega\equiv 0$, so that the ultimate identity in \eqref{eq:gukeshd} yields
\begin{align}\label{eq:juguerte}
F(\nabla u) = \langle\nu_{x},F\rangle + a_{\nu}\langle\nu_{x}^{\infty},F^{\infty}\rangle\qquad\text{$\mathscr{L}^{n}$--a.e. in $\Omega$}.
\end{align}
On the other hand, by \eqref{eq:growth} with $p=1$, there exists $c>0$ such that $F^{\infty}\geq c\,|\cdot|$. Since $\nu_{x}^{\infty}$ is a probability measure on $\mathbb{S}^{Nn-1}$, we may thus deduce that
\begin{align}\label{eq:mrmonk}
\langle \nu_{x}^{\infty},F^{\infty}\rangle = \int_{\mathbb{S}^{Nn-1}}F^{\infty}(z)\dif\nu_{x}^{\infty} \geq c\int_{\mathbb{S}^{Nn-1}}|z|\dif\nu_{x}^{\infty}=c>0,\qquad x\in\Omega.
\end{align}
Hence, $\lambda_{\nu}^{s}\mres\Omega\equiv 0$. We claim that the strict convexity of $F$ improves this to $a_{\nu}=0$ $\mathscr{L}^{n}$--a.e.. To this end, we recall from Lemma \ref{lem:uperinho} that $F(z+z')\leq F(z)+F^{\infty}(z')$ for all $z,z'\in\R^{N\times n}$. At this stage, we have $\nabla u(x)=\langle \nu_{x},\mathrm{id}\rangle + a_{\nu}(x)\langle\nu_{x}^{\infty},\mathrm{id}\rangle$ for $\mathscr{L}^{n}$--a.e. $x\in\Omega$ due to $\eqref{eq:solis}_{2}$, $\lambda_{\nu}^{s}\mres\Omega=0$ and \ref{item:sindarov1}. We thus  obtain by the preceding inequality with $z=\langle\nu_{x},\mathrm{id}\rangle$, $z'=a_{\nu}(x)\langle\nu_{x}^{\infty},\mathrm{id}\rangle$ in the first, the positive $1$--homogeneity of $F^{\infty}$ and $a_{\nu}\geq 0$ in the second and Jensen's inequality in the third step for $\mathscr{L}^{n}$--a.e. $x\in\Omega$ that 
\begin{align}\label{eq:juguerte1}
\begin{split}
F(\nabla u(x)) &\leq F(\langle \nu_{x},\mathrm{id}\rangle) + F^{\infty}\big( a_{\nu}(x)\langle \nu_{x}^{\infty},\mathrm{id}\rangle\big) = F(\langle\nu_{x},\mathrm{id}\rangle) + a_{\nu}(x)F^{\infty}(\langle\nu_{x}^{\infty},\mathrm{id}\rangle) \\ 
& \leq \langle\nu_{x},F\rangle + a_{\nu}(x)\langle\nu_{x}^{\infty},F^{\infty}\rangle \stackrel{\eqref{eq:juguerte}}{=} F(\nabla u(x)). 
\end{split}
\end{align}
Based on the strict convexity of $F$, Lemma \ref{lem:uperinho} tells us that the first inequality in \eqref{eq:juguerte1} is strict provided that $a_{\nu}(x)\langle\nu_{x}^{\infty},\mathrm{id}\rangle\neq 0$. Hence, \eqref{eq:juguerte1} yields a contradiction unless $a_{\nu}(x)\langle\nu_{x}^{\infty},\mathrm{id}\rangle=0$. Now suppose that $A\coloneqq \{a_{\nu}>0\}$ satisfies $\mathscr{L}^{n}(A)>0$. Then for $\mathscr{L}^{n}$--a.e. $x\in A$, we must have $\langle\nu_{x}^{\infty},\mathrm{id}\rangle=0$ and so, with $c>0$ as in \eqref{eq:mrmonk},
\begin{align}\label{eq:ottmarhitzfeld}
F^{\infty}(a_{\nu}(x)\langle\nu_{x}^{\infty},\mathrm{id}\rangle)=a_{\nu}(x) F^{\infty}(0) = 0 <a_{\nu}(x)c \stackrel{\eqref{eq:mrmonk}}{\leq} a_{\nu}(x)\langle \nu_{x}^{\infty},F^{\infty}\rangle. 
\end{align}
Again, this leads to a contradiction to \eqref{eq:juguerte1}. In conclusion, $a_{\nu}=0$ $\mathscr{L}^{n}$--a.e. in $\Omega$, which implies $\D u = \nabla u\mathscr{L}^{n}\mres\Omega$ by \ref{item:sindarov1} and $\D u=\langle\nu_{x},\mathrm{id}\rangle\mathscr{L}^{n}\mres\Omega$ by $\eqref{eq:solis}_{2}$. Thus, $\nabla u(x)=\langle\nu_{x},\mathrm{id}\rangle$ for $\mathscr{L}^{n}$--a.e. $x\in\Omega$, and hence  
\begin{align}\label{eq:enero}
F(\langle \nu_{x},\mathrm{id}\rangle)\leq \langle \nu_{x},F\rangle \stackrel{\eqref{eq:juguerte1}}{=} F(\nabla u(x)) = F(\langle\nu_{x},\mathrm{id}\rangle)\qquad\text{for $\mathscr{L}^{n}$--a.e. $x\in\Omega$}.
\end{align}
Since $F$ is strictly convex, the ultimate identity entails that $\nu_{x}=\delta_{\nabla u(x)}$ for $\mathscr{L}^{n}$--a.e. $x\in\Omega$. This is certainly clear to the experts, but we give the argument for the reader's convenience: For $\mathscr{L}^{n}$--a.e. $x\in\Omega$, let $\xi\coloneqq \langle \nu_{x},\mathrm{id}\rangle$ and choose $\zeta\in\partial F(\xi)$. The strict convexity of $F$ implies $h(z)\coloneqq F(z)-F(\xi)-\zeta\cdot(z-\xi)\geq 0$ with equality if and only if $z=\xi$. Integrating the previous inequality with respect to $\nu_{x}$ yields 
\begin{align*}
0\leq \langle\nu_{x},h\rangle=\int_{\R^{N\times n}}F(z)\dif\nu_{x} - F(\xi) - \zeta\cdot\big(\langle\nu_{x},\mathrm{id}\rangle -\xi \big) = \int_{\R^{N\times n}}F(z)\dif\nu_{x} - F(\xi) \stackrel{\eqref{eq:enero}}{\leq} 0. 
\end{align*}
Since $h>0$ on $\R^{N\times n}\setminus\{\xi\}$ and $\nu_{x}$ is a probability measure, we deduce that $\nu_{x}=\delta_{\langle\nu_{x},\mathrm{id}\rangle}=\delta_{\nabla u(x)}$. From here, \ref{item:sindarov2} follows. 

\emph{On \ref{item:sindarov3}.} Let $\ball_{r}(x_{0})\Subset\Omega$ be a ball. Since $\lambda_{\nu}\mres\Omega=0$ as established above in the proof of \ref{item:sindarov2} and so $\lambda_{\nu}(\partial\!\ball_{r}(x_{0}))=0$, it is not too difficult to see that $(\D u_{j}|_{\ball_{r}(x_{0})})$ generates the Young measure $(\delta_{\nabla u(x)},0,\nu_{x}^{\infty})\mres\ball_{r}(x_{0})$. Lemma \ref{lem:Young_props}\ref{lem:Young_prop3} then yields $\nabla u_{j}\to \nabla u$ strongly in $\lebe^{1}(\ball_{r}(x_{0});\R^{N\times n})$. By  finite coverings by balls, we deduce \ref{item:sindarov3}. 

\emph{On \ref{item:sindarov4}.} Assertion \ref{item:sindarov2} entails $\mu_{\mathrm{od}}=0$, while the argument following \eqref{eq:ottmarhitzfeld} yields $a_{\nu}=0$ $\mathscr{L}^{n}$--a.e. in $\Omega$ and so $\mu_{\mathrm{dd}}=0$. Lastly, $\mu_{\mathrm{cd}}\mres\Omega=0$ has been established after \eqref{eq:mrmonk}. 

\emph{On \ref{item:sindarov5}.} If \eqref{eq:sindarov} holds in $\mathrm{RM}_{\mathrm{fin}}(\overline{\Omega})$, then it follows by analogous means as above that $\lambda_{\nu}\equiv 0$ on $\overline{\Omega}$. The assertion from \ref{item:sindarov5} then again follows from Lemma \ref{lem:Young_props}\ref{lem:Young_prop3}. The proof is complete. 
\end{proof}
Note that, even subject to strict convexity, \eqref{eq:sindarov} does not imply $\lambda_{\nu}^{s}= 0$ or $\mu_{\mathrm{cd}}=0$ in $\mathrm{RM}(\overline{\Omega})$. 
\begin{example}\label{ex:bdrydata}
Put $F=\langle\cdot\rangle$, $\Omega=(0,1)$, $u_{j}(x)=\max\{0,1-jx\}$ and $u=0$. Then we have $|u'_{j}|=j\mathbbm{1}_{(0,1/j)}$ and, because of $\sqrt{j^{2}+1}-1\leq j$, obtain for all $\varphi\in\hold_{0}((0,1))$ that 
\begin{align*}
\left\vert\int_{0}^{1}\varphi\cdot(F(u'_{j})-F(0))\dif x\right\vert & \leq \int_{0}^{1/j}|\varphi|\big(\sqrt{j^{2}+1}-1\big)\dif x  \leq \dashint_{0}^{1/j}|\varphi(x)|\dif x \to |\varphi(0)|=0.
\end{align*}
Hence, \eqref{eq:sindarov} holds. Yet, we have $\|u'_{j}-u'\|_{\lebe^{1}((0,1))}=1$ for all $j\in\mathbb{N}$ and it is not too difficult to see that $\lambda_{\nu}^{s}=\mu_{\mathrm{cd}}=\delta_{0}\neq 0$ in $\mathrm{RM}_{\mathrm{fin}}(\overline{\Omega})$.
\end{example}

For the next result, Corollary \ref{cor:energy} below, it is convenient to single out the following lemma.
\begin{lemma}\label{lem:helpfulmeas}
Let $\Omega'\subset\R^{n}$ be open and bounded. Moreover, let $\mu,\mu_{1},...\in\mathrm{RM}_{\mathrm{fin}}^{+}(\Omega')$ be such that 
\begin{enumerate}
\item\label{item:meashelp1}$\mu_{j}(\Omega')\to\mu(\Omega')$ and 
\item\label{item:meashelp2}$\mu(U)\leq\liminf_{j\to\infty}\mu_{j}(U)$ for all open subsets $U\subset\Omega'$. 
\end{enumerate}
If $\omega'\Subset\Omega'$ is open with $\mu(\partial\omega')=0$, then $\mu_{j}\mres\omega'\stackrel{*}{\rightharpoonup}\mu\mres\omega'$. 
\end{lemma}
\begin{proof}
Define $\mu'_{j}\coloneqq \mu_{j}\mres\omega'$ and $\mu'\coloneqq \mu\mres\omega'$. Then, for any open $U\subset\Omega'$, we have $\mu'(U)\leq \liminf_{j\to\infty}\mu'_{j}(U)$. Thus, for any continuous $g\colon\Omega'\to\R_{\geq 0}$, Fatou's lemma  gives us 
\begin{align}\label{eq:josef}
\begin{split}
\int_{\Omega'}g\dif\mu'  = \int_{0}^{\infty}\mu'(\{g>t\})\dif t & \leq \int_{0}^{\infty}\liminf_{j\to\infty}\mu'_{j}(\{g>t\})\dif t \\ &\leq \liminf_{j\to\infty}\int_{0}^{\infty}\mu'_{j}(\{g>t\})\dif t = \liminf_{j\to\infty}\int_{\Omega'}g\dif\mu'_{j}. 
\end{split}
\end{align}
Now, $U=\Omega'\setminus\overline{\omega'}$ is open, and so $\mu(\partial\omega')=0$ yields 
\begin{align}\label{eq:rea}
\begin{split}
\limsup_{j\to\infty}\mu'_{j}(\Omega') & \leq \limsup_{j\to\infty}(\mu_{j}(\Omega')-\mu_{j}(U))\stackrel{\text{\ref{item:meashelp1}}}{\leq} \mu(\Omega')-\liminf_{j\to\infty}\mu_{j}(U)\\ & \!\!\!\!\!\!\!\!\stackrel{\text{\ref{item:meashelp2}}}{\leq} \mu(\Omega')-\mu(U)\stackrel{\mu(\partial\omega')=0}{=}\mu'(\Omega') \leq \liminf_{j\to\infty}\mu'_{j}(\Omega')\;\text{and so}\;\mu'_{j}(\Omega')\to\mu'(\Omega').
\end{split}
\end{align}
Now let $\varphi\in\hold_{0}(\omega')$, tacitly extended to $\Omega'$ by zero, and put $M\coloneqq \|\varphi\|_{\lebe^{\infty}(\Omega')}$. Applying \eqref{eq:josef} to the non--negative function  $g=M-\varphi$, we obtain 
\begin{align*}
M\mu'(\Omega')-\int_{\Omega'}\varphi\dif\mu' \stackrel{\eqref{eq:josef}}{\leq} \liminf_{j\to\infty}\int_{\Omega'}(M-\varphi)\dif\mu'_{j} \stackrel{{\eqref{eq:rea}_{2}}}{\leq}M\mu'(\Omega') - \limsup_{j\to\infty}\int_{\Omega'}\varphi\dif\mu'_{j}.
\end{align*}
Similarly, using $g=M+\varphi$,  \eqref{eq:josef} and $\eqref{eq:rea}_{2}$  combine to the requisite reverse inequality for the liminf. The proof is complete. 
\end{proof}
We state the following key corollary in slightly higher generality than actually needed for the proof of Theorem \ref{thm:main1}. The reason is its direct applicability to the Ekeland--type vanishing viscosity sequences to be constructed in \S\ref{sec:Ekeland} below, see Remark \ref{rem:Ekelandfull}. 
\begin{corollary}\label{cor:energy}
Let $F\in\hold(\R^{N\times n})$ be strictly convex and of linear growth in the sense of \eqref{eq:growth} with $p=1$. Moreover, let $u_{0}\in\sobo^{1,1}(\Omega;\R^{N})$, $u\in\bv(\Omega;\R^{N})$. Then the following are equivalent: 
\begin{enumerate}
\item\label{item:lukastrinktkakao1} $u\in\sobo^{1,1}(\Omega;\R^{N})$, 
\item\label{item:lukastrinktkakao2} Let  $(u_{0,j})\subset\sobo^{1,1}(\Omega;\R^{N})$ be such that $\|u_{0}-u_{0,j}\|_{\sobo^{1,1}(\Omega)}\to0$. Moreover, for each $j\in\mathbb{N}$, let $u_{j}\in u_{0,j}+\sobo_{0}^{1,1}(\Omega;\R^{N})$ be such that $(u_{j})$ satisfies $u_{j}\stackrel{*}{\rightharpoonup} u$ in $\bv(\Omega;\R^{N})$ and \begin{align}\label{eq:recovery1}
\mathscr{F}[u_{j};\Omega] \to \overline{\mathscr{F}}_{u_{0}}^{*}[u;\Omega],\qquad j\to\infty, 
\end{align}
where $\overline{\mathscr{F}}_{u_{0}}^{*}[-;\Omega]$ is as in \eqref{eq:relaxedfunctional}.  Then we have \eqref{eq:sindarov} and there holds $\nabla u_{j}\to\nabla u$ strongly in $\lebe_{\locc}^{1}(\Omega;\R^{N\times n})$.  
\end{enumerate}
\end{corollary}
\begin{proof}
\emph{On \ref{item:lukastrinktkakao1}$\Rightarrow$\ref{item:lukastrinktkakao2}.} Let $\Omega'\subset\R^{n}$ be open and bounded with $\Omega\Subset\Omega'$ and let, by slight abuse of notation, $u_{0}\in\sobo^{1,1}(\Omega';\R^{N})$. We define measures on $\Omega'$ by 
\begin{align*}
\mu_{j} & \coloneqq F(\nabla u_{j})\mathscr{L}^{n}\mres\Omega + F^{\infty}(\mathrm{tr}_{\partial\Omega}(u_{0}-u_{0,j})\otimes\nu_{\partial\Omega})\mathscr{H}^{n-1}\mres\partial\Omega + F(\nabla u_{0})\mathscr{L}^{n}\mres (\Omega'\setminus\Omega), \\ \mu &\coloneqq F(\nabla u)\mathscr{L}^{n}\mres\Omega + F^{\infty}(\mathrm{tr}_{\partial\Omega}(u_{0}-u)\otimes\nu_{\partial\Omega})\mathscr{H}^{n-1}\mres\partial\Omega+ F(\nabla u_{0})\mathscr{L}^{n}\mres (\Omega'\setminus\Omega).
\end{align*}
By \eqref{eq:growth} with $p=1$ and potentially adding $c_{2}$ to $F$, it is no loss of generality in this proof to assume that $F\geq 0$. We note that, since $F^{\infty}$ is convex and of linear growth, it is Lipschitz with some Lipschitz constant $L>0$. Therefore, 
\begin{align}\label{eq:brianadams}
\begin{split}
\left\vert  \int_{\partial\Omega}F^{\infty}(\mathrm{tr}_{\partial\Omega}(u_{0}-u_{0,j})\otimes\nu_{\partial\Omega})\dif\mathscr{H}^{n-1}\right\vert &\leq c(n,N)L\int_{\partial\Omega}|\mathrm{tr}_{\partial\Omega}(u_{0,j}-u_{0})|\dif\mathscr{H}^{n-1} \\ & \leq c(\Omega,n,N,L)\|u_{0,j}-u_{0}\|_{\sobo^{1,1}(\Omega)}\to 0
\end{split}
\end{align}
as $j\to\infty$ by our assumptions on $u_{0,j}$. This entails that 
\begin{align*}
\mu(\Omega') & \stackrel{\text{\ref{item:lukastrinktkakao1}}}{=} \overline{\mathscr{F}}_{u_{0}}^{*}[u;\Omega] + \int_{\Omega'\setminus\overline{\Omega}}F(\nabla u_{0})\dif x \stackrel{\eqref{eq:recovery1}}{=} \lim_{j\to\infty}\mathscr{F}[u_{j};\Omega]+\int_{\Omega'\setminus\overline{\Omega}}F(\nabla u_{0})\dif x \\ 
& = \lim_{j\to\infty} \Big(\mu_{j}(\Omega') -\int_{\partial\Omega}F^{\infty}(\mathrm{tr}_{\partial\Omega}(u_{0}-u_{0,j})\otimes\nu_{\partial\Omega})\dif\mathscr{H}^{n-1} \Big) \stackrel{\eqref{eq:brianadams}}{=} \lim_{j\to\infty}\mu_{j}(\Omega'). 
\end{align*}
Hence, Lemma \ref{lem:helpfulmeas}\ref{item:meashelp1} is fulfilled by \eqref{eq:recovery1}. On the other hand, defining $\overline{w}\coloneqq \mathbbm{1}_{\Omega}w+\mathbbm{1}_{\Omega'\setminus\overline{\Omega}}u_{0}$ for $w\in\bv(\Omega;\R^{N})$, it is well known that $u_{j}\stackrel{*}{\rightharpoonup} u$ in $\bv(\Omega;\R^{N})$ implies $\overline{u}_{j}\stackrel{*}{\rightharpoonup} \overline{u}$ in $\bv(\Omega';\R^{N})$. Now let $U\subset\Omega'$ be open. Then we have $\overline{u}_{j}\stackrel{*}{\rightharpoonup} \overline{u}$ in $\bv(U;\R^{N})$, and explicitly note that we do not have to require $|\D\overline{u}|(\partial U)=0$ for this conclusion. Now, we apply Reshetnyak's lower semicontinuity theorem (see Proposition \ref{prop:Reshetnyak}) to the functional $\lambda\mapsto F[\lambda](U)$. This yields $\mu(U)\leq \liminf_{j\to\infty}\mu_{j}(U)$, and so Lemma \ref{lem:helpfulmeas}\ref{item:meashelp2} is fulfilled too. 

Thus, Lemma \ref{lem:helpfulmeas} yields $F(\nabla u_{j})\mathscr{L}^{n}\mres\omega'\stackrel{*}{\rightharpoonup} F(\nabla u)\mathscr{L}^{n}\mres\omega'$ for any open set $\omega'\Subset\Omega$ with Lipschitz boundary. Since clearly $\sup_{j\in\mathbb{N}}\|F(\nabla u_{j})\|_{\lebe^{1}(\Omega)}<\infty$, this entails \eqref{eq:sindarov}. More precisely, let $\varphi\in\hold_{0}(\Omega)$ and choose $(\varphi_{i})\subset\hold_{c}(\Omega)$ such that $\|\varphi-\varphi_{i}\|_{\lebe^{\infty}(\Omega)}\leq \frac{1}{i}$ for all $i\in\mathbb{N}$. Then 
\begin{align*}
& \left\vert \int_{\Omega}(F(\nabla u_{j})-F(\nabla u))\varphi\dif x \right\vert  \leq  \int_{\Omega}|F(\nabla u_{j})-F(\nabla u)|\,|\varphi-\varphi_{i}|\dif x  \\ & \;\;\;\;\;\;\;\;\;\;\;\;\;\;\;\;\;\;\;\;\;\;\;\;\;\;\;\;\;\;\;\;\;\;\;\;\;\;\;\;\;\;\;\;\;\;\;\;\;\;\;\; + \left\vert \int_{\Omega}(F(\nabla u_{j})-F(\nabla u))\varphi_{i}\dif x \right\vert \\ & \leq (\|F(\nabla u)\|_{\lebe^{1}(\Omega)}+\sup_{j\in\mathbb{N}}\|F(\nabla u_{j})\|_{\lebe^{1}(\Omega)})\|\varphi-\varphi_{i}\|_{\lebe^{\infty}(\Omega)} + \left\vert \int_{\Omega}(F(\nabla u_{j})-F(\nabla u))\varphi_{i}\dif x \right\vert. 
\end{align*}
Since every $\varphi_{i}$ is supported in some $\omega'_{i}\Subset\Omega$ with Lipschitz boundary (in which case $\mu(\partial\omega'_{i})=0$ is trivially fulfilled due to $\mu\mres\Omega\ll\mathscr{L}^{n}\mres\Omega$), we first send $j\to\infty$, leading to the vanishing of the ultimate term, and then $i\to\infty$, leading to the vanishing of the penultimate term. Hence, \eqref{eq:sindarov} is fulfilled. On the other hand, given any subsequence, a further subsequence of the gradients generates a generalized Young measure, and Theorem \ref{thm:energy}\ref{item:sindarov3} yields $\nabla u_{j}\to\nabla u$ strongly in $\lebe_{\locc}^{1}(\Omega;\R^{N\times n})$ along this subsequence. Since the limit $\nabla u$ does not depend on the specific subsequence, we obtain $\nabla u_{j}\to\nabla u$ strongly in $\lebe_{\locc}^{1}(\Omega;\R^{N\times n})$ for the entire sequence. This is  \ref{item:lukastrinktkakao2}.

\emph{On \ref{item:lukastrinktkakao2}$\Rightarrow$\ref{item:lukastrinktkakao1}.} The existence of sequences as described in \ref{item:lukastrinktkakao2} is routine, see, e.g., \cite[Lem. B.2]{Bildhauer03}. Since then $\nabla u_{j}\to\nabla u$ in $\lebe_{\locc}^{1}(\Omega;\R^{N\times n})$ implies $u\in\sobo^{1,1}(\Omega;\R^{N})$, the proof is complete. 
\end{proof}
\begin{remark}[Generalized minimizers]\label{rem:bdryvalues}
Even in presence of strict convexity or, even stronger, a $\mu=3$--elliptic integrand $F\in\hold^{2}(\R^{N\times n})$ of linear growth, the conclusion from Corollary \ref{cor:energy}\ref{item:lukastrinktkakao2} cannot be improved to $\nabla u_{j}\to\nabla u$ strongly in $\lebe^{1}(\Omega;\R^{N\times n})$ \emph{even if $u$ is a locally bounded generalized minimizer}. Namely, if this were the case, we would use $u\in\sobo^{1,1}(\Omega;\R^{N})$ as established in \cite{BeckSchmidt13} and obtain $u_{j}\to u$ strongly in $\sobo^{1,1}(\Omega;\R^{N})$. By the continuity of the trace operator $\mathrm{tr}_{\partial\Omega}\colon\sobo^{1,1}(\Omega;\R^{N})\to\lebe^{1}(\partial\Omega;\R^{N})$, it would follow that $\mathrm{tr}_{\partial\Omega}(u)=\mathrm{tr}_{\partial\Omega}(u_{0})$ $\mathscr{H}^{n-1}$--a.e. on $\partial\Omega$. However, even for $\mu=3$--elliptic integrands, it is well known that generalized minimizers need not attain the prescribed Dirichlet data; see, e.g., \cite[\S 3]{BeckSchmidt13} and \cite{Finn65,SANTI72}. 
\end{remark}
We are now ready to summarize the principal findings of \S\ref{sec:slicing_thm} and the present section. Figure \ref{fig:mainfindings}  displays the impact of different assumptions on $F$ on the $\sobo^{1,1}$--regularity and the defect measures introduced in \S\ref{sec:interpreteYoung}. For future reference, we comment on the seemingly strongest hypothesis $(\mathrm{E})_{s}$: 
\begin{remark}
While the hypothesis $(\text{E})_{s}$ (i.e., that of Theorem \ref{thm:energy}) yields the strongest conclusions, we wish to point out that it is assumption \eqref{eq:sindarov} which needs to be justified separately. In \S\ref{sec:proofsmain} below, we shall establish \eqref{eq:sindarov} \emph{as a consequence} of $(\Phi)$ or $(\text{H})$, respectively. This will be precisely the step where Corollary \ref{cor:energy} enters: Indeed, in the proof in \S\ref{sec:unconditional}, we shall firstly verify the hypotheses of Theorem \ref{thm:phi-sclicing} for a suitable almost--recovery sequence by use of the $(3, \log^{2})$--ellipticity. In consequence, the given generalized minimizer satisfies $u\in\sobo^{1,1}(\Omega;\R^{N})$. It is then Corollary \ref{cor:energy} which upgrades this statement to \eqref{eq:sindarov}, from where all of the assertions from Theorem \ref{thm:energy}\ref{item:sindarov2}--\ref{item:sindarov4} follow. Therefore, $(\Phi)$ or $(\mathrm{H})$ can actually be viewed as  \emph{complementary} ingredients in our proof of Theorem \ref{thm:main1} in \S\ref{sec:proofsmain}. 
\end{remark}
\begin{figure}
\centering
 \begin{tabular}{c || c || c | c | c | c | c |c} 
  & \multirow{2}{*}{$\D^{s}u = 0$} & \multirow{2}{*}{$\langle\nu_{x}^{\infty},\mathrm{id}\rangle=0$}& \multirow{2}{*}{$\mu_{\mathrm{od}}=0$}& \multirow{2}{*}{$\mu_{\mathrm{dd}}=0$} & \multirow{2}{*}{$\mu_{\mathrm{cd}}\mres\Omega=0$} & \multicolumn{2}{c}{$\nabla u_{j_{i}}\to\nabla u$} \\ [0.5ex] 
  \cline{7-8}
                   &  &  & &&& \rule{0pt}{2.5ex} $\mathscr{L}^{n}$--a.e. & \rule{0pt}{2.5ex} in $\lebe_{\locc}^{1}$\\
 \hline\hline 
 \rule{0pt}{13pt}
 \!$(\Phi)$ & $\checkmark_{\text{{\tiny Thm. \ref{thm:phi-slicingII}}}}$ & $\checkmark_{\text{{\tiny Thm. \ref{thm:phi-slicingII}}}}$ & $\text{---}_{\;\text{\tiny Ex. \ref{ex:Youngmeas0}}}$ &  $\text{---}_{\;\text{\tiny Ex. \ref{ex:Youngmeas2}}}$ & $\text{---}_{\;\text{\tiny Ex. \ref{ex:Youngmeas1}}}$& $\text{---}_{\;\text{\tiny Ex. \ref{ex:Youngmeas0}}}$ & $\text{---}_{\;\text{\tiny Ex. \ref{ex:Youngmeas0}}}$ \\ [0.5ex] 
$(\mathrm{H})$ & $\checkmark_{\text{{\tiny Thm. \ref{thm:degsecoder}}}}$ & $\checkmark_{\text{{\tiny Thm. \ref{thm:degsecoder}}}}$ & $\checkmark_{\text{{\tiny Thm. \ref{thm:degsecoder}}}}$ & $\text{---}_{\;\text{\tiny Ex. \ref{ex:youngmeas4}}}$ & $\text{---}_{\;\text{\tiny Ex. \ref{ex:youngmeas3}}}$ & $\checkmark_{\text{{\tiny Thm. \ref{thm:degsecoder}}}}$ & $\text{---}_{\;\text{\tiny Ex. \ref{ex:youngmeas3}}}$ \\[0.5ex] 
$\,\,(\mathrm{E})_{s}$ & $\checkmark_{\text{{\tiny Thm. \ref{thm:energy}}}}$ & $\checkmark_{\text{{\tiny Thm. \ref{thm:energy}}}}$ & $\checkmark_{\text{{\tiny Thm. \ref{thm:energy}}}}$ & $\checkmark_{\text{{\tiny Thm. \ref{thm:energy}}}}$ & $\checkmark_{\text{{\tiny Thm. \ref{thm:energy}}}}$ & $\checkmark_{\text{{\tiny Thm. \ref{thm:energy}}}}$ & $\checkmark_{\text{{\tiny Thm. \ref{thm:energy}}}}$
 \end{tabular}
 \caption{Summary of \S \ref{sec:slicing_thm} and \S\ref{sec:degsecorder}. Here, $(\Phi)$ refers to the assumptions of Theorems \ref{thm:phi-sclicing} and \ref{thm:phi-slicingII}, whereas $(\mathrm{H})$ and $(\mathrm{E})_{s}$ refer to those of Theorems \ref{thm:degsecoder} and \ref{thm:energy}, respectively, the subscript $s$ indicating strictly convex integrands. By $\nabla u_{j_{i}}\to\nabla u$, we express that a suitable subsequence has the displayed convergence properties.}\label{fig:mainfindings}
\end{figure}

\section{Ekeland--type vanishing viscosity sequences}\label{sec:Ekeland}
For Theorems \ref{thm:phi-sclicing}, \ref{thm:phi-slicingII}, \ref{thm:degsecoder} and \ref{thm:energy} to be amenable to the general regularity proof, they need to be applied to certain (almost--)recovery sequences. In particular, the latter need to satisfy the underlying assumptions of the aforementioned theorems. In this intermediate section, we thus briefly revisit the strategies developed in \cite{BeckEitlerGmeineder24,BeckSchmidt13,Bildhauer02,Bildhauer03,FussangelPriyasadStephan26,GmeinederKristensen19,Gmeineder20BD,SCHMIDTHabil} and extract the most important features for our purposes  below. To this end, we assume throughout that the Dirichlet datum satisfies $u_{0}\in\sobo^{1,1}(\Omega;\R^{N})$ and that $F\in\hold^{2}(\R^{N\times n})$ is an integrand of linear growth which satisfies 
\begin{align}
\langle \nabla^2 F(z)\xi,\xi\rangle>0\qquad \text{for all}\;z\in\R^{N\times n}\;\text{and all}\;\xi\in\R^{N\times n}\setminus\{0\}.
\end{align}
First, to circumvent manipulations on Euler--Lagrange equations for measures (see, e.g., \cite{Anzellotti1985}), an initial strategy is to consider viscosity stabilizations of the form 
\begin{align}
\mathcal{F}_j[v; \Omega]\coloneqq  \int_\Omega F(\nabla v) + \frac{1}{j^2} \abs{\nabla v}^2 \dif x,\qquad v\in u_{0,j}+\sobo_{0}^{1,2}(\Omega;\R^{N}). 
\end{align}
Here, $u_{0,j}\in\sobo^{1,2}(\Omega;\R^{N})$ are suitable mollifications of the Dirichlet datum $u_{0}$, and the functional $\mathcal{F}_{j}[-;\Omega]$ has a unique minimizer $v_{j}$ for each $j\in\mathbb{N}$. Depending on the degenerate elliptic behaviour of $F$, the sequence $(v_{j})$ is then shown in \cite{Bildhauer02} to satisfy uniform $\sobo_{\locc}^{1,\psi}$--bounds, where $\psi$ is a superlinear Young function. Eventually, these bounds are established to inherit to the weak*-limit of $(v_{j})$ in $\bv(\Omega;\R^{N})$ which, in turn, is a relaxed minimizer of the original functional.

A chief difficulty for linear growth functionals is that, due to the positive $1$-homogeneity of the recession function appearing in \eqref{eq:relaxedfunctional}, $\overline{\mathscr{F}}_{u_{0}}^{*}[-;\Omega]$ is \emph{not strictly convex} and relaxed minimizers need not be unique. The strategy just sketched can therefore only yield regularity for \emph{one} relaxed minimizer. To obtain results for all relaxed minimizers, one instead starts with a given $u \in \mathrm{GM}(F; u_0)$ and constructs a suitable sequence adapted to this relaxed minimizer. This idea goes back to \cite{BeckSchmidt13}, and the following proposition and lemmas collect the most important properties of such sequences.
\begin{proposition}\label{thm:Ekeland_unconstrained}
    Let $u \in \mathrm{GM}(F; u_0)$. There exists a sequence $(u_{0,j})\subset\sobo^{1,2}(\Omega;\R^{N})$ of Dirichlet data and a sequence $(u_j) \subset \sobo^{1,2}(\Omega; \R^N)$ with the following properties: 
    \begin{enumerate}
        \item\label{item:Ekeland1} $u_{j}\stackrel{*}{\rightharpoonup}u$ \emph{weakly* in $\bv(\Omega;\R^{N})$} and so, in particular, $\sup_{j\in\mathbb{N}}\|u_{j}\|_{\sobo^{1,1}(\Omega)}<\infty$. 
        \item\label{item:Ekelandbdry} $u_{j}\in u_{0,j}+\sobo_{0}^{1,2}(\Omega;\R^{N})$ for all $j\in\mathbb{N}$ and $u_{0,j}\to u_{0}$ strongly in $\sobo^{1,1}(\Omega;\R^{N})$. 
        \item\label{item:EkelandRecovery} $\mathscr{F}[u_{j};\Omega]\to \overline{\mathscr{F}}_{u_{0}}^{*}[u;\Omega]$ as $j\to\infty$. 
        \item\label{item:ekeland2A} \emph{Perturbed Euler--Lagrange inequality}: For all $j\in\mathbb{N}$, we have 
        \begin{align}\label{eq:EL_unconstrained}
            \abs{\int_\Omega  \nabla F_j(\nabla u_j) \cdot \nabla \varphi  \dif x} \le \frac{1}{j} \norm{\varphi}_{\sobo^{-1,1}(\Omega; \R^N)} \quad \text{ for all } \varphi \in \sobo^{1,2}_0(\Omega; \R^N),
        \end{align}
        where $
        F_j(z)\coloneqq  F(z) + j^{-2}\delta_{j}(1+\abs{z}^2)$ for $z\in\R^{N\times n}$. Here, in particular,  $(\delta_j) \subset (0,1)$ satisfies $\delta_j \int_\Omega (1+\abs{\nabla u_j}^2) \dif x \le 1$ for all $j\in\mathbb{N}$. 
    \end{enumerate}
\end{proposition}
This result is a straightforward adaptation of  \cite[\S 4.2]{Gmeineder20BD} to the full gradient case or \cite[\S 5.1]{BeckGmeinederSchaeffner25}, see also \cite{FussangelPriyasadStephan26}. For the reader's convenience, we sketch the main ideas of the construction in Proposition \ref{thm:Ekeland_unconstrained}: Given $u_{0}\in\sobo^{1,1}(\Omega;\R^{N})$ and some open and bounded set $\Omega'\subset\R^{n}$ with $\Omega\Subset\Omega'$, the surjectivity of the trace operator $\mathrm{tr}_{\partial\Omega}\colon\sobo^{1,1}(\Omega;\R^{N})\to\lebe^{1}(\partial\Omega;\R^{N})$ implies that it is no loss of generality to assume that $u_{0}\in\sobo^{1,1}(\Omega';\R^{N})$. In what follows, we denote by $\overline{v}$ the extension of a map $v\in\bv(\Omega;\R^{N})$ to $\Omega'$ by $u_{0}$. 

Letting $u \in \mathrm{GM}(F; u_0)$, one firstly constructs a  sequence $(w_j)$ for which $(\overline{w_{j}})\subset u_{0}+\hold_{c}^{\infty}(\Omega;\R^{N})$ converges to $\overline{u}$ in the area--strict sense in $\bv(\Omega';\R^{N})$, see \cite[Appendix B]{Bildhauer03}. Via restriction to $\Omega$, this sequence is minimizing for $\overline{\mathscr{F}}_{u_{0}}^{*}[-; \Omega]$ by the continuity part of Reshetnyak's theorem (see \cite{RESHETNYAK68} and \cite[Thm. 2.4]{BeckSchmidt13}). Regularizing the boundary values and $w_{j}$ yields sequences $(u_{0,j}),(v_{j})\subset\sobo^{1,2}(\Omega;\R^{N})$ such that $u_{0,j}$ is $\sobo^{1,1}$--close to $u_{0}$ and $v_{j}-u_{0,j}\in\sobo_{0}^{1,2}(\Omega;\R^{N})$ is $\sobo^{1,2}$--close to $w_{j}-u_{0}$. Now, one extends the integral functional corresponding to $F_{j}$ by $+\infty$ to $\sobo^{-1,1}(\Omega;\R^{N})\setminus(u_{0,j}+\sobo_{0}^{1,2}(\Omega;\R^{N}))$, giving rise to the functional $G_{j}$ on $\sobo^{-1,1}(\Omega;\R^{N})$, see \S\ref{sec:negsob}. A careful adjusting of the underlying parameters then yields that $v_{j}$ almost realizes the infimum of $G_{j}$. At this stage, Ekeland's variational principle \cite{Ekeland1974} on the complete metric space $\sobo^{-1,1}(\Omega;\R^{N})$ applies. This yields the existence of a sequence $(u_j)$ whose members are $\sobo^{-1,1}$-close to $v_j$ each. More crucially, this comes with a quantitative estimate on how far $u_{j}$ is from minimizing $G_{j}$. It is this estimate that underlies Proposition \ref{thm:Ekeland_unconstrained}\ref{item:ekeland2A}. Moreover, the choice of $\sobo^{-1,1}$ is dictated by the regularity proof. In particular, it allows to test \eqref{eq:EL_unconstrained} with localized second order difference quotients, leading to uniformly controllable quantities in view of Proposition \ref{thm:Ekeland_unconstrained}\ref{item:Ekeland1} and $\eqref{eq:properties_W^{-1,1}_norm}$.

We now record the following  consequence of the construction of the sequences from  Proposition \ref{thm:Ekeland_unconstrained}, the proof of which we omit because it is standard in the literature; see, e.g., \cite[Lem. 5.8]{BeckGmeinederSchaeffner25}.
\begin{lemma}[Non--uniform second order bounds]\label{lem:local_W22} In the situation of Proposition \ref{thm:Ekeland_unconstrained}, suppose moreover that $F \in \hold^2(\R^{N \times n})$ satisfies 
    $$0 \le \langle\nabla^2 F(z)\xi, \xi\rangle \le \Lambda \abs{\xi}^2 \quad \text{ for all } z,\xi \in \R^{N \times n}$$
    for some $\Lambda \in (0, \infty)$. Then the sequence from Proposition \ref{thm:Ekeland_unconstrained} satisfies $(u_j) \subset \sobo^{2,2}_{\locc}(\Omega; \R^N)$.
\end{lemma}

It is important to note that the norms of the second order quantities in the preceding lemma depend on $j$, whereby no (local) uniform boundedness of second derivatives can be asserted. In the next lemma, we will strengthen this to obtain a uniform weighted estimate including the second derivatives of $(u_j)$.
\begin{lemma}\label{lem:weighted_second_order}
    Let $F$ be $(\mu, \log^\alpha)$-elliptic in the sense of Definition \ref{eq:mulogalpha} and of linear growth. For any $\omega \Subset \Omega$, the sequence $(u_j)$ from Proposition \ref{thm:Ekeland_unconstrained} satisfies
    \begin{align}\label{eq:caccioppolissimo}
        \sup_{j \in \N} \int_\omega \frac{\abs{\nabla^2u_{j}}^2}{\langle \nabla u_{j}\rangle^\mu(1+\log(\langle \nabla u_{j}\rangle))^{\alpha}} \dif x < \infty.
    \end{align}
\end{lemma}
These assertions follow from standard methods, using the  differentiated perturbed Euler--Lagrange inequality \eqref{eq:EL_unconstrained} and localized first derivatives of $u_j$ as test functions. We omit the proofs and refer the reader, e.g., to \cite[Lem. 5.2]{BeckSchmidt13} or \cite[Prop. 5.9]{BeckGmeinederSchaeffner25}. Inspired by the approach from \cite[Sec. 5.4]{BeckGmeinederSchaeffner25} of Beck, Sch\"{a}ffner and the second named author, we conclude this section with the following lemma: 
\begin{lemma}\label{lem:SobolevLemma}
Let $1<\mu\leq 3$ and $0\leq \alpha\leq 2$, and let $F\in\hold^{2}(\R^{N\times n})$ be $(\mu,\log^{\alpha})$--elliptic. In the situation of Proposition \ref{thm:Ekeland_unconstrained}, put $p\coloneqq \min\{2,\frac{2}{\mu-1}\}$ and suppose that $g\in\hold^{1}(\R^{N\times n};\R^{k})$ is such that there exists $c>0$ with 
\begin{align}\label{eq:ggrowth}
|\nabla g(z)|\leq \frac{c}{\langle z\rangle (1+\log(\langle z\rangle))^{\frac{\alpha}{2}}}\qquad\text{for all}\;z\in\R^{N\times n}. 
\end{align}
Let $u\in\mathrm{GM}(F;u_{0})$ and suppose that $\nabla u_{j}\to\nabla u$ strongly in $\lebe_{\locc}^{1}(\Omega;\R^{N\times n})$ (whereby, in particular, we assume here that $u\in\sobo^{1,1}(\Omega;\R^{N})$). Then there holds $g(\nabla u)\in\sobo_{\locc}^{1,p}(\Omega;\R^{k})$. Moreover, there exists $h\in\lebe_{\locc}^{1}(\Omega;\R_{\geq 0})$, depending on $u$ and $g$, such that
\begin{align}\label{eq:kinder}
\frac{|\nabla (g(\nabla u))|^{2}}{\langle\nabla u\rangle^{\mu-2}}\leq h\qquad\text{$\mathscr{L}^{n}$--a.e. in $\Omega$}. 
\end{align}
\end{lemma}
\begin{proof}
It is no loss of generality to assume that $g(0)=0$. Firstly, \eqref{eq:ggrowth} implies for all $z\in\R^{N\times n}$ that
\begin{align*}
|g(z)|& = \left\vert\int_{0}^{1}(\nabla g)(tz)\cdot z\dif t \right\vert \stackrel{\eqref{eq:ggrowth}}{\leq} c\int_{0}^{1}\frac{|z|}{\sqrt{1+t^{2}|z|^{2}}}\dif t \\&\!\!\!\!\stackrel{s=t|z|}{=} c \int_{0}^{|z|}\frac{\dif s}{\sqrt{1+s^{2}}} = c\,\mathrm{arsinh}(|z|) = c\log(|z|+\langle z\rangle)\leq c\log(2)+c\log(\langle z\rangle). 
\end{align*}
Therefore, $u\in\sobo_{\locc}^{1,1}(\Omega;\R^{N})$ implies that $g(\nabla u)\in\lebe_{\locc}^{p}(\Omega;\R^{k})$. Based on $(\mu,\log^{\alpha})$--ellipticity, $\mu\leq 3$ and $0\leq \alpha\leq 2$, and due to $u_{j}\in\sobo_{\locc}^{2,2}(\Omega;\R^{N})$ (see Lemma \ref{lem:local_W22}), the Sobolev chain rule and H\"{o}lder's inequality with exponents $\frac{2}{p}$ and $\frac{2}{2-p}$ give us for all admissible boxes $Q\Subset\Omega$
\begin{align}\label{eq:CJ}
\begin{split}
\sup_{j\in\mathbb{N}}\int_{Q}|\nabla (g(\nabla u_{j}))|^{p}\dif x & \stackrel{\eqref{eq:ggrowth}}{\leq}  c\,\sup_{j\in\mathbb{N}}\int_{Q}\left\vert\frac{\nabla^{2}u_{j}}{\langle\nabla u_{j}\rangle(1+\log(\langle\nabla u_{j}\rangle))^{\frac{\alpha}{2}}} \right\vert^{p}\dif x \\ 
& \!\!\!\!\!\!\!\!\!\!\!\!\!\!\!\!\!\!\!\!\!\!\!\! = c \sup_{j\in\mathbb{N}}\int_{Q}\frac{|\nabla^{2}u_{j}|^{p}}{\langle\nabla u_{j}\rangle^{\mu\frac{p}{2}}(1+\log(\langle\nabla u_{j}\rangle))^{\alpha\frac{p}{2}}}\cdot \langle\nabla u_{j}\rangle^{p(\frac{\mu}{2}-1)}\dif x \\ 
& \!\!\!\!\!\!\!\!\!\!\!\!\!\!\!\!\!\!\!\!\!\!\!\!\leq c \sup_{j\in\mathbb{N}}\Big(\int_{Q}\frac{|\nabla^{2}u_{j}|^{2}}{\langle\nabla u_{j}\rangle^{\mu}(1+\log(\langle\nabla u_{j}\rangle))^{\alpha}}\dif x \Big)^{\frac{p}{2}}\sup_{j\in\mathbb{N}}\Big(\int_{Q}\langle\nabla u_{j}\rangle\dif x \Big)^{\frac{2-p}{2}} <\infty.
\end{split}
\end{align}
Here, the ultimate inequality follows from Proposition \ref{thm:Ekeland_unconstrained}\ref{item:Ekeland1} and Lemma \ref{lem:weighted_second_order}, and we note that $p(\frac{\mu}{2}-1)\frac{2}{2-p}=1$ if $2<\mu\leq 3$ while $p=2$ otherwise, in which case we use $\langle\nabla u_{j}\rangle^{\mu-2}\leq 1$. For the following, we fix such an admissible box $Q$. We put 
\begin{align}\label{eq:lena}
H_{j}\coloneqq \frac{\nabla^{2}u_{j}}{\langle\nabla u_{j}\rangle^{\frac{\mu}{2}}(1+\log(\langle\nabla u_{j}\rangle))^{\frac{\alpha}{2}}},\qquad\text{whereby}\;\; \sup_{j\in\mathbb{N}}\|H_{j}\|_{\lebe^{2}(Q)}<\infty, 
\end{align}
see Lemma \ref{lem:weighted_second_order}. 
Therefore, by the Banach--Alaoglu--Bourbaki theorem, there exists a map $H\in \mathbb{H}\coloneqq \lebe^{2}(Q;\mathrm{SLin}_{2}(\R^{n};\R^{N}))$ and a non--relabelled subsequence such that $H_{j}\rightharpoonup H$ weakly in $\mathbb{H}$. Next, put 
\begin{align}\label{eq:lynette1}
G(z)\coloneqq \langle z\rangle^{\frac{\mu}{2}}(1+\log(\langle z\rangle))^{\frac{\alpha}{2}}\nabla g(z),\qquad z\in\R^{N\times n}. 
\end{align}
Then \eqref{eq:ggrowth} yields $|G(z)|^{2}\leq c\langle z\rangle^{\mu-2}\leq c\langle z\rangle$. At this stage, we use that $\nabla u_{j}\to\nabla u$ strongly in $\lebe_{\locc}^{1}(\Omega;\R^{N\times n})$ by our assumptions. Since $\langle\cdot\rangle$ is $1$--Lipschitz, we thus obtain $\langle\nabla u_{j}\rangle \to\langle\nabla u\rangle$ strongly in $\lebe^{1}(Q)$. By the bound on $|G(z)|^{2}$ and the equiintegrability of $\nabla u_{j}$, $(|G(\nabla u_{j})|^{2})$ is equiintegrable as well. Due to the continuity of $G$, the Vitali convergence theorem yields that $\|G(\nabla u_{j})- G(\nabla u)\|_{\lebe^{2}(Q)}\to 0$. In conjunction with $H_{j}\rightharpoonup H$ weakly in $\mathbb{H}$, it follows for any $i\in\{1,...,n\}$ that 
\begin{align}\label{eq:gabysolis}
\partial_{i}(g(\nabla u_{j}))= G(\nabla u_{j})H_{j}(e_{i},\cdot)\rightharpoonup G(\nabla u)H(e_{i},\cdot)\qquad\text{weakly in $\lebe^{1}(Q;\R^{k})$}.
\end{align}
On the other hand, $g$ is Lipschitz by \eqref{eq:ggrowth} and thus $g(\nabla u_{j})\to g(\nabla u)$ strongly in $\lebe^{1}(Q;\R^{k})$. In consequence, computing in $\mathscr{D}'(Q;\R^{k})$, we have for $\varphi\in\hold_{c}^{\infty}(Q;\R^{k})$  \begin{align*}
\langle\partial_{i}(g(\nabla u)),\varphi\rangle_{\mathscr{D}'(Q)\times\mathscr{D}(Q)} &= - \int_{Q}g(\nabla u)\cdot\partial_{i}\varphi\dif x  = - \lim_{j\to\infty}\int_{Q}g(\nabla u_{j})\cdot\partial_{i}\varphi\dif x  \\ & = \lim_{j\to\infty}\int_{Q}\partial_{i}(g(\nabla u_{j}))\cdot\varphi\dif x \stackrel{\eqref{eq:gabysolis}}{=}  \int_{Q}G(\nabla u)H(e_{i},\cdot)\cdot\varphi\dif x.  
\end{align*}
Hence, $g(\nabla u)$ is weakly differentiable with $\partial_{i}(g(\nabla u))=G(\nabla u) H(e_{i},\cdot)$. Thus, using that the $\lebe^{p}$--norms are lower semicontinuous with respect to weak convergence in $\lebe^{1}$, we find 
\begin{align*}
\int_{Q}|\partial_{i}(g(\nabla u))|^{p}\dif x \stackrel{\eqref{eq:gabysolis}}{\leq} \liminf_{j\to\infty} \int_{Q}|\partial_{i}(g(\nabla u_{j}))|^{p}\dif x \stackrel{\eqref{eq:CJ}}{<}\infty.
\end{align*}
Summarizing, we have $g(\nabla u)\in\sobo_{\locc}^{1,p}(\Omega;\R^{k})$, which establishes the first part of the lemma. For its final part,  we employ $\partial_{i}(g(\nabla u))=G(\nabla u)H(e_{i},\cdot)$ $\mathscr{L}^{n}$--a.e. in $Q$ to find by \eqref{eq:ggrowth} and \eqref{eq:lynette1} that 
\begin{align*}
\frac{|\nabla(g(\nabla u))|^{2}}{\langle \nabla u\rangle^{\mu-2}} \leq \frac{|G(\nabla u)|^{2}|H|^{2}}{\langle\nabla u\rangle^{\mu-2}} \leq c|H|^{2} \eqqcolon h\in\lebe^{1}(Q). 
\end{align*}
Covering $\Omega$ by countably many almost disjoint boxes and defining $h$ separately for each admissible box yields \eqref{eq:kinder}. The proof is complete. 
\end{proof}
\begin{remark}[On the proof of Lemma  \ref{lem:SobolevLemma}]\label{rem:ontheproof1}
If $1<\mu<3$ and so $p>1$, the proof of the first assertion can be abbreviated. Namely, as above, $(g(\nabla u_{j}))$ is bounded in $\sobo^{1,p}(Q)$, and so there exists a function $w\in\sobo^{1,p}(Q;\R^{k})$ and a non-relabelled subsequence such that $g(\nabla u_{j})\to w$ strongly in $\lebe^{p}(Q;\R^{k})$ and $\mathscr{L}^{n}$--a.e. in $Q$, and $\nabla (g(\nabla u_{j}))\rightharpoonup \nabla w$ weakly in $\lebe^{p}(Q;\R^{k\times n})$. On the other hand, we have  $g(\nabla u_{j})\to g(\nabla u)$ $\mathscr{L}^{n}$--a.e. in $Q$. Hence, $w=g(\nabla u)$, and the claim follows in this case. If $\mu=3$, in turn corresponding to $p=1$, we only get the conclusion that $g(\nabla u)\in\bv(Q;\R^{k})$. For our future applications, this in itself is insufficient; see also Remark \ref{rem:notenough}. 
\end{remark}

\section{Proof of the main results}\label{sec:proofsmain}
Based on the previous section, we are now ready to give the proofs of Theorems \ref{thm:main1}--\ref{thm:main3}. 
\subsection{Proof of Theorem \ref{thm:main1}: Unconditional $\sobo^{1,1}$--regularity} \label{sec:unconditional}
    Let $u \in \mathrm{GM}(F; u_0)$. Write $(u_{j})$ for the sequence from Proposition \ref{thm:Ekeland_unconstrained}. By Lemma \ref{lem:weighted_second_order}, we have for any admissible box $Q\Subset\Omega$ that
    \begin{align}\label{eq:uniformissimo}
    \sup_{j \in \N} \int_Q\frac{\abs{\nabla^2u_{j}}^2}{\langle \nabla u_{j} \rangle^\mu(1+\log(\langle \nabla u_{j}\rangle))^{\alpha}}\dif x < + \infty.
    \end{align}
    Let $\Phi: [1, \infty) \to [0, \infty)$ be defined by $\Phi(t)\coloneqq \log(1+\log(t))$, so that $\Phi$ is $\hold^{1}$ and strictly monotonously increasing. By Proposition \ref{thm:Ekeland_unconstrained}\ref{item:Ekeland1} and the elementary estimate $0 \le \log(1+\log(t)) \le 1+ \log(t) \le t$ for $t\geq 1$, it follows that $\sup_{j\in\mathbb{N}}\|\Phi(\langle\nabla u_{j}\rangle)\|_{\lebe^{1}(Q)}<\infty$. 
    Next, since $(u_{j})\subset\sobo_{\locc}^{2,2}(\Omega;\R^{N})$ by Lemma \ref{lem:local_W22}, we may estimate
    \begin{align}\label{eq:chetbaker}
    \begin{split}
        \int_Q \abs{\nabla(\Phi(\langle \nabla u_{j}\rangle))} \dif x &\le \int_Q \Phi'(\langle \nabla u_{j}\rangle) \frac{\abs{\nabla u_{j}} \abs{\nabla^2 u_{j}}}{\langle \nabla u_{j} \rangle} \dif x \leq\int_Q \Phi'(\langle \nabla u_{j}\rangle) \abs{\nabla^2 u_{j}} \dif x\\
        &\leq\left(\int_Q\frac{\abs{\nabla^2u_{j}}^2}{\langle \nabla u_{j} \rangle^\mu(1+ \log(\langle \nabla u_{j}\rangle))^{\alpha}} \dif x\right)^{\frac 12} \\ & \times\left(\int_Q \left(\Phi'(\langle \nabla u_{j}\rangle)\right)^2 \langle \nabla u_{j} \rangle^\mu (1+\log(\langle \nabla u_{j}\rangle))^{\alpha} \dif x \right)^{\frac 12}
        \end{split}
    \end{align}
by H\"{o}lder's inequality. Since we have $\Phi'(t) = \frac{1}{1+ \log(t)} \frac{1}{t}>0$ for all $t \ge 1$, it follows that
\begin{align}\label{eq:final_estimate_W11}
\begin{split}
    \int_Q \abs{\nabla(\Phi(\langle \nabla u_{j}\rangle))} \dif x & \le \left(\int_Q\frac{\abs{\nabla^2u_{j}}^2}{\langle \nabla u_{j} \rangle^\mu (1+\log(\langle \nabla u_{j}\rangle))^{\alpha}} \dif x\right)^{\frac 12} \\ & \;\;\;\;\;\;\;\;\;\;\;\;\;\;\;\;\times \left( \int_Q \langle \nabla u_{j} \rangle^{\mu -2} \frac{(1+\log(\langle \nabla u_{j} \rangle))^{\alpha}}{\left(1+ \log(\langle \nabla u_{j} \rangle)\right)^2}\dif x\right)^{\frac 12}.
    \end{split}
\end{align}
By \eqref{eq:uniformissimo}, the right-hand side is bounded uniformly in $j\in\mathbb{N}$ if
$1<\mu \le 3$ and $0 \leq \alpha \le 2$, which is precisely the range displayed in Theorem \ref{thm:main1}. Thus, for this range of $\mu$ and $\alpha$, we deduce that 
\begin{align*}
\sup_{j\in\mathbb{N}}\|\Phi(\langle\nabla u_{j}\rangle)\|_{\sobo^{1,1}(Q)}<\infty. 
\end{align*}
Since $u_{j}\stackrel{*}{\rightharpoonup}u$ in $\bv(\Omega;\R^{N})$ by Proposition \ref{thm:Ekeland_unconstrained}\ref{item:Ekeland1}, all assumptions of Theorem \ref{thm:phi-sclicing} are fulfilled. Therefore, we have $u\in \sobo^{1,1}(\Omega;\R^{N})$. 

For the second part of the theorem, let $(u_{j})\subset\sobo_{u_{0}}^{1,1}(\Omega;\R^{N})$ be such that $u_{j}\stackrel{*}{\rightharpoonup}u$ weakly* in $\bv(\Omega;\R^{N})$ and $\mathscr{F}[u_{j};\Omega]\to\overline{\mathscr{F}}_{u_{0}}^{*}[u;\Omega]$. Now, because of $(\mu,\log^{\alpha})$--ellipticity, $F$ is strictly convex. Since $u\in\sobo^{1,1}(\Omega;\R^{N})$ as established above, we deduce by Corollary \ref{cor:energy} with $u_{0,j}\equiv u_{0}$ that $\nabla u_{j}\to\nabla u$ strongly in $\lebe_{\locc}^{1}(\Omega;\R^{N\times n})$. As $u_{j}\to u$ strongly in $\lebe^{1}(\Omega;\R^{N})$ by the very definition of weak*--convergence on $\bv$, this completes the proof. \hfill $\square$

\begin{remark}\label{rem:Ekelandfull}
In the situation of Theorem \ref{thm:main1}, 
 Corollary \ref{cor:energy} establishes that the Ekeland--type vanishing viscosity sequence $(u_{j})$ from Proposition \ref{thm:Ekeland_unconstrained} satisfies $u_{j}\to u$ strongly in $\sobo_{\locc}^{1,1}(\Omega;\R^{N})$. Indeed, although $(u_{j})\not\subset\sobo_{u_{0}}^{1,1}(\Omega;\R^{N})$, we have $u_{j}\in u_{0,j}+\sobo_{0}^{1,1}(\Omega;\R^{N})$, $u_{j}\stackrel{*}{\rightharpoonup}u$ in $\bv(\Omega;\R^{N})$ and $\mathscr{F}[u_{j};\Omega]\to\overline{\mathscr{F}}_{u_{0}}^{*}[u;\Omega]$ by Proposition \ref{thm:Ekeland_unconstrained}\ref{item:Ekeland1} and \ref{item:EkelandRecovery}, and $u_{0,j}\to u_{0}$ strongly in $\sobo^{1,1}(\Omega;\R^{N})$ as asserted in Proposition \ref{thm:Ekeland_unconstrained}\ref{item:Ekelandbdry}. This allows  us to employ the full version of Corollary \ref{cor:energy}. Hence, $u\in\sobo^{1,1}(\Omega;\R^{N})$ gives the requisite strong convergence of $(u_{j})$ to $u$ in $\sobo_{\locc}^{1,1}(\Omega;\R^{N})$.
\end{remark}

Due to \cite{Gmeineder2026}, the preceding proof cannot be extended to $\mu>3$. Moreover, if $\mu=3$, the range of $\alpha$ cannot be extended beyond $\alpha=2$ by our methods. More precisely, since we may choose the function $\Phi$ to be of class $\hold^{1}$ provided existent, it would be necessary in this range to construct a monotone $\hold^{1}$--function $\Phi\colon[1,\infty)\to\R_{\geq 0}$ satisfying the conditions from Theorem \ref{thm:phi-sclicing} together with 
\begin{align*}
    \sup_{j\in\mathbb{N}}\int_Q \left(\Phi'(\langle \nabla u_{j}\rangle)\right)^2 \langle \nabla u_{j} \rangle^\mu (1+\log(\langle \nabla u_{j}\rangle))^{\alpha} \dif x <\infty
\end{align*}
for all admissible boxes $Q\Subset\Omega$. Since, at this stage of the proof, we only have the uniform boundedness of $(u_{j})$ in $\sobo^{1,1}(\Omega;\R^{N})$ at our disposal, this amounts to the existence of $c>0$ with 
\begin{align}\label{eq:longoria}
\Phi'(t) \leq \frac{c}{t (1+ \log(t))^{\alpha/2}}\qquad\text{for all}\;t\geq 1.
\end{align}
The following lemma shows that such functions $\Phi$ do not exist, thereby establishing the optimality of our method of proof for the range $\alpha \le 2$ in the scale of $(\mu, \log^\alpha)$-elliptic integrands.
\begin{lemma}\label{lem:optimality}
    Let $\alpha >2$. There exists no strictly increasing, continuously differentiable function $\Phi: [1, \infty) \to [0, \infty)$ with $\Phi(t) \to \infty$ for $t \to \infty$, for which there exists a constant $c=c(\alpha)>0$ such that \eqref{eq:longoria} holds.
\end{lemma}
\begin{proof}
    Assuming that such a $\Phi$ and a corresponding constant $c>0$ exist, we calculate by the fundamental theorem of calculus for $t \ge 2$, using $\frac{\alpha}{2} >1$:
    \begin{align*}
       \Phi(t) - \Phi(2) & = \int_2^t \Phi'(x) \dif x \le c\int_2^t \frac{1}{x (1+\log(x))^{\alpha/2}} \dif x\\
       & = c \int_{\log(2)}^{\log(t)} \frac{1}{(1+y)^{\alpha/2}} \dif y \le c\int_{\log(2)}^{\log(t)}y^{-\alpha/2} \dif y = {c}\,(\log(2)^{1-\frac{\alpha}{2}} -\log(t)^{1- \frac{\alpha}{2}}),
    \end{align*}
    where $c>0$ still only depends on $\alpha$. 
    This yields $\Phi(t) \not \to \infty$ as $t \to  \infty$, and the proof is complete.
\end{proof}

\subsection{Proof of Theorem \ref{thm:main2_logarithmic_gain}: Logarithmic integrability gain}\label{sec:integrability_gain} 
Our argument is an adaptation of previous arguments \cite{BeckSchmidt13,Bildhauer03} to our situation. Now, however, the proof becomes less technical since $u\in\sobo^{1,1}(\Omega;\R^{N})$ is already at our disposal by Theorem \ref{thm:main1}. By convexity and linear growth (that is,  \eqref{eq:growth} with $p=1$) of $F$, we have
	\begin{align*}
		c_3 \ge F(0) \ge F(z) - \nabla F(z) \cdot z \ge c_1\abs{z} - c_2 - \nabla F(z) \cdot z\qquad\text{for all}\;z\in\R^{N\times n},
	\end{align*}
	so that, with $\widetilde c = c_2+c_3>0$ and $c_1>0$, 
	\begin{align}\label{eq:lower_bound-gradient}
		 \nabla F(z)\cdot z \ge c_1 \abs{z} - \widetilde{c}, \quad \text{ for all } z \in \R^{N \times n}.
	\end{align}
    Letting $u\in\mathrm{GM}(F;u_{0})\cap\lebe_{\locc}^{\infty}(\Omega;\R^{N})$, where $F\in\hold^{2}(\R^{N\times n})$ is $(3,\log^{\alpha})$--elliptic with $0\leq \alpha\leq 2$, Theorem \ref{thm:main1} gives us $u\in\sobo^{1,1}(\Omega;\R^{N})\cap\lebe_{\locc}^{\infty}(\Omega;\R^{N})$. We may even assume that $0\leq \alpha<2$, as otherwise the result is nothing but Theorem \ref{thm:main1}. In particular, the minimality of $u$ for $\overline{\mathscr{F}}_{u_{0}}^{*}[-;\Omega]$ yields the Euler--Lagrange equation 
    \begin{align}\label{eq:EL1}
    \int_{\Omega}\nabla F(\nabla u)\cdot\nabla\varphi\dif x = 0\qquad\text{for all}\;\varphi\in\sobo_{0}^{1,1}(\Omega;\R^{N}). 
    \end{align}
    Let $x_{0}\in\Omega$ and $R>0$ be such that $\ball_{R}(x_{0})\Subset\Omega$, and choose $\eta\in\hold_{c}^{\infty}(\ball_{R}(x_{0});[0,1])$ with $\mathbbm{1}_{\ball_{R/2}(x_{0})}\leq\eta\leq\mathbbm{1}_{\ball_{R}(x_{0})}$ and $|\nabla\eta|\leq\frac{4}{R}$. In essence, we intend to test \eqref{eq:EL1} with $\varphi=\eta^{2}(1+\log(\langle\nabla u\rangle))^{2-\alpha}u$ which, however, cannot be asserted to belong to $\sobo_{0}^{1,1}(\Omega;\R^{N})$ at this stage. For $k\in\mathbb{N}$, we thus put 
    \begin{align*}
    \varphi_{k}\coloneqq \eta^{2}\min\{(1+\log(\langle\nabla u\rangle))^{2-\alpha},k\}u \eqqcolon \eta^{2}\mathfrak{m}_{k}(\nabla u)u \eqqcolon \eta^{2}\min\{\mathfrak{g}^{2}(\nabla u),k\}u, 
    \end{align*}
    where the function $\mathfrak{g}(z)\coloneqq (1+\log(\langle z\rangle))^{1-\alpha/2}$ belongs to $\hold^{1}(\R^{N\times n})$ and satisfies the bound \eqref{eq:ggrowth}. By Theorem \ref{thm:main1} and Remark \ref{rem:Ekelandfull}, we have $u_{j}\to u$ in $\sobo_{\locc}^{1,1}(\Omega;\R^{N})$ and therefore $\mathfrak{g}(\nabla u)\in\sobo_{\locc}^{1,1}(\Omega)$ by Lemma \ref{lem:SobolevLemma}. Since $t\mapsto \min\{t^{2},k\}$ is Lipschitz, it follows that $\mathfrak{m}_{k}(\nabla u)\in\sobo_{\locc}^{1,1}(\Omega)$. In conclusion, 
    \begin{align*}
    \nabla\varphi_{k} &= \mathfrak{m}_{k}(\nabla u)u\otimes\nabla\eta^{2} + 2\eta^{2}\mathbbm{1}_{\{\mathfrak{g}(\nabla u)\leq \sqrt{k}\}} u\otimes(\mathfrak{g}(\nabla u)\nabla(\mathfrak{g}(\nabla u))) + \eta^{2}\mathfrak{m}_{k}(\nabla u)\nabla u
    \end{align*}
    and $\varphi_{k}\in\sobo_{c}^{1,1}(\Omega;\R^{N})$. We insert $\varphi_{k}$ into \eqref{eq:EL1} and recall from Lemma \ref{lem:SobolevLemma} with $\mu=3$ that 
    \begin{align*}
    \mathfrak{g}(\nabla u)\in\sobo_{\locc}^{1,1}(\Omega)\;\;\;\text{and}\;\;\;\mathfrak{h}=\mathfrak{h}_{\alpha,u}\coloneqq \frac{|\nabla (\mathfrak{g}(\nabla u))|^{2}}{\langle\nabla u\rangle} \in\lebe_{\locc}^{1}(\Omega), 
    \end{align*}
    which is \eqref{eq:cremefraiche}. Reorganizing the resulting inequality yields with $L\coloneqq \mathrm{Lip}(F)$ that 
    \begin{align*}
    \mathrm{I}_{k} - \mathrm{II}_{k} &\coloneqq c_{1}\int_{\Omega}\eta^{2}\mathfrak{m}_{k}(\nabla u)|\nabla u|\dif x  - \widetilde{c}\int_{\Omega}\eta^{2}\mathfrak{m}_{k}(\nabla u)\dif x \\ & \;\stackrel{\eqref{eq:lower_bound-gradient},\,\eqref{eq:EL1}}{\leq}  L\|u\|_{\lebe^{\infty}(\ball_{R}(x_{0}))}\int_{\Omega}\mathfrak{m}_{k}(\nabla u)|\nabla\eta^{2}|\dif x \\ 
    & \;\;\;\;\;+ 2L\|u\|_{\lebe^{\infty}(\ball_{R}(x_{0}))}\int_{\Omega}\eta^{2}|\mathfrak{g}(\nabla u)\nabla(\mathfrak{g}(\nabla u))|\mathbbm{1}_{\{\mathfrak{g}(\nabla u)\leq \sqrt{k}\}}\dif x \\ 
    & \;\;\;\;\; \leq L\|u\|_{\lebe^{\infty}(\ball_{R}(x_{0}))}\int_{\Omega}\mathfrak{m}_{k}(\nabla u)|\nabla\eta^{2}|\dif x \\ & \;\;\;\;\;+ 2L\|u\|_{\lebe^{\infty}(\ball_{R}(x_{0}))}\int_{\Omega}\eta^{2}\langle\nabla u \rangle^{\frac{1}{2}}|\mathfrak{g}(\nabla u)|\frac{|\nabla(\mathfrak{g}(\nabla u))|}{\langle\nabla u\rangle^{\frac{1}{2}}}\mathbbm{1}_{\{\mathfrak{g}(\nabla u)\leq \sqrt{k}\}}\dif x \\
    & \;\;\;\;\stackrel{\eqref{eq:kinder}}{\leq} L\|u\|_{\lebe^{\infty}(\ball_{R}(x_{0}))}\int_{\Omega}\mathfrak{m}_{k}(\nabla u)|\nabla\eta^{2}|\dif x \\ & \;\;\;\;\;+ 2L\|u\|_{\lebe^{\infty}(\ball_{R}(x_{0}))}\int_{\Omega}\eta^{2}\langle\nabla u \rangle^{\frac{1}{2}}|\mathfrak{g}(\nabla u)|\sqrt{\mathfrak{h}}\mathbbm{1}_{\{\mathfrak{g}(\nabla u)\leq \sqrt{k}\}}\dif x \eqqcolon \mathrm{III}_{k} + \theta\mathrm{IV}_{k}, 
    \end{align*}
where $\theta\coloneqq 2L\|u\|_{\lebe^{\infty}(\ball_{R}(x_{0}))}$. 
Then we obtain by the elementary estimate $\sqrt{\langle \cdot\rangle}\leq \sqrt{|\cdot|+1}\leq \sqrt{|\cdot|} +1$ and Young's inequality for $\varepsilon>0$ to be chosen later that 
\begin{align*}
\theta\mathrm{IV}_{k} & = \theta\int_{\Omega}\eta^{2}\langle\nabla u \rangle^{\frac{1}{2}}|\mathfrak{g}(\nabla u)|\sqrt{\mathfrak{h}}\mathbbm{1}_{\{\mathfrak{g}(\nabla u)\leq \sqrt{k}\}}\dif x \\ & \leq \theta\int_{\Omega}\eta^{2}|\mathfrak{g}(\nabla u)||\nabla u|^{\frac{1}{2}}\sqrt{\mathfrak{h}}\mathbbm{1}_{\{\mathfrak{g}(\nabla u)\leq \sqrt{k}\}}\dif x  + \theta\int_{\Omega}\eta^{2}|\mathfrak{g}(\nabla u)|\sqrt{\mathfrak{h}}\mathbbm{1}_{\{\mathfrak{g}(\nabla u)\leq \sqrt{k}\}}\dif x \\ 
& \leq \varepsilon \int_{\Omega}\eta^{2}\mathfrak{m}_{k}(\nabla u)|\nabla u|\dif x + c(\varepsilon)\theta^{2}\int_{\Omega}\eta^{2}\mathfrak{h}\dif x + \int_{\Omega}\eta^{2}\mathfrak{g}^{2}(\nabla u)\dif x + \theta^{2}\int_{\Omega}\eta^{2}\mathfrak{h}\dif x \\ & \eqqcolon \mathrm{IV}_{k,1}+...+\mathrm{IV}_{k,4}. 
\end{align*}
Choosing $\varepsilon=\frac{1}{2}c_{1}$, we may absorb $\mathrm{IV}_{k,1}$ into $\mathrm{I}_{k}$. At this stage, we record that there exists $c=c(\alpha)>0$ such that $\mathfrak{g}^{2}(z)\leq c(1+|z|)$ for all $z\in\R^{N\times n}$. Since $u\in\sobo^{1,1}(\Omega;\R^{N})$, we may use that $\mathfrak{g}^{2}(\nabla u)\in\lebe^{1}(\Omega)$ and $\mathfrak{h}\in\lebe_{\locc}^{1}(\Omega;\R_{\geq 0})$. Thus, employing monotone convergence and sending $k\to\infty$, we obtain 
\begin{align*}
\frac{1}{2}\mathrm{I} \leq \mathrm{II} + \mathrm{III} + \mathrm{IV}_{2}+\mathrm{IV}_{3}+\mathrm{IV}_{4},
\end{align*}
where the single terms are defined in the obvious way. By the properties of $\eta$, it follows that 
\begin{align*}
\int_{\ball_{R/2}(x_{0})}&(1+\log(\langle\nabla u\rangle))^{2-\alpha}|\nabla u|\dif x  \leq c\int_{\ball_{R}(x_{0})}(1+|\nabla u|)\dif x \\ & + c\,\frac{\|u\|_{\lebe^{\infty}(\ball_{R}(x_{0}))}}{R}\int_{\ball_{R}(x_{0})}(1+|\nabla u|)\dif x + c \|u\|_{\lebe^{\infty}(\ball_{R}(x_{0}))}^{2}\int_{\ball_{R}(x_{0})}\mathfrak{h}\dif x.
\end{align*}
This is \eqref{eq:haveto}, and the proof is complete. 
\hfill $\square$

\subsection{Proof of Theorem \ref{thm:main3}: Dimension reduction for $\Sigma_{u}$}\label{sec:dimred}
Let $1<\mu\leq 3$, and let $F\in\hold^{2}(\R^{N\times n})$ be a $\mu$--elliptic integrand of linear growth. For the following, it is convenient to put 
\begin{align}\label{eq:pdef}
p\coloneqq \min\Big\{2,\frac{2}{\mu-1}\Big\}.
\end{align}
Throughout, we fix $u\in\mathrm{GM}(F;u_{0})$ and choose an Ekeland--type vanishing viscosity sequence $(u_{j})$ with the properties displayed in \S\ref{sec:Ekeland}. We then recall the function $\Psi(z)=z/{\langle z\rangle}$ from \eqref{eq:PhiMap}. Then both $\log(\langle\cdot\rangle)$ and $\Psi$ are of class $\hold^{1}$ and satisfy the derivative bounds from \eqref{eq:ggrowth} with $\alpha=0$. Now let $Q\Subset\Omega$ be an admissible box. For future reference, we note that Remark \ref{rem:Ekelandfull} and Lemma \ref{lem:SobolevLemma} imply that 
\begin{align}\label{eq:wassereis}
\log(\langle\nabla u\rangle)\in\sobo^{1,p}(Q)\;\;\;\text{and}\;\;\;\Psi(\nabla u)\in\sobo^{1,p}(Q;\R^{N\times n}). 
\end{align}
For the sequel, it is convenient to introduce sets as follows: 
\begin{align}\label{eq:singsets}
\begin{split}
\Sigma_{u}^{1}&\coloneqq\Big\{x_{0}\in\Omega\colon\;\text{there is no $\ell_{0}\in\R_{\geq 0}$ with}\;\lim_{r\searrow 0}\dashint_{\ball_{r}(x_{0})}|\log(\langle\nabla u\rangle)-\ell_{0}|\dif x =0\Big\}, \\ 
\Sigma_{u}^{2} & \coloneqq \Big\{x_{0}\in\Omega\colon\;\text{there is no $\xi_{0}\in\R^{N\times n}$ with}\;\lim_{r\searrow 0}\dashint_{\ball_{r}(x_{0})}|\Psi(\nabla u)-\xi_{0}|\dif x =0\Big\},\\ 
\Sigma_{u}^{3}& \coloneqq \Big\{x_{0}\in\Omega\colon\;\limsup_{r\searrow 0}r^{p}\dashint_{\ball_{r}(x_{0})}|\nabla\log(\langle\nabla u\rangle)|^{p}\dif x >0 \Big\}. 
\end{split}
\end{align}
Our overall plan is to establish that the singular set satisfies $\Sigma_{u}\subset\Sigma_{u}^{1}\cup\Sigma_{u}^{2}\cup\Sigma_{u}^{3}$, and shall rely on a series of auxiliary Lemmas \ref{lem:CaccII}, \ref{lem:GTAmeasure}, \ref{lem:secondo}  and Proposition \ref{prop:excesspoints}. We begin by recording a particular form of the Caccioppoli inequality of the second kind, originally established in the strongly quasiconvex linear growth context in \cite{GmeinederKristensen19}. In the present context, meaning that $\D^{s}u=0$ for our relaxed minimizer and with Lemma \ref{lem:_strong_qc} being the requisite estimate replacing the strong quasiconvexity assumption, it takes the following easier form: 
 \begin{lemma}[Caccioppoli inequality, {\cite[Prop. 4.3]{GmeinederKristensen19}}]\label{lem:CaccII}
 For each $m>0$, there exists a constant $c>0$, depending on $\mu$, $m$, $N, n$ and the constants $c_{1},c_{2},\lambda,\Lambda$ from \eqref{eq:growth} and \eqref{eq:muelliptic}, such that the following holds: For any affine map $a: \R^n \to \R^{N}$ with $\abs{\nabla a}\le m$ and any ball $\ball_r(x_0) \subset \Omega$, we have
 \begin{align}\label{eq:CaccII}
     \dashint_{\ball_{\frac{r}{2}}(x_0)} V(\nabla(u-a))\dif x \leq c \dashint_{\ball_r(x_0)} \abs{\frac{u-a}{r}} \dif x.
 \end{align}
 \end{lemma}
 Next, we establish two lemmas that will help us to transfer information from $\log(\langle\nabla u\rangle)$ and $\Psi(\nabla u)$ to $\nabla u$ itself via blow--up.
\begin{lemma}\label{lem:GTAmeasure}
If $x_{0}\in (\Sigma_{u}^{1})^{\complement}\cap(\Sigma_{u}^{2})^{\complement}$, and if $\ell_{0}\in\R_{\geq 0}$ and $\xi_{0}\in\R^{N\times n}$ are such that 
\begin{align}\label{eq:colonelcortez}
\lim_{r\searrow 0}\dashint_{\ball_{r}(x_{0})}|\log(\langle\nabla u\rangle)-\ell_{0}|\dif x =0\;\;\;\text{and}\;\;\;\lim_{r\searrow 0}\dashint_{\ball_{r}(x_{0})}|\Psi(\nabla u)-\xi_{0}|\dif x =0, 
\end{align}
then $\nabla u(x_{0}+r\cdot)\to A$ in $\mathscr{L}^{n}$--measure on $\ball_{1}(0)$  as $r\searrow 0$, where 
\begin{align}\label{eq:defA}
A=\Psi^{-1}(\xi_{0})=\frac{\xi_{0}}{\sqrt{1-|\xi_{0}|^{2}}}. 
\end{align}
\end{lemma}
\begin{proof}
We compute $\mathscr{L}^{n}$--a.e.:
\begin{align}\label{eq:murdoku}
1-\mathrm{e}^{-2\log(\langle\nabla u\rangle)} & = 1-\mathrm{e}^{-\log(1+|\nabla u|^{2})}=1-\frac{1}{1+|\nabla u|^{2}}=\left\vert \frac{\nabla u}{\langle\nabla u\rangle}\right\vert^{2}=|\Psi(\nabla u)|^{2}. 
\end{align}
Therefore, we have $\mathscr{L}^{n}$--a.e. that 
\begin{align*}
|\,|\xi_{0}|^{2}-1+\mathrm{e}^{-2\ell_{0}}| & \stackrel{\eqref{eq:murdoku}}{=} ||\xi_{0}|^{2}-|\Psi(\nabla u)|^{2}-\mathrm{e}^{-2\log(\langle\nabla u\rangle)}+\mathrm{e}^{-2\ell_{0}}|. 
\end{align*}
Now we use that, on $[0,\infty)$ the function $t\mapsto \mathrm{e}^{-2t}$ is $2$--Lipschitz, and that $|\xi_{0}|,|\Psi(\nabla u)|\leq 1$ $\mathscr{L}^{n}$--a.e.. This gives us 
\begin{align*}
|\,|\xi_{0}|^{2}-1+\mathrm{e}^{-2\ell_{0}}| & \leq \dashint_{\ball_{r}(x_{0})}||\xi_{0}|^{2}-|\Psi(\nabla u)|^{2}|\dif x + \dashint_{\ball_{r}(x_{0})}|\mathrm{e}^{-2\log(\langle\nabla u\rangle)}-\mathrm{e}^{-2\ell_{0}}|\dif x \\ 
& \leq \dashint_{\ball_{r}(x_{0})}|\Psi(\nabla u)-\xi_{0}|(|\xi_{0}|+|\Psi(\nabla u)|)\dif x + 2\dashint_{\ball_{r}(x_{0})}|\log(\langle\nabla u\rangle)-\ell_{0}|\dif x \\ 
& \leq 2\dashint_{\ball_{r}(x_{0})}|\Psi(\nabla u)-\xi_{0}|\dif x + 2\dashint_{\ball_{r}(x_{0})}|\log(\langle\nabla u\rangle)-\ell_{0}|\dif x \stackrel{\eqref{eq:colonelcortez}}{\longrightarrow} 0
\end{align*}
as $r\searrow 0$. In particular, we have $|\xi_{0}|^{2}=1-\mathrm{e}^{-2\ell_{0}}<1$ by the finiteness of $\ell_{0}$, whereby $\xi_{0}\in\mathbb{B}_{1}(0)$. As in the proof of Theorem \ref{thm:degsecoder}, $A\coloneqq \Psi^{-1}(\xi_{0})$ is well-defined. Moreover, $\Psi^{-1}$ is continuous in an open neighbourhood of $\xi_{0}$. Hence, for each $\varepsilon>0$, there exists $\delta>0$ such that $|\xi-\xi_{0}|<\delta$ implies $|\Psi^{-1}(\xi)-A|<\varepsilon$. Thus, by Markov's inequality, 
\begin{align*}
\mathscr{L}^{n}(\{y\in \ball_{1}(0)\colon\;|\nabla u(x_{0}+ry)-A|\geq\varepsilon\})&\leq\mathscr{L}^{n}(\{y\in\ball_{1}(0)\colon\;|\Psi(\nabla u(x_{0}+ry))-\xi_{0}|\geq\delta\}) \\ 
& \leq \frac{1}{\delta}\int_{\ball_{1}(0)}|\Psi(\nabla u(x_{0}+ry))-\xi_{0}|\dif y \\ 
& = \frac{\omega_{n}}{\delta}\dashint_{\ball_{r}(x_{0})}|\Psi(\nabla u)-\xi_{0}|\dif x \stackrel{\eqref{eq:colonelcortez}}{\longrightarrow} 0 
\end{align*}
as $r\searrow 0$. By arbitrariness of $\varepsilon>0$, this completes the proof. 
\end{proof}
\begin{lemma}\label{lem:secondo}
Let $x_{0}\in\R^{n}$ and $r>0$, and let  $(v_{j})\subset\sobo^{1,1}(\ball_{r}(x_{0});\R^{N})$ be such that $\log(\langle\nabla v_{j}\rangle)\in\sobo^{1,1}(\ball_{r}(x_{0}))$ for each $j\in\mathbb{N}$, $v_{j}\to v$ strongly in $\lebe^{1}(\ball_{r}(x_{0});\R^{N})$ together with 
\begin{align*}
\sup_{j\in\mathbb{N}}\int_{\ball_{r}(x_{0})}|\nabla v_{j}|\dif x <\infty\;\;\;\text{and}\;\;\;\sup_{j\in\mathbb{N}}\int_{\ball_{r}(x_{0})}|\nabla\log(\langle\nabla v_{j}\rangle)|\dif x<\infty.
\end{align*}
Suppose that $\nabla v_{j}\to B\in\R^{N\times n}$ in $\mathscr{L}^{n}$--measure on $\ball_{r}(x_{0})$. Then we have $\D v=B\mathscr{L}^{n}\mres\ball_{r}(x_{0})$. In particular, $v$ is \emph{affine}. 
\end{lemma}
\begin{proof}
Passing to a non--relabelled subsequence, we may assume that $(\D v_{j})$ generates a Young measure $\nu$. Since $\nabla v_{j}\to B$ in $\mathscr{L}^{n}$--measure, Lemma \ref{lem:Young_props}\ref{lem:Young_prop1} tells us that $\nu_{x}=\delta_{B}$ for $\mathscr{L}^{n}$--a.e. $x\in\ball_{r}(x_{0})$. Applying Theorem \ref{thm:phi-slicingII}\ref{item:Youngslice1} with $\Phi\coloneqq \log$, we find that $\langle\nu_{x}^{\infty},\mathrm{id}\rangle =0$ $\lambda_{\nu}$--a.e. in $\ball_{r}(x_{0})$. It then follows from the barycentre identity (see $\eqref{eq:solis}_{1}$) that 
\begin{align*}
\D v=\langle \nu_{x},\mathrm{id}\rangle\mathscr{L}^{n}\mres\ball_{r}(x_{0})+\langle \nu_{x}^{\infty},\mathrm{id}\rangle\lambda_{\nu}\mres\ball_{r}(x_{0})=B\mathscr{L}^{n}\mres\ball_{r}(x_{0}).
\end{align*} 
This completes the proof. 
 \end{proof}
Now let $x_{0}\in(\Sigma_{u}^{1})^{\complement}\cap(\Sigma_{u}^{2})^{\complement}\cap(\Sigma_{u}^{3})^{\complement}$ be arbitrary but fixed. By the preceding Lemma \ref{lem:GTAmeasure} and the matrix $A$ specified therein, it is useful to introduce for $0<r<\mathrm{dist}(x_{0},\partial\Omega)$ the excess quantity 
\begin{align}\label{eq:excessmain}
\mathbb{E}[u;r] \coloneqq \dashint_{\ball_{r}(x_{0})}V(\nabla u-A)\dif x. 
\end{align}
Then it is convenient to abbreviate 
\begin{align}\label{eq:excessblow}
m(r)\coloneqq 1+\mathbb{E}[u;r]. 
\end{align}
We now bring together Lemmas \ref{lem:CaccII}--\ref{lem:secondo} in the following central proposition. 
\begin{proposition}\label{prop:excesspoints}
Let $x_{0}\in(\Sigma_{u}^{1})^{\complement}\cap(\Sigma_{u}^{2})^{\complement}\cap(\Sigma_{u}^{3})^{\complement}$, and define $m(r)$ by \eqref{eq:excessblow}. Moreover, let the \emph{blow--up sequence} $(v_{r})_{0<r<\mathrm{dist}(x_{0},\partial\Omega)}$ be given by 
\begin{align}\label{eq:blow}
v_{r}(y)\coloneqq \frac{u(x_{0}+ry)-(u)_{\ball_{r}(x_{0})}}{m(r)r},\qquad y\in\ball_{1}(0). 
\end{align}
Then we have  both 
\begin{align}\label{eq:blower}
\lim_{r\searrow 0}\dashint_{\ball_{1}(0)}\left\vert v_{r}(y)-\frac{Ay}{m(r)} \right\vert\dif y = 0 
\end{align}
and 
\begin{align}\label{eq:lancevancedance}
\lim_{r\searrow 0}\dashint_{\ball_{r}(x_{0})}\left\vert \nabla u - A \right\vert\dif x = 0. 
\end{align}
In particular, every $x_{0}\in(\Sigma_{u}^{1})^{\complement}\cap(\Sigma_{u}^{2})^{\complement}\cap(\Sigma_{u}^{3})^{\complement}$ is a \emph{Lebesgue point} of $\nabla u$. 
\end{proposition}
\begin{proof}
Let $(r_{j})\subset (0,\mathrm{dist}(x_{0},\partial\Omega))$ be such that $r_{j}\searrow 0$. We abbreviate $v_{j}\coloneqq v_{r_{j}}$ and $m_{j}\coloneqq m(r_{j})$. By the Bolzano--Weierstra\ss\, theorem, there exists a non-relabelled subsequence such that, for some $\gamma\in[0,1]$, $\frac{1}{m_{j}}\to\gamma$. Now, we choose $k=k(A)\in\mathbb{N}_{\geq 2}$ so large that $k\geq 2+|A|$, whereby we arrive at 
\begin{align}\label{eq:bonzinho}
\begin{split}
1+\dashint_{\ball_{r_{j}}(x_{0})}|\nabla u|\dif x  & \leq 1+|A| + \dashint_{\ball_{r_{j}}(x_{0})}|\nabla u-A|\dif x  \\ & \!\!\! \stackrel{\eqref{eq:bonzobound}}{\leq} 2+ |A| + \dashint_{\ball_{r_{j}}(x_{0})}V(\nabla u-A)\dif x \\ & \leq k\Big(1+\dashint_{\ball_{r_{j}}(x_{0})}V(\nabla u-A)\dif x \Big) \leq k\,m_{j}.
\end{split}
\end{align}
We may thus record that 
 \begin{align}\label{eq:rescaled2}
 \begin{split}
&\nabla v_{j}(y)=\frac{1}{m_{j}}(\nabla u)(x_{0}+r_{j}y)\;\;\;\text{for $\mathscr{L}^{n}$--a.e.}\;y\in\ball_{1}(0)\;\;\text{and}\\ &\dashint_{\ball_{1}(0)}|\nabla v_{j}|\dif y = \frac{1}{m_{j}}\dashint_{\ball_{r_{j}}(x_{0})}|\nabla u|\dif x \leq k\;\;\text{for all}\;j\in\mathbb{N}. 
\end{split}
 \end{align}
 Since $v_{j}$ has zero mean value over $\ball_{1}(0)$, Poincar\'{e}'s inequality and the Rellich--Kondrachov theorem on $\bv(\ball_{1}(0);\R^{N})$ imply that there exists $v\in\bv(\ball_{1}(0);\R^{N})$ and a non-relabelled subsequence such that $v_{j}\to v$ strongly in $\lebe^{1}(\ball_{1}(0);\R^{N})$. Moreover, Lemma \ref{lem:GTAmeasure} tells us that $\nabla u(x_{0}+r_{j}\cdot)\to A$ in $\mathscr{L}^{n}$--measure on $\ball_{1}(0)$ as $j\to\infty$, with $A$ given by \eqref{eq:defA}. By $\eqref{eq:rescaled2}_{1}$, this entails that 
 \begin{align}\label{eq:GTASA}
 \nabla v_{j}\to \gamma A\;\;\;\text{in $\mathscr{L}^{n}$--measure on $\ball_{1}(0)$ as $j\to\infty$}. 
 \end{align}
 We wish to use Lemma \ref{lem:secondo} to conclude that $\D v=\gamma A\mathscr{L}^{n}\mres\ball_{1}(0)$. To this end, we recall from Lemma \ref{lem:arsinhlemma} that, for any $0<\kappa\leq 1$, one has that $|\nabla\log\langle \kappa g\rangle|\leq |\nabla\log\langle g\rangle|$. By definition, we have $\gamma_{j}\coloneqq m_{j}^{-1}\leq 1$ and thus may apply this estimate. In consequence, for such $j\in\mathbb{N}$, 
 \begin{align*}
    \int_{\ball_{1}(0)}|\nabla\log\langle\nabla v_{j}\rangle|\dif y & = \int_{\ball_{1}(0)}\left\vert \nabla\log\left\langle \frac{1}{m_{j}}(\nabla u)(x_{0}+r_{j}y)\right\rangle\right\vert\dif y \\ 
    & \leq \int_{\ball_{1}(0)}|\nabla\log\langle(\nabla u)(x_{0}+r_{j}y)\rangle|\dif y \\ 
    & = \omega_{n}r_{j}\dashint_{\ball_{r_{j}}(x_{0})}|\nabla\log(\langle\nabla u\rangle)|\dif x \\ & \leq \omega_{n}r_{j}\Big(\dashint_{\ball_{r_{j}}(x_{0})}|\nabla\log(\langle\nabla u\rangle)|^{p}\dif x \Big)^{\frac{1}{p}} \\ 
    & = \omega_{n}^{1-\frac{1}{p}}\Big(\frac{1}{r_{j}^{n-p}}\int_{\ball_{r_{j}}(x_{0})}|\nabla\log(\langle\nabla u\rangle)|^{p}\dif x \Big)^{\frac{1}{p}}\longrightarrow 0
 \end{align*}
 as $j\to\infty$ because, in particular, $x_{0}\in(\Sigma_{u}^{3})^{\complement}$, see \eqref{eq:singsets}. From Lemma \ref{lem:secondo}, it then follows that $\D v=\gamma A\mathscr{L}^{n}\mres\ball_{1}(0)$. On the other hand, each $v_{j}$ has mean value zero, whereby $v(y)=\gamma Ay$. The strong convergence $v_{j}\to v$ then translates to
 \begin{align}\label{eq:lost_vegas}
    \lim_{j \to \infty} \dashint_{\ball_{1}(0)}\abs{v_j(y) - \frac{Ay}{m_{j}}} \dif y \leq \lim_{j \to \infty} \left(\dashint_{\ball_1(0)}\abs{v_j(y) - \gamma Ay} \dif y + |m_{j}^{-1}-\gamma|\, \abs{A} \right) = 0.
 \end{align}
 In order to conclude the validity of \eqref{eq:blower}, we now take any other sequence $(\tilde{r}_j) \subset (0, \dista(x_0, \partial \Omega))$ with $\tilde{r}_j \searrow 0$ and show that \eqref{eq:blower} is true along a subsequence. To this end, by the arguments above, there is a non-relabelled subsequence of $(\tilde{r}_j)$ such that $\tilde{\gamma}\coloneq \lim_{j \to \infty} m(\tilde{r}_j)^{-1}$ exists and $v_{\tilde{r}_j} \to \tilde{v}$ strongly in $\lebe^1(\ball_1(0); \R^N)$ for some $\tilde{v}$. By Lemma \ref{lem:GTAmeasure}, we infer that $\nabla v_{\tilde{r}_j} \to \tilde{\gamma} A$ in $\mathscr{L}^{n}$--measure for $j \to \infty$ and may conclude by Lemma \ref{lem:secondo} as above that $\D \tilde{v} = \tilde{\gamma} A\mathscr{L}^{n} \mres \ball_1(0)$ and therefore $\tilde{v}= \tilde{\gamma} Ay$, since all $v_r$ have mean value zero. Note that $A$ as defined in \eqref{eq:defA} is independent of the sequence of radii by Lemma \ref{lem:GTAmeasure}, while $\tilde{\gamma}$ and $\gamma$ are not known to be the same at this stage. We may then conclude as in \eqref{eq:lost_vegas} with $\tilde{\gamma}$ replacing $\gamma$ that \eqref{eq:blower} holds along the sequence $(\tilde{r}_j)$. This establishes \eqref{eq:blower}.

 Based on \eqref{eq:blower}, we now deduce \eqref{eq:lancevancedance}. Namely, by \eqref{eq:blower}, we have that 
 \begin{align}\label{eq:decca}
  \theta(r)\coloneqq \dashint_{\ball_{1}(0)}\left\vert v_{r}(y)-\frac{Ay}{m(r)}\right\vert\dif y \;\;\;\text{satisfies}\;\;\;\lim_{r\searrow 0}\theta(r)=0. 
 \end{align}
In order to use \eqref{eq:decca} in a particular excess decay, we put 
 \begin{align*}
a_{r}(x) \coloneqq A(x-x_{0})+(u)_{\ball_{r}(x_{0})},\qquad x\in\ball_{r}(x_{0}). 
 \end{align*}
Recalling that $A$ is fixed, the Caccioppoli--type inequality from Lemma \ref{lem:CaccII} yields a constant $c=c(\mu,|A|,N,n)>0$ such that 
 \begin{align}\label{eq:improver}
 \begin{split}
\mathbb{E}\left[u;\frac{r}{2}\right] & \leq c \dashint_{\ball_{r}(x_{0})}\left\vert \frac{u(x)-a_{r}(x)}{r}\right\vert\dif x \\ & = cm(r)\dashint_{\ball_{r}(x_{0})}\left\vert \frac{u(x)-(u)_{\ball_{r}(x_{0})}}{m(r)r}-\frac{A(x-x_{0})}{rm(r)}\right\vert\dif x \\ & = cm(r)\dashint_{\ball_{1}(0)}\left\vert v_{r}(y)-\frac{Ay}{m(r)}\right\vert\dif y \stackrel{\eqref{eq:decca}}{\leq} c\,\theta(r)m(r). 
\end{split}
 \end{align}
 By \eqref{eq:decca}, there exists $0<r_{0}<\mathrm{dist}(x_{0},\partial\Omega)$ such that $0<r\leq r_{0}$ implies $\theta(r)<\frac{1}{2c}$. For such radii, we thus obtain 
 \begin{align}\label{eq:excessdecay}
 \mathbb{E}\left[u;\frac{r}{2}\right] \leq \frac{1}{2} + \frac{1}{2}\mathbb{E}[u;r]
 \end{align}
 by the definition of $m$. By routine means, this implies via induction that
 \begin{align}\label{eq:unifboundexcess}
 \sup_{0<r<r_{0}}\mathbb{E}[u;r] \leq 2^{n}(1+\mathbb{E}[u;r_{0}]). 
 \end{align}
 Hence, by \eqref{eq:improver}, we even obtain for $0<r<\frac{r_{0}}{2}$ that 
 \begin{align*}
    \mathbb{E}\left[u;\frac{r}{2}\right] \leq C\,2^{n}\theta(r)\Big(1+\mathbb{E}[u;r_{0}]\Big) \stackrel{\eqref{eq:decca}}{\longrightarrow} 0\qquad\text{as}\;r\searrow 0, 
 \end{align*}
 where $C>0$ is independent of $r$. 
 In view of our definition \eqref{eq:excessmain} of the excess quantity $\mathbb{E}$, this immediately yields with $u_{A}(x)\coloneq u(x)-Ax$ that 
 \begin{align*}
\dashint_{\ball_{r}(x_{0})}|\nabla u_{A}|\dif x & = \frac{1}{\omega_{n}r^{n}}\Big(\int_{\ball_{r}(x_{0})\cap\{|\nabla u_{A}|\leq 1\}}|\nabla u_{A}|\dif x +  \int_{\ball_{r}(x_{0})\cap\{|\nabla u_{A}|> 1\}}|\nabla u_{A}|\dif x\Big) \\ 
& \leq \frac{1}{\omega_{n}r^{n}}\Big(\Big(\int_{\ball_{r}(x_{0})\cap\{|\nabla u_{A}|\leq 1\}}|\nabla u_{A}|^{2}\dif x\Big)^{\frac{1}{2}}\sqrt{\omega_{n}r^{n}} \Big. \\ & \Big. \;\;\;\;\;\;\;\;\;\;\;\;\;\;\;\;\;\;\;\;\;\;\;\;\;\;\;\;\;\;\;\;\;\;\;\;\;\;\;\;\;\;\;\;\;\;\;\;\;\;\;\;\;\;\;+  \int_{\ball_{r}(x_{0})\cap\{|\nabla u_{A}|> 1\}}|\nabla u_{A}|\dif x\Big) \\ 
& \!\!\!\stackrel{\eqref{eq:bonzobound}}{\leq} c\frac{1}{\omega_{n}r^{n}}\Big(\Big(\int_{\ball_{r}(x_{0})}V(\nabla u_{A})\dif x\Big)^{\frac{1}{2}}\sqrt{\omega_{n}r^{n}} +  \int_{\ball_{r}(x_{0})}V(\nabla u_{A})\dif x\Big) \\ 
& \leq c \Big(\Big(\dashint_{\ball_{r}(x_{0})}V(\nabla u_{A})\dif x\Big)^{\frac{1}{2}} + \dashint_{\ball_{r}(x_{0})}V(\nabla u_{A})\dif x\Big) \to 0,\qquad r\searrow 0. 
 \end{align*}
This establishes \eqref{eq:lancevancedance}, and the proof is complete. 
\end{proof}
We are now ready to conclude the: 
\begin{proof}[Proof of Theorem \ref{thm:main3}]
As established by Anzellotti and Giaquinta \cite[Cor. 1.1]{AnzellottiGiaquinta88}, we have
\begin{align}\label{eq:inclusion}
\Sigma_{u} & =  \Big\{x_{0}\in\Omega\colon\;\text{there is no $z_{0}\in\R^{N\times n}$ with}\;\lim_{r\searrow 0}\dashint_{\ball_{r}(x_{0})}|\nabla u-z_{0}|\dif x =0\Big\},
\end{align}
where we implicitly used that $\D^{s}u=0$ by Theorem \ref{thm:main1}. In particular, Proposition \ref{prop:excesspoints} gives us $\Sigma_{u}\subset\Sigma_{u}^{1}\cup\Sigma_{u}^{2}\cup\Sigma_{u}^{3}$. Now, we have 
\begin{itemize}
    \item $\dim_{\mathscr{H}}(\Sigma_{u}^{1}\cup\Sigma_{u}^{2})\leq n-p$. Namely, by \eqref{eq:wassereis}, we have $\log(\langle\nabla u\rangle)\in\sobo_{\locc}^{1,p}(\Omega)$ and $\Psi(\nabla u)\in\sobo_{\locc}^{1,p}(\Omega;\R^{N\times n})$. Hence, the claimed bound follows from Lemma \ref{lem:Lebesgue_points} and the remark afterwards. 
    \item $\dim_{\mathscr{H}}(\Sigma_{u}^{3})\leq n-p$. Indeed, by \eqref{eq:wassereis}, $\nabla(\log(\langle\nabla u\rangle))\in\lebe_{\locc}^{p}(\Omega;\R^{n})$, whereby the claimed bound follows from Lemma \ref{lem:measuredensity}. 
    \item $\mathscr{H}^{n-1}(\Sigma_{u})=0$ if
    $\mu=3$, whereby $p=1$. By Lemma \ref{lem:measuredensity}, we have $\mathscr{H}^{n-1}(\Sigma_{u}^{3})=0$ and so $\mathrm{Cap}_{1}(\Sigma_{u}^{3})=0$ by \eqref{eq:cheapcapacity}. Because of Lemmas \ref{lem:Lebesgue_points} and  \ref{lem:SobolevLemma}, we have $\mathrm{Cap}_{1}(\Sigma_{u}^{1}\cup\Sigma_{u}^{2})=0$. Therefore, $\mathrm{Cap}_{1}(\Sigma_{u})\leq \mathrm{Cap}_{1}(\Sigma_{u}^{1})+\mathrm{Cap}_{1}(\Sigma_{u}^{2})+\mathrm{Cap}_{1}(\Sigma_{u}^{3})=0$. The regular set $\mathrm{Reg}_{u}$ from \eqref{eq:regularset} is relatively open in $\Omega$, and so $\Sigma_{u}\coloneqq \Omega\setminus\mathrm{Reg}_{u}$ is relatively closed in $\Omega$. Thus, we may write $\Sigma_{u}=\Omega\cap V$ for some closed set $V\subset\R^{n}$. For each $j\in\mathbb{N}$, the set 
    \begin{align*}
    A_{j}\coloneqq \Big\{x\in \Omega\cap V\colon\;\mathrm{dist}(x,\partial\Omega)\geq\frac{1}{j}\Big\}
    \end{align*}
    is compact and $\Sigma_{u}=\bigcup_{j\in\mathbb{N}}A_{j}$. Hence, $\Sigma_{u}$ is $\sigma$--compact and so $\mathrm{Cap}_{1}(\Sigma_{u})=0$ and Lemma \ref{lem:capacity_Hausdorff} combine to $\mathscr{H}^{n-1}(\Sigma_{u})=0$. 
\end{itemize}
Summarizing, $\dim_{\mathscr{H}}(\Sigma_{u})\leq n-p$ if $\mu\leq 3$ and $\mathscr{H}^{n-1}(\Sigma_{u})=0$ for $\mu=3$. The proof is complete. 
\end{proof}
\begin{remark}\label{rem:notenough}
If $\mu=3$ and hence $p=1$ in \eqref{eq:pdef}, the preceding proof explains why we need the stronger assertions $\log(\langle\nabla u\rangle), \Psi(\nabla u)\in\sobo^{1,1}$ rather than their mere membership in $\bv$; see also Remark \ref{rem:ontheproof1}. Indeed, if we only had, e.g., $\log(\langle\nabla u\rangle)\in\bv_{\locc}(\Omega)$, then it is in principle possible that $\mathscr{H}^{n-1}(\Sigma_{u}^{1})>0$. To see this, consider on $\ball_{1}(0)$ the function $u(x)=\max\{0,x_{n}\}$. Then $u\in\sobo^{1,\infty}(\ball_{1}(0))$, but $\D\!\log(\langle\nabla u\rangle)=\frac{1}{2}\log(2)\mathrm{e}_{n}\mathscr{H}^{n-1}\mres (\ball_{1}(0)\cap\{x_{n}=0\})$. 
\end{remark}
\begin{remark}\label{rem:Hausdorff_strategy}
A classical way to the Hausdorff dimension reduction of the singular set is to establish the higher Sobolev regularity of (relaxed) minimizers. For instance, based on the uniform weighted second order estimates from Lemma \ref{lem:weighted_second_order}, one gets by H\"{o}lder's inequality that 
\begin{align*}
\int_{\omega}|\nabla^{2}u_{j}|\dif x \leq \Big(\int_{\omega}\frac{|\nabla^{2}u_{j}|^{2}}{(1+|\nabla u_{j}|)^{\mu}}\dif x \Big)^{\frac{1}{2}}\Big(\int_{\omega}(1+|\nabla u_{j}|)^{\mu}\dif x\Big)^{\frac{1}{2}}\qquad\text{for all}\;\omega\Subset\Omega.
\end{align*}
If, depending on $\mu$ and $n$, $(\nabla u_{j})$ can be shown to be uniformly bounded in $\lebe_{\locc}^{\mu}(\Omega;\R^{N\times n})$, then the measure density lemma (in a slightly more general version for Radon measures) implies that $\nabla u\in\bv_{\locc}(\Omega;\R^{N\times n})$ and $\dim_{\mathscr{H}}(\Sigma_{u})\leq n-1$. If $u$ is a priori locally bounded, then, by \cite[Thm. 4.13]{BeckEitlerGmeineder24}, this is the case if $\mu\leq 4-\mu$, i.e., $\mu\leq 2$. In our proof, we employed a different strategy, relying on the method of proof of Theorem \ref{thm:main1} and the slicing strategy detailed in \S \ref{sec:slicing_thm}, which allowed us to cover the full range $1<\mu \le 3$ and to get sharper dimension bounds.
\end{remark}
\section{Coda: Comparison of Caccioppoli inequalities}\label{sec:cacc}
We conclude the paper by comparing Theorem \ref{thm:degsecoder} and Corollary \ref{cor:degsecorder} with the impact on generalized Young measures in presence of a first order Caccioppoli inequality (or \emph{of the second kind}). In the linear growth situation, a first result is due to Kristensen and the second named author \cite[Remark 4.5]{GmeinederKristensen19}. For simplicity, we deal with the critical threshold ellipticity $\mu=3$ throughout. 

\medskip

Suppose that $u\in\bv(\Omega;\R^{N})$ and let $(u_{j})\subset \sobo^{1,1}(\Omega;\R^{N})$ be such that $u_{j}\stackrel{*}{\rightharpoonup} u$ weakly* in $\bv(\Omega;\R^{N})$. Passing to a suitable subsequence, we may assume that $(\D u_{j})$ generates the (generalized) Young measure $\nu=(\nu_{x},\lambda_{\nu},\nu_{x}^{\infty})$. Moreover, assume that the following Caccioppoli--type inequality is satisfied uniformly in $j$ for all balls $\ball_{R}(x_{0})\Subset\Omega$: For each $m\geq 0$, there exists $c_{m}>0$ such that, for any affine--linear map $a\colon\R^{n}\to\R^{N}$ with $|\nabla a|\leq m$, one has  
\begin{align}\label{eq:GKformula1}
\dashint_{\ball_{R/2}(x_{0})}V(\nabla (u_{j}-a))\dif x \leq c_{m}\dashint_{\ball_{R}(x_{0})}V\Big( \frac{u_{j}-a}{R}\Big)\dif x + \theta_{j}(R,x_{0},m), 
\end{align}
where $\theta_{j}(R,x_{0},m)\to 0$ as $j\to\infty$ for any such $x_{0}$ and $R$, see also Lemma \ref{lem:_strong_qc}. This shall be referred to as a \emph{first order Caccioppoli inequality}, as it estimates first order against zeroth order derivatives. In particular, \eqref{eq:GKformula1} is available for $u\in\mathrm{GM}(F;u_{0})$, a $\mu=3$--elliptic integrand and the Ekeland--type vanishing viscosity sequence from \S\ref{sec:Ekeland}. 

Then, following the same argument as in the proof of \cite[Remark 4.5]{GmeinederKristensen19}, we have with $c=c(n)c_{0}$ that $\nu_{x}=\delta_{\nabla u(x)}$ $\mathscr{L}^{n}$--a.e. in $\Omega$ and $|\D^{s}u|\leq \lambda_{\nu}\mres\Omega\leq c\,|\D^{s}u|$ as an inequality for measures. From this inequality and $\eqref{eq:solis}_{2}$, we deduce that $a_{\nu}=0$ $\mathscr{L}^{n}$--a.e. and $|\D^{s}u|=|\langle\nu_{x}^{\infty},\mathrm{id}\rangle|\lambda_{\nu}^{s}\mres\Omega$. In particular,  
\begin{align}\label{eq:GK1}
\lambda_{\nu}^{s}\mres\Omega\leq c|\D^{s}u|\leq c|\langle\nu_{x}^{\infty},\mathrm{id}\rangle|\lambda_{\nu}^{s}\mres\Omega\;\;\;\text{and so}\;\;\;\frac{1}{c}\leq |\langle\nu_{x}^{\infty},\mathrm{id}\rangle|\;\;\;\text{$\lambda_{\nu}^{s}$--a.e. in $\Omega$}.
\end{align}
Hence, if $\langle\nu_{x}^{\infty},\mathrm{id}\rangle=0$ $\lambda_{\nu}^{s}$--a.e. in $\Omega$, then \eqref{eq:GK1} yields a contradiction unless $\lambda_{\nu}^{s}\mres\Omega\equiv 0$. In conclusion, 
\begin{itemize}
    \item the first order Caccioppoli inequality implies that either $u\in\sobo^{1,1}(\Omega;\R^{N})$ \emph{and} $\lambda_{\nu}^{s}\mres\Omega=0$, or $u\in\bv(\Omega;\R^{N})\setminus\sobo^{1,1}(\Omega;\R^{N})$ (in which case we have that $\langle\nu_{x}^{\infty},\mathrm{id}\rangle\not\equiv0$ \emph{and} $\lambda_{\nu}^{s}\mres\Omega\neq 0$). 
    \item if we refer to estimates of the sort \eqref{eq:caccioppolissimo} as \emph{second order Caccioppoli inequalities}, as they effectively estimate second order against first order derivatives, we obtain the following conclusion: Theorem \ref{thm:degsecoder} and Corollary \ref{cor:degsecorder} imply that $u\in\sobo^{1,1}(\Omega;\R^{N})$ and $\langle\nu_{x}^{\infty},\mathrm{id}\rangle=0$ $\lambda_{\nu}$--a.e. in $\Omega$. However, Example \ref{ex:youngmeas3} establishes that the uniform second order bounds implied by second order Caccioppoli inequalities in themselves  do not imply $\lambda_{\nu}^{s}\mres\Omega=0$. 
    \item the combination of both the first and second order Caccioppoli inequalities, which are typically available simultaneously in regularity proofs, implies  $u\in\sobo^{1,1}(\Omega;\R^{N})$, $\nu_{x}=\delta_{\nabla u(x)}$ $\mathscr{L}^{n}$--a.e. \emph{and} $\lambda_{\nu}\mres\Omega=0$. By Lemma \ref{lem:Young_props}\ref{lem:Young_prop3}, this yields $u_{j}\to u$ strongly in $\sobo_{\locc}^{1,1}(\Omega;\R^{N})$. Besides being of independent interest and applying to merely strictly convex integrands, our above approach via energy convergence has the advantage of not requiring first order Caccioppoli inequalities at any stage of the proof.
\end{itemize}
\begin{remark}
Whenever $F\in\hold^{2}(\R^{N\times n})$ is $\mu$-elliptic with any $1<\mu<\infty$, straightforward modifications of the  first order Caccioppoli inequality \eqref{eq:GKformula1} hold (for potentially different choices of $c_{m}>0$) for suitable approximating sequences. For instance, such modifications apply to the Ekeland--type vanishing viscosity sequence from \S\ref{sec:Ekeland}. Now, for $\mu>3$, the recent contribution \cite{Gmeineder2026} constructs a relaxed minimizer $u\in\bv(\Omega;\R^{N})\setminus\sobo^{1,1}(\Omega;\R^{N})$ of the associated variational principle \eqref{eq:variational}. Hence, first order Caccioppoli inequalities in themselves cannot exclude the singular part of $\lambda_{\nu}\mres\Omega$ or $\D u$. 
\end{remark}
\subsection*{Acknowledgment} 
Lukas Fu\ss angel gratefully acknowledges the financial support of the German Academic Scholarship Foundation (Studienstiftung) for funding his PhD studies. He is moreover grateful for the hospitality of the Department of Mathematics at TU Darmstadt for a stay in November 2026, during which the paper was concluded.

\subsection*{AI disclosure} No generative AI was used during the preparation of the manuscript. On December 23, 2026, we used Claude Opus 5.5 for a grammar and spell check.

\bibliographystyle{plain}
\bibliography{ref.bib}
\end{document}